\documentclass[a4paper, 12 pt]{article}
\usepackage[a4paper, left=2.5 cm, right=2.5cm,top=2cm,bottom=2cm]{geometry}
\usepackage[english]{babel}
\usepackage{enumitem}

\usepackage{afterpage}
\usepackage{cite}
\usepackage{hyperref}
\hypersetup{
    colorlinks=true,
    linkcolor=blue,
    filecolor=magenta,      
    urlcolor=cyan,
    pdftitle={Overleaf Example},
    pdfpagemode=FullScreen,
    }

\usepackage{pgf,tikz}
\usepackage{mathrsfs}
\usetikzlibrary{arrows}
\usepackage{graphicx}
\usepackage{bbm}

\usepackage{amssymb}
\usepackage{amsmath}
\usepackage{amsthm}
\usepackage{tcolorbox}
\tcbuselibrary{theorems}

\newtheorem{theorem}{Theorem}
\newtheorem{lemma}[theorem]{Lemma}
\newtheorem{corollary}[theorem]{Corollary}
\newtheorem{proposition}[theorem]{Proposition}
\theoremstyle{definition}

\newtheorem{remark}[theorem]{Remark}

\newtcbtheorem[number within=section]{mytheo}{}%
{colback=blue!4,colframe=blue!50!black,fonttitle=\bfseries}{th}

\newcommand{\PR}{\mathbb{P}}
\newcommand{\lr}[1]{\left(#1\right)}
\date{\date{\Large July 2025}}
\title{Branching random walk with site exhaustion}
\author{Andreas Mignon \and Alexandre Stauffer}
\begin{document}
\maketitle 
\begin{abstract}
    We introduce a Branching Random Walk in an environment where the death-rate on each site depends on the whole history of the process. Given an infinite graph $G$, start a particle at the origin of $G$ and begin a branching random walk, where each particle jumps at rate $1$ and branchings into two particles at  rate $\lambda$. Given any site $v$ of $G$ and time $t$, the odometer $\Psi_t(v)$ is defined as the number of particles born on $v$ before $t$ plus the number of jumps made by particles onto $v$ before time $t$. The death-rate of each particle on $v$ at time $t$ is of the form $\varrho \Psi_t(v)^\alpha$, where $\varrho$ and $\alpha$ are parameters. We prove several results about this process. In particular, we show that the behaviour drastically changes around the value $\alpha=1$. When $\alpha < 1$, we prove that for all large enough $\lambda$, the population survives with positive probability, whereas when $\alpha > 1$ the population dies out almost surely for large $\lambda$. In the critical $\alpha = 1$ case, the behaviour depends on the value of $\varrho$. We also establish a non-monotone phase transition when $\alpha > 1$, and local extinction for all parameters. Most of our results work for any bounded-degree graph for which there exists a supercritical phase for percolation.
    
    To complement, we also show the need for percolation by establishing that the process never survives on $\mathbb{Z}$. 

    Finally, we use the specific structure of $\mathbb Z^d$ to give survival theorems at $\lambda$ fixed and $\varrho$ small.
\end{abstract}
\tableofcontents
\section{Introduction}
 Let $G =(\mathrm{V},\mathrm{E})$ be an infinite bounded-degree graph, with $d<\infty$ denoting its maximum degree. We fix a site of $G$ to be its origin $O$. If $G$ is a tree, the origin is the root.

We will consider a branching process that we call the \textit{branching random walk with site exhaustion} (BRWSE).
We begin with one particle at the origin $O$. Particles move at rate $1$ according to independent continuous-time simple random walks\footnote{For precision, the total jump rate of a particle is $1$, and when it decides to jump it chooses a neighbouring site uniformly at random and jumps there.} on $G$, and reproduce (i.e., split into two particles) at \emph{birth rate} $\lambda > 0$.
Given a time $t$ and a site $v$, each particle that is in $v$ at time $t$ dies at rate 
$$
   \varrho \Psi_t(v)^{\alpha},
$$
where $\varrho > 0$ and $\alpha>0$ are parameters and $\Psi_t\colon V\to \mathbb{Z}_+$ is the \emph{odometer} function at time $t$, which is defined as follows. Start with $\Psi_0\equiv \xi_0$, and at any site $v$ the odometer of $v$ goes up by one at every time in which a particle is born at $v$ or a particle jumps onto $v$. In other words, the odometer of $v$ goes up whenever the number of particles at $v$ goes up. 

Intuitively, we see BRWSE as a branching random walk process that lives in an environment with limited food resources. In this setting, the death rate $\varrho \Psi_t(v)^\alpha$ is modeling the rate at which resources decrease on $v$. So when $\alpha = 1$, the resources present at a site decrease at a linear rate with the number of particles that visited the site. The case $\alpha > 1$ models a consumerism system where the bigger the population is, the more each particle consume resources. The case $\alpha < 1$ models a cooperative model, where the growth of the population leads to a more cooperative behaviour between particles, yielding a smaller consumption of resource per particle.

Let $\xi_t(v)$ be the number of particles on a site $v$ at time $t$. 
We denote $PS$ the event that the population survives; that is,
$$
   PS = \bigcap_{t\geq0 }\left\{\sum_{v\in V}\xi_t(v)\geq  1\right\}.
$$

There is a large literature on branching random walks. Perhaps the paper that is the closest to ours is the one of Maillard and Penington~\cite{MP24}, which studies a continuous-time branching
random walk with non-local competition, in which the death rate at a
site depends on the current particle configuration. Another related work is that of Birkner and
Depperschmidt~\cite{BD07}, who prove survival under weak competition
for a discrete-time spatial branching process in which the current
particle configuration regulates reproduction. In our BRWSE model, the
death rate at each site is determined by its odometer, which depends on the whole history of the process. The work of Birkner et al.~\cite{BCCGO24} which
proves that a model of branching-annihilating random walk survives with
positive probability for an intermediate range of branching rates, but dies out for extreme values of the branching rate, thereby establishing a non-monotone phase transition, is also close to our subject. Blath and
Kurt~\cite{BK11} also establish survival and extinction
regimes for a non-attractive, continuous-time branching annihilating
random walk with cooperative branching.

\section{Results}
Given a graph $G$, let $p_c(G)$ be the critical value for Bernoulli site percolation on $G$.
Whenever we do not specify the graph, all results in this section hold for any infinite, bounded-degree graph $G$ such that $p_c(G)\in(0,1)$. 
Let $\mathbb{P}_{\lambda, \varrho, \alpha}$ be the probability measure induced by this model; when $\alpha$, $\lambda$ and $\varrho$ are clear from the context, we will simply denote the measure by $\mathbb{P}$.

Firstly, note that each particle dies at rate at least $\varrho$, so if $\lambda \leq \varrho$ the size of the population is stochastically dominated by a critical or subcritical Bienaym\'e-Galton-Watson process, which becomes extinct almost surely. 

Our first result studies the case of large birth rate $\lambda$; it reveals that the behaviour of the process changes drastically depending on whether $\alpha<1$ or $\alpha>1$. 

\begin{theorem}[Behaviour for large $\lambda$]\label{thm:largelambda}
For any $\alpha < 1$ and any $\varrho > 0$, there exists a function $\lambda_0 = \lambda_0(\alpha, \varrho)<\infty$, non-decreasing in both $\alpha$ and $\varrho$, such that 
\begin{align}
   \mathbb{P}_{\lambda, \varrho,\alpha}(PS) > 0
   \quad\text{for all $\lambda>\lambda_0$}.
   \label{eq:largelambdal}
\end{align}
On the other hand, for any $\alpha > 1$ and any $\varrho>0$, there exists a function $\lambda_0(\alpha, \varrho)<\infty$, non-increasing in both $\alpha$ and $\varrho$, such that
\begin{align}
   \mathbb{P}_{\lambda, \varrho,\alpha}(PS) = 0
   \quad\text{for all $\lambda>\lambda_0$}.
   \label{eq:largelambdag}
\end{align}
\end{theorem}

The second part of Theorem~\ref{thm:largelambda} raises the question of whether the process can survive in the regime $\alpha>1$. A positive answer is given by the theorem below, which shows that the phase transition of BRWSE is non-monotone in this regime. 

\begin{theorem}[Non-monotone phase transition for $\alpha > 1$]\label{thm:intermediate}
   There exists $\lambda_1<\infty$ such that
   for any $\alpha > 1$ and any $\lambda_2>\lambda_1$, there exists $\varrho_0 > 0$ such that 
   $$
      \mathbb{P}_{\lambda, \varrho,\alpha}(PS) > 0
      \quad\text{for all $\lambda\in[\lambda_1,\lambda_2]$ and all $\varrho\in(0,\varrho_0)$}.
    $$
\end{theorem}


In the next theorem, we investigate the question of what happens if $\varrho$ can be taken large enough. In particular, we show that the population becomes extinct in such case. We obtain a uniform bound on $\varrho$ in the case $\alpha=1$, while the case $\alpha\neq 1$ requires the bound on $\varrho$ to be a function of $\lambda$, with a substantial change between the cases $\alpha<1$ and $\alpha>1$. 
\begin{theorem}[behaviour for large  $\varrho$]\label{thm:largeepsilon}
   Letting $\alpha = 1$, we have : 
   \begin{align}
     \forall \lambda >0, \forall \varrho > 8 + \ln(3), \  \mathbb{P}_{\lambda, \varrho, 1}(PS) =0.
      \label{eq:largeepsiloncrit}
    \end{align}
    For any $\alpha \ne 1$, there exists $K > 0$ such that : 
    \begin{align}
      \forall \varrho > K\lambda^{1-\alpha},\  \mathbb{P}_{\lambda, \varrho, \alpha}(PS) =0.
      \label{eq:largeepsilonnoncrit}
    \end{align}
\end{theorem}

Note that~\eqref{eq:largelambdag} in Theorem~\ref{thm:largelambda} follows from~\eqref{eq:largeepsilonnoncrit}.
Moreover, Theorem~\ref{thm:largeepsilon} and the observation that $\lambda\le \varrho$ 
implies extinction gives that survival is only possible inside the interval $\left[\rho, \lr{\frac{K}{\rho}}^\frac1{\alpha-1}\right]$. Since this interval is empty for large enough $\rho$, we obtain the following corollary.
\begin{corollary}
     For any $\alpha\geq 1$, there exists $\varrho_1\in(0,\infty)$ such that for all $\varrho>\varrho_1$ and all $\lambda\in(0,\infty)$ we have $\mathbb{P}_{\lambda, \varrho,\alpha}(PS) = 0$.
\end{corollary}

Considering the case $\alpha=1$, Theorem~\ref{thm:largeepsilon} shows that for all large enough $\varrho$ the population becomes extinct. But what happens when $\varrho$ is small enough? The theorem below establishes that in that case the population survives as long as $\lambda$ is large enough. 
\begin{theorem}[behaviour for small $\varrho$ when $\alpha = 1$]\label{thm:smallepsilon}
   Let $\alpha = 1$. There exists $\varrho_1 > 0$ such that for all $\varrho \in(0,\varrho_1)$ there exists a function $\lambda_2(\varrho) < \infty$ which is increasing in $\varrho$ so that 
   $$
      \mathbb{P}_{\lambda, \varrho,1}(PS) >  0
      \quad\text{for all $\lambda>\lambda_2(\varrho)$}.
   $$
\end{theorem}

\begin{remark}
    Putting all theorems above together we obtain the following intuitive description: 
    \begin{enumerate}\renewcommand{\labelenumi}{(\roman{enumi})}
        \item Case $\alpha<1$. If we fix any $\varrho$, then for all $\lambda$ large enough the population survives, but for all $\lambda$ small enough the population dies out. 
        \item Case $\alpha>1$ is a bit more delicate. If we fix $\varrho$ small enough, then the population dies out for extreme values of $\lambda$ (either large enough or small enough) but it survives for intermediate values of $\lambda$. Thus the process has a non-monotone phase transition. On the other hand, if $\varrho$ is large enough, then the population dies out for all $\lambda$. 
        \item Case $\alpha=1$ is a sort of critical case. It shares some features with $\alpha>1$ and some with $\alpha<1$. In particular, if $\varrho$ is large enough, then the population becomes extinct for all $\lambda$. However, if $\varrho$ is small enough, then the population survives for all large enough $\lambda$.
    \end{enumerate}
\end{remark}
When the process survives, it is natural to ask whether the process also survives \emph{locally}. We show that this is not the case. This motivates the name of the process since the resources available at a site get exhausted the more the particles visit it.

\begin{theorem}[Absence of local survival]\label{thm:nolocalsurvival}
   Given any $\alpha>0$, any $\lambda>0$ and any $\varrho>0$,
   $$
      \PR_{\lambda,\varrho,\alpha}(\exists \tau<\infty \colon \xi_t(O) = 0 \text{ for all $t\geq \tau$})=1.
   $$
   Furthermore, almost surely, for any site $v$, there exists $t^*<\infty$, such that for all $t> t^*$, $\xi_t(v) = 0$.
\end{theorem}

\subsection{Results for \texorpdfstring{$\mathbb{Z}^d$}{Z d}}
In our theorems above, we supposed the critical value for Bernoulli percolation $p_c(G)$ is strictly between $0$ and $1$. Since $G$ has bounded degrees, it is immediate that $p_c(G)>0$.
So the question is whether our results can still be true if  $p_c(G)=1$. The proposition below shows that this is not the case. 

\begin{theorem}[Absence of survival on $\mathbb{Z}$] \label{thm:nosurvivalonZ}
 Let $G$ be the graph induced by $\mathbb{Z}$.
 For all $\alpha>0$, all $\lambda\in(0,\infty)$ and all $\varrho\in(0,\infty)$, the population becomes extinct almost surely.
\end{theorem}

So far  we have fixed $\varrho$ first and then set $\lambda$ as a function of $\varrho$ to show survival or extinction. It is natural to believe that for all $\alpha$ and $\lambda$, if $\varrho$ is small enough the population survives with positive probability when $p_c(G)\in(0,1)$. The theorem below establishes that for the case of $\mathbb{Z}^d$, $d\geq 2$.

\begin{theorem}[Survival in $\mathbb{Z}^d$ for $\varrho$ small enough]\label{thm:survivalZd}
Let $G$ be the graph induced by $\mathbb{Z}^d$ for some $d \geq 2$. Then for all $\alpha>0$ and all $\lambda>0$, there exists $\varrho_2>0$ so that $$
   \mathbb{P}_{\lambda, \varrho, \alpha}(PS) > 0
   \quad\text{for all $\varrho\in(0,\varrho_2)$}.
$$
\end{theorem}

\section{Notation and construction of the process}\label{sec:construction}
We start introducing some notation. 
For the rest of the paper, we will denote $\mathbb N = \{0,1,...\}$, and $\mathbb N_{>0} = \mathbb N \backslash \{0\}$.

First of all, we encode particles according to the Dewey numbering in a genealogical tree.
As $(\Psi_t(v))_t$ is increasing, we can define 
$$
   \Psi_\star(v) = \displaystyle \lim_{t\rightarrow \infty} \Psi_t(v).
$$
For all $v\in V$ and all $t\geq 0$, we denote $M_t(v)$ the number of different particles that were on $v$ by time $t$. We also denote $M_v = \displaystyle\lim_{t\rightarrow \infty}M_t(v)$.

We define the \emph{descendants} of a particle $x$ inductively as the set of particles that are born from $x$ and their descendants. A particle that dies without producing any offspring has an empty set of descendants. 
Note that $v$ is not considered a descendant of itself. We denote $\mathcal{D}(x)  = \{x\}\cup\{\text{descendants of $x$}\}$. 

For an event $F$, we denote $\mathbbm{1}\lr{F}$ its indicator function. Given a particle $x$, let $P_x(t)$ be the position of the particle $x$ at time $t$. 

We now give a graphical construction of the BRWSE. The construction is based on independent collections of random variables attached to the sites of $G$.

Fix a site $v$. An event at $v$ occurs whenever one of the following happens:
\begin{enumerate}[label=(\roman*)]
   \item a particle jumps into $v$;
   \item\label{it:br} a particle at $v$ branches;
   \item a particle at $v$ jumps out of $v$;
   \item\label{it:death} a particle at $v$ dies.
\end{enumerate}

The three events in~\ref{it:br}--\ref{it:death} are called \textit{inner events} on $v$.

To each site $v$, we associate independently a Poisson Point Process $N_v$ of parameter $1$, and the process $X_v$,
$$X_v(t) = \int_0^t\xi_u(v)\left(\lambda + 1 +\varrho\Psi_u(v)^\alpha \right)\mathrm d u.$$
For every time $t$ such that :
$$N_v(X_v(t-)) < N_v(X_v(t)),$$
we say that an \text{inner event} occurs on $v$ at time $t$.

For every site $v\in V$, let
$
   \mathcal J^v=(\mathcal J^v(k))_{k\geq 1}
$
be an infinite stack of independent random neighbours of $v$, each chosen uniformly at random from the neighbours of $v$. Whenever a particle jumps from $v$, the next unused element of $\mathcal J^v$ determines its destination.

Independently of these stacks, associate with each site $v$ a sequence
$(U_k^v)_{k\geq 1}$
of independent random variables uniformly distributed on $[0,1]$. The sequences belonging to different sites are mutually independent. 

Whenever an inner event occurs on $v$ at time $t$, choose one of the $\xi_t(v)$ particles at $v$ uniformly at random. Pick 
the first unused uniform random variable $U_k^v$ from the stack, and set
$$
   R_t(v):=\lambda+1+\varrho\Psi_t(v)^\alpha.
$$
Then, the fate of the chosen particle is determined as follows:
the particle branches if $U_k^v\leq \dfrac{\lambda}{R_t(v)}$, the particle jumps if $\dfrac{\lambda}{R_t(v)}<U_k^v\leq \dfrac{\lambda+1}{R_t(v)}$ and the particle dies if $U_k^v>\dfrac{\lambda+1}{R_t(v)}$.

It will be useful to use another stack of i.i.d.\ uniform $[0,1]$ random variables $(Y_i^v)_i$ for each site $v$, which will be coupled with the $U^v$'s as follows. Whenever we use a $U_k^v$ at some time $t$, we first check whether $U_k^v\leq \frac{\lambda}{R_t(v)}$. If it is, then the particle branches and we let the process continue. Otherwise, we sample the next $Y_i^v$ from the stack and set 
$$
   U_k^v=\frac{\lambda}{R_t(v)}+\lr{1-\frac{\lambda}{R_t(v)}}Y_i^v,
$$ 
and choose the fate of the particle using this value of $U_k^v$.
Note that the $(Y^v_i)_i$ are used to decide whether a particle jumps or dies, which causes a decrease in the number of particles at $v$. Hence, 
\begin{align}
    \text{if $Y_i^v$ is checked at time $t$, then $\Psi_t(v)\geq i$.}
    \label{eq:odometer lower}
\end{align}

If the particle branches, one new particle is created at $v$, while the parent remains at $v$. If it jumps, its destination is the next unused element of the stack $\mathcal J^v$. If it dies, it is removed from the system.

The construction is performed simultaneously at all sites, using independent randomness at distinct sites.

\begin{lemma}\label{lem:odometerprop}
   Fix any graph $G=(V,E)$, any $\lambda>0$, any $\varrho>0$ and any $\alpha>0$.
   Then given any vertex $v\in V$ and any time $t\in \mathbb{R}_+$, letting $J_t(v)$ and $D_t(v)$ be the number of jumps out of $v$ and the number of deaths in $v$ up to time $t$, we have 
   $$
      \Psi_t(v) = J_t(v) + D_t(v) + \xi_t(v).
   $$
   Moreover, letting $B_t(v)$ be the number of births in $v$ up to time $t$, with the convention that $B_0(v)=\xi_0(v)$, we obtain
   $$
      \Psi_t(v) \geq \frac{B_t(v)+D_t(v)+J_t(v)}{2}.
   $$
\end{lemma}
\begin{proof}
   Let $J_t^\mathrm{in}(v)$ be the number of jumps onto $v$ up to time $t$. Since each death or jump out of $v$ must be associated to a birth or a jump onto $v$, we have 
   $$
      B_t(v)+J_t^\mathrm{in}(v) = D_t(v)+J_t(v)+\xi_t(v).
   $$
   Noting that $\Psi_t(v) = B_t(v)+J_t^\mathrm{in}(v)$ concludes the first part of the proof. For the second part, we use the same facts above to write
   $$
      2\Psi_t(v) = D_t(v) + J_t(v) + \xi_t(v) + B_t(v) + J_t^\mathrm{in}(v)
      \geq B_t(v) + D_t(v) + J_t(v).
   $$
\end{proof}

\section{Large \texorpdfstring{$\lambda$}{lambda}: proof of Theorem~\ref{thm:largelambda}}
The proof is split into two parts. 

\subsection{Proof of Theorem~\ref{thm:largelambda} for \texorpdfstring{$\alpha < 1$}{alpha<1}}\label{sec:largelambda1}
Our goal is to establish the survival of BRWSE as in~\eqref{eq:largelambdal}.
The idea is that for a site $v\in V$, since $\lambda$ is large, particles will branch a lot and then, $\Psi_\star(v)$ is likely to be large. Then, though the probability that a particle jumps out of $v$ instead of dying decreases with the odometer, because of $\alpha<1$ this decrease is smaller than the increase in the branching rate of the site $v$ (which grows at $\lambda$ times the number of particles in the site). This allows a lot of particles to jump out of $v$ and visit $v$'s neighbours. Then if there exists an infinite path of sites with this typical behavior, the BRWSE survives.

To make this argument rigorous, let $v\in V$ be a site. We have then following equality:
\begin{center}
$\begin{array}{ccc}
    \mathbb{P}(PS)  =  \mathbb{P}(PS\cap \{\exists v, \Psi_\star(v) = \infty\})+ \mathbb{P}(PS\cap \{\forall v, \Psi_\star(v) < \infty\}) 
\end{array}$
\end{center}

If there exists a site $v$ such that $\Psi_\star(v) = \infty$, then the population survive because BRWSE is stochastically dominated by a standard branching random walk and, hence, has no explosion in finite time. In other words, $\mathbb{P}(PS\cap \{\exists v, \Psi_\star(v) = \infty\})=\mathbb{P}(\exists v, \Psi_\star(v) = \infty)$.
So we can henceforth assume that $\mathbb{P}(\forall v, \Psi_\star(v) < \infty) = 1$ and derive a lower bound on $\mathbb{P}(PS\cap \{\forall v, \Psi_\star(v) < \infty\})$.

Let $0<h<1$ be a constant.
We define $M = \lambda^{\frac{1-h}{1+\alpha}}$ and $N = \frac{1}{2}\frac{M}{1+\varrho (2M)^\alpha}$.

Recalling the role of $(Y^v_i)_i$ in the construction of Section \ref{sec:construction}, we define the events 
\begin{align*}
   \mathcal{E}_v^{(1)} 
   &= \left\{\forall 1\leq k \leq M, U_k^v\leq \frac{\lambda}{1+\lambda+\varrho M^\alpha}\right\},\\
   \mathcal{E}_v^{(2)} 
   &= \left\{\forall s \in \mathbb N, \sum_{i = 1}^{2^sM}\mathbbm{1}\left(Y_i^v\leq \tfrac{1}{1+\varrho (2^{s+1}M)^\alpha}\right) \geq N\right\},\\
   \mathcal{E}_v^{(3)} 
   &= \bigcap_{v', ||v-v'||=1}\left\{\exists k \leq N, \mathcal J^v(k) = v'\right\},\text{ and}\\
   \mathcal E_v 
   &= \mathcal{E}_v^{(1)}\cap\mathcal{E}_v^{(2)}\cap\mathcal{E}_v^{(3)}.
\end{align*}

When $\mathcal E_v$ holds we call site $v$ \emph{good}, and let $\omega$ be the set of good sites. By construction, the events $(\mathcal E_v)_v$ are i.i.d., so  it is enough to show that $\lim_{\lambda \rightarrow \infty}\mathbb P(\mathcal E_v) = 1$.

\begin{lemma}\label{lem:perc}
    If $O$ is in an infinite cluster of $\omega$, then $PS$ holds.
\end{lemma}
\begin{proof}
Let $v$ be a site.
We will show that if $\mathcal E_v$ holds for a site $v$ and $v$ is occupied by a particle at some time, then, $v$ sends particles to all its neighbours. This will be enough to conclude, because if $O$ is in an infinite cluster of good sites, all sites of that cluster will eventually receive a particle; thus $PS$ holds.

Now note that $\mathcal{E}_v^{(1)}$ implies that if $v$ is ever visited by a particle, it will be visited by at least $M$ particles. Indeed, if at time $\tau_k(v)$, when $U_k^v$ is pulled (or the $k^{th}$ inner event on $v$), we have $\Psi_{\tau_k}(v) \leq M$ then $U_k(v) \leq  \frac{\lambda}{1+\lambda+\varrho M^\alpha}\leq \frac{\lambda}{1+\lambda+\varrho \Psi_{\tau_k(v)}^\alpha(v)}$, which implies that either a birth occurs on $v$ or a particle will jump onto $v$ at time $\tau_{k+1}(v)$. 

Now note that if $\mathcal{E}_v^{(1)}$ holds and $v$ is visited, there exists $s \in \mathbb{N}$ such that $\Psi_\star(v) \in [2^sM, 2^{s+1}M]$ because we are under the event $\Psi_\star(v)<\infty$. For such a value of $s$, almost surely, at least $2^sM$ deaths or jumps will occur on $v$.  Consequently, at least $2^sM$ elements of $\{Y_i^v\}_i$ are used. Note that if $Y_i^v \leq \frac{1}{1+\varrho (2^{s+1}M)^\alpha} \leq \frac{1}{1+\varrho \Psi^\alpha(v)}$ then the $i$th particle observed at $v$ jumps. Then, if $\mathcal{E}_v^{(2)}$ holds, at least $N$ particles will jump out of $v$ and the fact that all neighbors of $v$ receive a particle follows from $\mathcal E_v^{(3)}$.
\end{proof}

\begin{proof}[Proof of Theorem~\ref{thm:largelambda} for $\alpha<1$]
It suffices to show that $\PR\lr{\mathcal{E}_v^{(\ell)}}$ goes to $1$ as $\lambda\to \infty$, as the result then follows by Lemma~\ref{lem:perc} and the fact that $p_c(G)\in(0,1)$. 

Since $0<h<1$, we have 
\begin{align}
   \mathbb P(\mathcal E_v^{(1)}) 
   &= \lr{\frac{\lambda}{1+\lambda+\varrho M^\alpha}}^M\nonumber\\
   &\geq \lr{1-\frac{1}{\lambda}-\frac{\varrho M^\alpha}{\lambda}}^M\nonumber\\
   &\geq 1-\frac{M}{\lambda}-\frac{\varrho M^{1+\alpha}}{\lambda}\nonumber\\
   &= 1-\lambda^{\frac{-(\alpha+h)}{1+\alpha}}-\varrho \lambda^{-h}
   \to 1 \quad \text{ as $\lambda \to \infty$}.
\label{eq:good-site-event-one}
\end{align}

Now we turn to $\mathcal E_v^{(2)}$. We start by noting that, for any $s$, 
$$
   \mathbb E\left[\sum_{i = 1}^{2^sM}\mathbbm{1}\lr{Y_i^v\leq \frac{1}{1+\varrho (2^{s+1}M)^\alpha}}\right] = \frac{2^sM}{1+\varrho (2^{s+1}M)^\alpha},
$$
and 
$$
   \mathrm{Var}\lr{\sum_{i = 1}^{2^sM}\mathbbm{1}\lr{Y_i^v\leq \frac{1}{1+\varrho (2^{s+1}M)^\alpha}}} = 2^sM\frac{\varrho (2^{s+1}M)^\alpha}{(1+(\varrho (2^{s+1}M)^\alpha)^2}.
$$
Chebyshev's inequality then gives
\begin{align*}
   \mathbb{P}\lr{\sum_{i = 1}^{2^sM}\mathbbm{1}\lr{Y_i^v\leq \frac{1}{1+\varrho (2^{s+1}M)^\alpha}}\leq \frac{1}{2}\frac{2^sM}{1+\varrho (2^{s+1}M)^\alpha}}
   &\leq \frac{2^sM\frac{\varrho (2^{s+1}M)^\alpha}{(1+\varrho (2^{s+1}M)^\alpha)^2}}{\lr{\frac{2^sM}{2(1+\varrho (2^{s+1}M)^\alpha)}}^2}\\
   & = 4\frac{\varrho (2^{s+1}M)^\alpha}{2^sM}.
\end{align*}

Since $\alpha < 1$, for all $M$ the right-hand side above is integrable in $s$. Then, since $M$ goes to $\infty$ as $\lambda\to\infty$, we have 
$$
   \sum_{s=0}^\infty 4\frac{\varrho (2^{s+1}M)^\alpha}{2^sM} \to 0\quad\text{ as $\lambda\to\infty$}.
$$
Noting that $\inf_{s\in \mathbb{N}}\frac{1}{2}\frac{2^sM}{1+\varrho (2^{s+1}M)^\alpha}=N$, we obtain
\begin{align}
    \lim_{\lambda \to \infty} \mathbb{P}(\mathcal{E}_v^{(2)}) = 1
    \label{eq:good-site-event-two}
\end{align}

For the final event, since $\lim_{\lambda \to \infty} N =\infty$ and the number of neighbours of each site is bounded because $G$ has bounded degrees, we obtain 
\begin{align}
    \lim_{\lambda\rightarrow \infty}\mathbb{P}(\mathcal E_v^{(3)}) = 1
    \label{eq:good-site-event-three}
\end{align}

Recalling the definition of $\mathcal E _v$ and combining \eqref{eq:good-site-event-one}, \eqref{eq:good-site-event-two} and \eqref{eq:good-site-event-three}, we have obtain 
$$
   \lim_{\lambda \to \infty}\mathbb P(\mathcal E _v) = 1
$$ as desired.
\end{proof}

\subsection{Proof of Theorem~\ref{thm:largelambda} for \texorpdfstring{$\alpha > 1$}{alpha>1}}\label{sec:largelambda2}
The proof uses a blocking argument. 
We show that, with probability tending to one as $\lambda\to\infty$, a site visited by the process will first increase its odometer to a certain amount, taking advantage of the large value of $\lambda$. This will occur before any particle can jump out of the site. When the odometer reaches this level, then the death rate is large  
enough and overwhelms the jumping probability, ensuring that not particle ever jumps out of the site. Consequently, such sites, which will be  called \emph{black holes}, will not send any particle to its neighbours. A simple percolation argument will imply that there will be a blocking contour around the origin of black holes, and the proof is completed by showing that when constrained to any finite set of sites, the BRWSE dies out almost surely. 

Let $\alpha > 1$ and $\varrho > 0$, and set $$
   m_\lambda=\lambda^{1/\alpha}.
$$
In addition to the variables used in the construction of the process in Section~\ref{sec:construction}, consider the sequence of birth or jump events at $v$. Conditional on such an event, it is a birth with probability $\lambda/(1+\lambda)$ and a jump with probability $1/(1+\lambda)$. Let $(B_i^v)_{i\geq1}$ be the corresponding stack of Bernoulli random variables, with $B_i^v=1$ denoting a birth. We use $(B_i^v)_{i\geq 1}$ until $m_\lambda$ elements of this stack are used; note that, at that time, the odometer at $v$ is at least $\sum_{i=1}^{m_\lambda}B_i^v$. 
After the $m_\lambda$-th birth at $v$, we disregard any unused $Y_i^v$ with $i<m_\lambda$ and use the stack $(Y_i^v)_{i\geq m_\lambda}$ of i.i.d.\ uniform $[0,1]$ random variables introduced in Section~\ref{sec:largelambda1}: if an event is not a birth event when the odometer value is $r$, the particle jumps precisely when $Y_i^v\leq(1+\varrho r^\alpha)^{-1}$. 

Define
\begin{align*}
   \mathcal E_v^{(1)}
   =\bigcap_{i\leq m_\lambda}\{B_i^v=1\} 
   \quad\text{and} \quad
   \mathcal E_v^{(2)}
   =\bigcap_{i\geq m_\lambda}\left\{
   Y_i^v\geq
   \frac{1}{1+\varrho (i/2)^\alpha}
   \right\}.
\end{align*}

We call $v$ a \emph{black hole} if 
$\mathcal E _v = \mathcal E^{(1)}_v\cap \mathcal E^{(2)}_v$ 
holds, and a \emph{jumping site} otherwise. By construction, the events $(\mathcal E _v)_v$ are i.i.d.
We will show that $\displaystyle \lim_{\lambda \rightarrow \infty}\mathbb{P}(\mathcal E _v^c) = 0$.

\begin{lemma}\label{lem:black-hole}
Let $v$ be a site. If $\mathcal E _v$ holds, no particle ever jumps out of $v$.
\end{lemma}
\begin{proof}
   Note that $\mathcal E_v^{(1)}$ implies that there are no jumps out of $v$ until the $m_\lambda$-th birth happens at $v$. When the $m_\lambda$-th birth occurs, the number of events that took place at $v$ is at least $m_\lambda$, so we will examine $Y_i^v$ from some $i> m_\lambda$. From that time onwards, using Lemma~\ref{lem:odometerprop} we have that at the $i$-th event at $v$, the odometer is at least $i/2$, and $\mathcal E_v^{(2)}$ implies that there cannot be a jump. 
\end{proof}

We will also need an auxiliary lemma saying that the process cannot survive for $\alpha>1$ in a finite graph.

\begin{lemma}\label{lem:finite graph}
    Let $G=(V,E)$ be a finite graph with two distinguished vertices: an origin and a sink. Start with any configuration of particles with finitely many particles, and evolve the process as a BRWSE with the modification that particles are killed instantaneously upon visiting the sink. Then, for $\alpha>1$ and any $\lambda>0$ and $\varrho>0$, the population gets extinct almost surely.
\end{lemma}
\begin{proof}
    Let $v\in V$. The expected number of births in $v$ and jumps out of $v$ is at most 
    $$
       \sum_{i\geq 1}\frac{1+\lambda}{1+\lambda+\varrho (i/2)^\alpha}<\infty,
    $$
    where we applied Lemma~\ref{lem:odometerprop}. Therefore, almost surely, for any vertex $v\in V$ the number of births and jumps out of $v$ is finite almost surely. This implies that after a finite time, only death events can take place in $G$, hence the population becomes extinct almost surely.
\end{proof}

\begin{proof}[Proof of Theorem~\ref{thm:largelambda} for $\alpha>1$]
First,
\[
\mathbb P(\mathcal E_v^{(1)})
=\left(\frac{\lambda}{1+\lambda}\right)^{m_\lambda}
\geq \left(1-\frac{1}{\lambda}\right)^{m_\lambda}
\geq 1-\frac{m_\lambda}{\lambda}.
\]
Since $m_\lambda/\lambda\to0$ when $\alpha>1$, we have
\begin{align}
    \lim_{\lambda \rightarrow \infty} \mathbb{P}(\mathcal E_v^{(1)}) = 1.
    \label{eq:black-hole-event-one}
\end{align}

Next, by independence of the $(Y_i^v)$,
\begin{align*}
\mathbb P(\mathcal E_v^{(2)})
&=\prod_{i\geq m_\lambda}
  \left(1-\frac{1}{
  1+\varrho (i/2)^\alpha}\right)\\
&\geq 1-\sum_{i>m_\lambda}\frac{1}{
  1+\varrho (i/2)^\alpha}\\
&\geq 1-\frac{2^\alpha}{
  \varrho (\alpha-1) m_\lambda^{\alpha-1}}\to 1.
\end{align*}
Thus
\begin{align}
\lim_{\lambda \rightarrow \infty}\mathbb{P}(\mathcal E_v^{(2)})= 1.
\label{eq:black-hole-event-two}
\end{align}
Combining \eqref{eq:black-hole-event-one} and \eqref{eq:black-hole-event-two} gives
$\lim_{\lambda\to\infty}\mathbb P(\mathcal E_v)=1$.
Since $p_c(G)>0$, there exists $\lambda_0>0$ such that, for every $\lambda>\lambda_0$, the jumping sites form a subcritical Bernoulli site-percolation process. Therefore, the origin is almost surely separated from infinity by a cluster of black holes. Lemma~\ref{lem:black-hole} shows that the BRWSE cannot leave this finite set and Lemma~\ref{lem:finite graph} gives that the population becomes extinct in this finite set almost surely.
\end{proof}


\begin{remark}
The same proof applies to an increasing death-rate function
$f(\Psi_t(v))$, provided that $\sum_{i\geq1}f(i)^{-1}<\infty$.
\end{remark}

\begin{remark}
The threshold $\Lambda_{\alpha,\varrho}$ such that for $\lambda \geq \Lambda_{\alpha,\varrho}$, $\mathbb P(PS)> 0$ in the case $\alpha < 1$, can be chosen non-increasing in
$\varrho$.
\end{remark}

\section{Non-monotone phase transition for \texorpdfstring{$\alpha > 1$}{alpha>1}: proof of Theorem~\ref{thm:intermediate}}\label{sec:intermediate}
The strategy is to show that the odometer of a given site is likely to be between 
\begin{align}
   m_\varrho=c\varrho^{-1/\alpha}
   \quad\text{and}\quad
   M_\varrho=C\varrho^{-1/\alpha},
   \label{eq:ms}
\end{align}
for some positive constants $0<c<C$ with $C>1$. We note that $c$ is very much arbitrary, while $C$ needs to be taken large enough with respect to $\alpha$ and the graph $G$. Importantly, $C$ does not depend on $\varrho$ or $\lambda$.  
We assume $m_\varrho$ and $M_\varrho$ are integers.

The idea is to show that in a good site $v$, when $v$ is visited by a particle, its odometer goes up to at least $m_\varrho$ and never exceeds $M_\varrho$, and the same holds at each of $v$'s neighbours. This guarantees that $v$ does not receive too many particles from its neighbours, which helps showing that the odometer of $v$ remains inside this interval. Having the odometer of $v$ large enough guarantees that not only $v$ is visited by many particles but also that eventually $v$'s death rate is large enough to prevent its odometer to raise too much. On the other hand, keeping the odometer of $v$ small enough ensures that $v$'s death rate is not too large, allowing at least one particle to jump out of $v$ towards each of $v$'s neighbours. With this, an infinite path of good sites implies the survival of the BRWSE.

Now, for $\lambda>1+c^\alpha$, define
\[
    p_\lambda=\frac{\lambda}{1+\lambda+c^\alpha}>\frac12.
\]
For all site $v$, let $(Z_k^v)_{k\geq0}$ be the nearest-neighbour random walk on $\mathbb Z$
started from $Z_0^v=1$ and whose increments are determined by the stack
$(U_k^v)_k$ as follows: 
$$Z_k = \displaystyle \sum_{j=1}^k(2\mathbbm{1} \lr{U_j^v<p_\lambda}-1)$$
Then we set,
\[
    Z_{k+1}^v-Z_k^v
    =
    \begin{cases}
        +1, & U_{k+1}^v\leq p_\lambda,\\
        -1, & U_{k+1}^v>p_\lambda.
    \end{cases}
\]
The walk is stopped when it first reaches either $0$ or $m_\varrho$. 

Set 
\[
    b=\left(\frac{2\lambda}{\varrho}\right)^{1/\alpha},
    \quad
    a=
    b+d\sqrt{C}\varrho^{-\frac{1}{\alpha}}, \quad  \tau = \inf\{t \colon \Psi_t(v) \geq b\}.
\]
We assume $a$ and $b$ are integers.

Let $W^v$ be the random walk on $[0,\infty)$, absorbed at $0$,
started from $a$,
and which at each step jumps up by $1$ with probability $1/3$, otherwise it jumps down by $1$. 
We couple $W^v$ with the variables $U^v$'s drawn after the stopping time $\tau_v(b) = \inf\{u \colon \Psi_u(v) \geq b\}$, such that if $U^v_{k_0}$ is the variable at the top of the pile at the time  $\tau_v(b)$, for all $i\geq 0$, 
$$W^v_i = \left(a + \displaystyle \sum_{j=1}^i\left(2\mathbbm 1(U^v_{j+k_0}<1/3)-1\right)\right)\mathbbm 1(\forall j < i, W^v_j > 0).$$
This is well defined and $W^v$ is independent from $\mathcal A_v$ since the random variables $U^v$ are i.i.d. 
Once the odometer is at least $b$, the death rate is at least
\[
    \varrho b^\alpha=2\lambda.
\]
Hence, the conditional probability of a branching event is at most
\[
    \frac{\lambda}{1+\lambda+2\lambda}
    =
    \frac{\lambda}{1+3\lambda}
    <\frac13.
\]
Let $\kappa_v=\inf\{k\geq0:W^v_k = 0\}$, and let
$N_v$
be the number of upward jumps made by $W^v$ before it reaches $0$.
The number of branching events at $v$ happening after $\tau$ is stochastically
dominated by $N_v$.

Define the following events :
\begin{align*}
  \mathcal{E}_v^{(1)} &= \left\{\sum_{i=1}^{\infty}\mathbbm{1}\lr{Y_i^v \leq \frac{1}{1+\varrho i^\alpha}} \leq \sqrt{C}\varrho^{-\frac{1}{\alpha}}\right\},\\
  \mathcal E_v^{(2)}
    &=
    \left\{
        Z^v\text{ reaches }m_\varrho\text{ before }0
    \right\},\\
     \mathcal E_v^{(3)} & =
    \left\{
        W^v\text{ reaches }0\text{ before }2a
    \right\},\\
    \mathcal E_v^{(4)}
    &=
    \left\{
        N_v
        \leq
        C^{1/4}a
    \right\},\\
    \mathcal E_v^{(5)}
    &=
    \left\{
        \sum_{i=1}^{m_\varrho}
        \mathbbm 1\left(
            Y_i^v\leq\frac{1}{1+C^\alpha}
        \right)
        \geq
        \frac{m_\varrho}{2(1+C^\alpha)}
    \right\},\\
    \mathcal E_v^{(6)}
    & =
    \left\{
        \text{the first }
        \frac{m_\varrho}{2(1+C^\alpha)}
        \text{ elements of }\mathcal J^v
        \text{ contain every neighbour of }v
    \right\}.
\end{align*}

The event $\mathcal E_v^{(1)}$ ensures that $v$ does not send "too much particles" to its neighbours, $\mathcal E_v^{(2)}$ ensures the population at $v$ gets large enough so that the death rate becomes large, while $\mathcal E_v^{(3)}$ and $\mathcal E_v^{(4)}$ are used to derive an upper bound on $\Psi_\star(v)$.
Finally, $\mathcal E_v^{(5)}$ ensures that enough particles are still jumping out of $v$, and  
$\mathcal E_v^{(6)}$ guarantees that $v$ sends particles to all of its neighbours.
Note that, for a given $v$ and  all $\ell \in \{1,...,6\}$, $(\mathcal E^{(\ell)}_v)_{v\in V}$ are i.i.d.

We say that $v$ is \emph{good} if the event below holds:
\[
    \mathcal E_v
    =
    \left(
        \bigcap_{v'\sim v}\mathcal E_{v'}^{(1)}
    \right)
    \cap
    \bigcap_{\ell=2}^{6}\mathcal E_v^{(\ell)}.
\]

\begin{lemma}
\label{lem:intermediate-good-sites}
If the origin belongs to an infinite cluster of good sites, then $PS$ holds.
\end{lemma}

\begin{proof}
We show that, if $v$ is good and $v$ receives a
particle, then $v$ sends at least a particle to each of its neighbours. 
Let then $v$ be a \emph{good} site. 
First, $\mathcal E_{v'}^{(1)}$ implies that each neighbour $v'$ of $v$ sends
at most $\sqrt{C}\varrho^{-1/\alpha}$ particles in total. Since the degree of $v$
is at most $d$,
the total number of particles that jump onto $v$ is at most $d\sqrt{C}\varrho^{-1/\alpha}$.

As long as $\Psi_v(t)$ is at most $m_\varrho$, the death rate on it is at most
\[
    \varrho m_\varrho^\alpha\leq c^\alpha,
\]
and then $(\xi_t(v))_{t\leq \inf\{u\colon  \Psi_u(v) \geq m\}}$ dominates $\left(Z^v_{k^v_t}\right)_{t\leq \inf\{u\colon \Psi_u(v) \geq m\}}$ where $k^v_t$ is the number of variables $(U^v_i)$ drawn in $U^v$ up to time $t$. Therefore, if $v$ is visited and
$\mathcal E_v^{(2)}$ occurs, then
\[
    \Psi_\star(v)\geq m_\varrho.
\]

Since the population $\xi$ is smaller than the odometer $\Psi$ and $v$ is good implies that 
$$
  \Psi_t(v) \leq d\sqrt{C}\varrho^{-1/\alpha}+ B_t,
$$ 
thus $\left(\xi_t(v)\right)_{t\geq \inf\{u\colon \Psi_u(v)\geq b\}}$ is dominated by the walk $\left(W^v_{n^v_t}\right)_{t\geq \inf\{u\colon \Psi_u(v)\geq b\}}$, where $n^v_t$ is the number of variables $U^v$ drawn between the times $\inf\{u\colon \Psi_u(v)\geq b\}$ and $t$.

Therefore, on
$\mathcal E_v^{(3)}$, the population does not reach the level $2a$. Moreover,
the total odometer satisfies
$\Psi_\star(v)\leq a + N_v$.
Consequently, on
$\left(
        \bigcap_{v'\sim v}\mathcal E_{v'}^{(1)}
    \right)
    \cap\mathcal E_v^{(3)}
    \cap\mathcal E_v^{(4)}$, we have
\begin{align*}
    \Psi_\star(v)
    & \leq
      (1+C^{1/4})a\\
    & \leq
      (1+C^{1/4})\lr{(2\lambda)^{1/\alpha}\varrho^{-1/\alpha}+d\sqrt{C}\varrho^{-1/\alpha}}\\
    & \leq C \rho^{-1/\alpha},
\end{align*}
for $C$ large enough. 
Thus, if $v$ is good and visited,
\[
    m_\varrho
    \leq
    \Psi_\star(v)
    \leq
    M_\varrho.
\]

At least $m_\varrho$ elements of the stack $(Y_i^v)_i$ are therefore
examined. While these elements are examined, the odometer is at most
$M_\varrho$, so the conditional probability of a jump rather
than a death is at least
\[
    \frac{1}{1+\varrho M_\varrho^\alpha}
    =
    \frac{1}{1+C^\alpha}.
\]
The event $\mathcal E_v^{(5)}$ consequently guarantees that at least
\[
        \frac{m_\varrho}{2(1+C^\alpha)}
\]
particles jump out of $v$. Finally, $\mathcal E_v^{(6)}$ guarantees that
these particles are sent to all neighbours of $v$.

It follows inductively that, if the origin lies in an infinite cluster of
good sites, every site in that cluster is eventually visited. Hence the
population survives.
\end{proof}

\begin{proof}[Proof of Theorem~\ref{thm:intermediate}]
It remains to show that the probability that a site is good can be made
larger than $p_c$ uniformly for $\lambda$ in a non-empty bounded interval.

For each site $v$, let $\mathcal A_v$ be the $\sigma$-algebra generated by
the stacks of random variables attached to sites at graph distance at least $3$
from $v$. The event $\mathcal E_v$ depends only on the variables attached to
$v$ and its neighbours, and is therefore independent of $\mathcal A_v$.
Let $\delta > 0 $ be arbitrary.
We first control $\mathcal E_v^{(1)}$. Let
\[
    S_v
    =
    \sum_{i=1}^{\infty}
    \mathbbm 1\left(
        Y_i^v\leq\frac{1}{1+\varrho i^\alpha}
    \right).
\]
Since $\alpha >1$ the $\mathbb E[S_v]$ converges, and choosing $C$ large enough, we can obtain the bound 
\begin{align*}
    \mathbb E[S_v]
    =
    \sum_{i=1}^{\infty}\frac{1}{1+\varrho i^\alpha}
    \leq
    \frac{\sqrt{C}}{2}\varrho^{-1/\alpha}.
\end{align*}
Therefore, by Markov inequality, 
\begin{align}
    \mathbb P\left((\mathcal E_v^{(1)})^c\right)
    &\leq \frac{2\sum_{i=1}^{\infty}\frac{1}{1+\varrho i^\alpha}}{\sqrt{C}\varrho^{-1/\alpha}}, \nonumber\\
    &\underset{\varrho \rightarrow 0}\propto \frac{1}{\sqrt{C}}.
    \label{eq:intermediate-E1}
\end{align}

Since the degree is at most $d$, it follows
\[
   \displaystyle \lim_{C\rightarrow \infty} \lim_{\varrho \rightarrow 0}\mathbb P\left(
        \bigcap_{v'\sim v}\mathcal E_{v'}^{(1)}
    \right)
 =1.
\]

We next control $\mathcal E_v^{(2)}$. The classical gambler's-ruin formula
gives
\[
    \mathbb P(\mathcal E_v^{(2)})
    =
    \frac{1-r_\lambda}{1-r_\lambda^{m_\varrho}},
    \qquad
    r_\lambda=\frac{1-p_\lambda}{p_\lambda}
    =\frac{1+c^\alpha}{\lambda}.
\]
Choose $\lambda_1>1+c^\alpha$ sufficiently large that
\[
    1-\frac{1+c^\alpha}{\lambda_1}>1-\delta.
\]
Then, uniformly for $\lambda\geq\lambda_1$,
\begin{equation}
    \liminf_{\varrho\downarrow0}
    \mathbb P(\mathcal E_v^{(2)})
    \geq
    1-\frac{1+c^\alpha}{\lambda_1}
    >
    1-\delta.
    \label{eq:intermediate-E2}
\end{equation}

For $\mathcal E_v^{(3)}$, the gambler's-ruin formula for the walk with
upward probability $1/3$ and downward probability $2/3$ yields
\[
    \mathbb P(\mathcal E_v^{(3)})
    =
    \frac{2^{2a}-2^{a}}{2^{2a}-1}.
\]
For $\lambda$ in any fixed compact interval
$[\lambda_1,\lambda_2]$, we have
$$
    2a-a
    =
    \left((2\lambda)^{1/\alpha}+d\sqrt{C}\right)\varrho^{-1/\alpha}
    \longrightarrow\infty,
$$
uniformly as $\varrho\downarrow0$. Hence
\begin{equation}
    \lim_{\varrho\downarrow0}
    \inf_{\lambda\in[\lambda_1,\lambda_2]}
    \mathbb P(\mathcal E_v^{(3)})
    =1.
    \label{eq:intermediate-E3}
\end{equation}

The expected absorption time of the walk $W_v$ is at most
\[
    \frac{a}{(2/3)-(1/3)}
    =
    3a.
\]
In particular,
\[
    \mathbb E[N_v]\leq3a.
\]
Therefore, by Markov's inequality, it is possible to take $C$ large enough such that : 
\begin{equation}
    \mathbb P\left((\mathcal E_v^{(4)})^c\right)
    \leq\delta,
    \qquad
    \mathbb P(\mathcal E_v^{(4)})\geq1-\delta.
    \label{eq:intermediate-E4}
\end{equation}

The random variable appearing in $\mathcal E_v^{(5)}$ is binomial with
parameters $m_\varrho$ and $(1+C^\alpha)^{-1}$. A standard Chernoff bound
gives
\begin{align}
    \mathbb P\left((\mathcal E_v^{(5)})^c\right)
    &\leq
    \exp\left\{
        -\frac{m_\varrho}{8(1+C^\alpha)}
    \right\}.
    \label{eq:intermediate-E5}
\end{align}
Since $m_\varrho\to\infty$ as $\varrho\downarrow0$,
\[
    \mathbb P(\mathcal E_v^{(5)})\longrightarrow1.
\]

Similarly,
\[
    \left\lfloor
        \frac{m_\varrho}{2(1+C^\alpha)}
    \right\rfloor
    \longrightarrow\infty.
\]
Since every neighbour of $v$ is selected with probability at least $1/d$ at
each use of the stack $\mathcal J^v$, a union bound gives
\begin{align}
    \mathbb P\left((\mathcal E_v^{(6)})^c\right)
    &\leq
    d\left(1-\frac1d\right)^{
        \left\lfloor
            m_\varrho/(2(1+C^\alpha))
        \right\rfloor},
    \label{eq:intermediate-E6}
\end{align}
and therefore
\[
    \mathbb P(\mathcal E_v^{(6)})\longrightarrow1.
\]

Fix any finite $\lambda_2>\lambda_1$. Taking $C$ large enough, by
\eqref{eq:intermediate-E1}--\eqref{eq:intermediate-E6}, there exists
$\varrho_0>0$ such that, for every
$\lambda\in[\lambda_1,\lambda_2]$ and every $\varrho<\varrho_0$,
each of the following six events has conditional probability at least
$1-\delta$ given $\mathcal A_v$:
\[
    \bigcap_{v'\sim v}\mathcal E_{v'}^{(1)},
    \qquad
    \mathcal E_v^{(2)},\ldots,\mathcal E_v^{(6)}.
\]
Consequently, by the union bound,
\[
    \mathbb P(\mathcal E_v\mid\mathcal A_v)
    \geq1-6\delta.
\]
Now $\delta>0$ was arbitrary. Given the graph $G$, we can find a $\delta>0$ small enough so that by Liggett--Schonmann--Stacey~\cite{LSS97}, good sites are stochastically dominated by supercritical percolation in $G$. Thus, with positive probability, the origin belongs to an
infinite cluster of good sites. Lemma~\ref{lem:intermediate-good-sites} then
implies
\[
    \mathbb P_{\lambda,\varrho,\alpha}(PS)>0
\]
for every $\lambda\in(\lambda_1,\lambda_2)$ and every
$\varrho\in(0,\varrho_0)$, completing the proof.
\end{proof}

\section{Proof of Theorem~\ref{thm:largeepsilon}\label{sec:largepsilon}: Lower bound on \texorpdfstring{$\varrho$}{varrho} for extinction}\label{Theorem 3}
We will assume that $\lambda>\varrho$, otherwise we already know the BRWSE becomes extinct. We will cut this proof in several subsections to make it easier to follow.

\subsection{Labelization}\label{subsec:labelization}
We first start by ``labeling'' particles with numbers in $\mathbb N$. For a particle $x$, we note $l_x(t)$ its label at time $t$. 
We define the set $F_0$ which is the singleton of the particle starting at the origin. We give the label $0$ to the particle at the origin. For the rest of the process, when a particle with the label $n \in \mathbb{N}$ branches, we also give the label $n$ to the newborn particle. And when a particle with the number $n$ jumps at time $t$, we change its label to $n+1$, and we also add this particle to the set $F_{n+1}$.  Formally, 
$$
   \forall n\geq 1, 
   F_n = \{\text{particles }x \colon \exists r< u \text{ s.t. } l_x(r) = n-1 \text{ and } l_x(u) = n\}.$$

 The label $n$ associated to a particle determines then the number of sites it or its ancestors have jumped onto. The set $F_n$ can be understood as the set of particles who have changed their labels to $n$ by jumping.
We also note that for all $n$, 
$$L_n = \{\text{particles }x \colon \exists t \text{ with }l_x(t) = n \},$$ 
the set of all the particles which had the label $n$ at some point.
For all $n \in \mathbb{N}$, we denote \begin{align}\label{def:fn}f_n =|F_n|.\end{align}
We write, for a particle $x$, $$b(x)\text{ the birth time of $x$}.$$  
We have the following lemma. Recall that we are assuming $\lambda>\varrho$, which implies that $K>1$ in the lemma below.
\begin{lemma}[Population control in bounded area]\label{Bounded area} 
Write $K = \left(\frac{3(\lambda+1)}{\varrho}\right)^\frac{1}{\alpha}$ and assume that $K\geq 1$. 
Let $S \subseteq V$ be a finite set containing the origin $O$,
and write $s = |S|$.

Initially, color the particle at the origin blue. Whenever a
particle branches, its offspring inherits its color. Whenever
a blue particle jumps out of $S$, it becomes yellow and remains
yellow thereafter, even if it subsequently returns to $S$.

For each $v \in S$, let $M_t(v)$ denote the total number of
branching events at $v$ and jumps out of $v$ performed by blue
particles up to time $t$, including jumps that leave $S$.

Then, whenever $K\geq 1$ we have 
\[
    \mathbb{E}\left[\sum_{v \in S} M_\infty(v)\right]
    \leq 4Ks,
\]
where $M_\infty(v) = \displaystyle \lim_{t \to \infty} M_t(v)$.
\end{lemma}
\begin{proof}

We write $S = \{v_1, ..., v_s\}$.
Since $M_t(v)$ is non-decreasing  in $t$, $$M_\infty(v) = \displaystyle \lim_{t \rightarrow \infty}M_t(v)$$ exists.

For all $v$, we pose the stopping time $\tau_v = \displaystyle \inf_{\Psi_{v}(t) \geq K}t$.
The value $K$ is chosen in such way that for each particle, the expectation of the total population of a Bienaym\'e-Galton-Watson tree starting with $1$ particle and with death rate $\varrho K^\alpha $ and branching rate $\lambda +1$ (the $+1$ is to count jumps as a branching) is $2$.
We will split $\displaystyle \sum_{v\in S}M(v)$ in the following way: 
\begin{align}
    \displaystyle \sum_{v\in S}M(v) = A_S + B_S
\end{align}
With $A_S$ being the set of branchings or jumps made by blue particles such that if they happened on $v\in S$, they happened before or at $\tau_v$; and let $B_S$ be the other branchings and jumps.

Since $\varrho K^\alpha = 3(\lambda+1)$, whenever
the odometer at a site is at least $K$, the death rate
of each particle at that site is at least three times
its combined branching and jump rate.
Consequently, denoting by $D_S(t)$ the total number of
deaths of blue particles up to time $t$ and $B_S(t)$ the value of $B_S$ at time $t$, a comparison
of the corresponding intensities gives
\[
    \mathbb{E}[B_S(t)] \leq \frac{1}{3}\mathbb{E}[D_t].
\]
Since Lemma~\ref{lem:odometerprop} gives $A_S(t)\leq 2Ks$ for all $t$, where $A_S(t)$ is the value of $A_S$ at time $t$, and using that $D_S(t)\leq 1+A_S(t)+B_S(t)$, we have that 
$$
   \mathbb{E}[A_S(t)+B_S(t)] \leq  2Ks + \frac{\mathbb{E}[D_S(t)]}{3}
   \leq 2Ks + \frac13 + \frac{\mathbb{E}[A_S(t)+B_S(t)]}{3}.
$$
The proof follows by reorganizing the inequality above  and taking $t\to\infty$.
\end{proof}

Lemma \ref{Bounded area} implies that, for all $n<\infty$, since the particle with label $n$ are confined in $\mathbb B_1(O,n)$, $f_n$ is finite almost surely and integrable.

\subsection{Local construction of the BRWSE}\label{subsec:localconstruction}

Given two particles $x$ and $y\in D(x)$, we say that the lineage $x\to y$ satisfies level $n$ if all the descendants of $x$ that are ancestors of $y$, including $y$, belong to $L_n$ and are born after $x$ acquired level $n$; for $y=x$ we say that $x\to x$ satisfies level $n$ if and only if $x\in L_n$.
Then, for a particle $x\in F_n$, we denote 
$$L(x,n) = \{y\in D(x) \colon x\to y \text{ satisfies level $n$}\}.$$
Let $v_{x,n}$ be the site where $x$ acquired label $n$. Note that all the particles in $L(x,n)\setminus\{x\}$ are born on $v_{x,n}$.

We will need to change the construction of the BRWSE.
To each site $v$, we associate a family of independent Poisson Point Process on $\mathbb R_+$, $(N_{i,n}^v)_{i,n}$, of parameter $1$. For each of these processes, we color the points as \textit{jumping points} with probability $\frac{1}{\lambda+1}$ and as $\textit{branching point}$ with probability $\frac{\lambda}{\lambda +1}$. To each of the jumping points of these processes we associate a uniformly random neighbour of $v$.
 We introduce the function 
 $$\ell(z)=\ln\lr{1+\frac{\lambda+1}{\varrho z^\alpha}}.$$ 
 This function is chosen in such a way that : 
\begin{align}\label{ellproperty}
    \forall y \in \mathbb R_+, \forall \psi \in \mathbb R_+, \mathbb P(N_{i,n}^v(y + \ell(\psi))-N_{i,n}^v(y) = 0) = \frac{\varrho \psi^\alpha}{1+\lambda + \varrho \psi^\alpha}
\end{align}
To each site $v$ we associate then a list of \textit{local lineage}  $((v,i,n))_{i,n\in \mathbb N}$. 

Each of these local lineages $(v,i,n)$ is associated to the Poisson Point Process $N_{i,n}^v$. The local lineages may be \textit{activated} or not. They are activated one after the other each time a particle jumps on $v$. The sets $(v,i,n)$ contain particles at each time $t$: at the $i^{th}$ jump on $v$ from a particle with label $n$ when getting on $v$ (we consider the label $n$ the particles has after it jumps), the local lineage $(v,i,n)$ is \textit{activated}.
Each time a particle $x$ jumps onto $v$, it activates a new local lineage, and we may then at each time partition the particles on $v$ by local lineages. These local lineages are determined by the ancestors $(x_{v,i,k})_{i,k\in \mathbb N} \in \left(\displaystyle \bigcup_{n\geq 0}F_n\right)^\mathbb N $ of such a local lineage, that we rank by their order of arrival on $v$. Then, when a particle $y$ is born on $v$, it is added to the local lineage of its father.

We write $y\in (v,i,n)$ if the local lineage of $y$ is $(v,i,n)$.

Now we construct the process on $v$ : 
All the \text{BRWSE} is characterized by the inner events and the sites on which particles jump onto. In this construction, we keep the delays between inner events as done in section \ref{sec:construction}, but we change how we determine the fate of particles when an inner event occurs.

For all $v, i,n$, we fix $$u_{i,n}^v(0) = 0.$$ 

At each time we have a inner event happening at time $t$ on $v$, we choose a particle $y$ on $v$, and we look at its local lineage. If the local lineage of the particle $y$ is $(v,i,n)$, we look at the Poisson Point Process $N^v_{i,n}$. 

Assume $y$ is the $j^{th}$ particle of the local lineage $(v,i,n)$ to be chosen, assuming that $u_{i,n}^v(j-1)$ is constructed, we will construct $u_{i,n}^v(j)$ and decide the fate of $y$.

We define $u_{i,n}^v(j)$ as : 
\begin{align}\label{uBRWSE}
    u_{i,n}^v(j) =& \inf \{u \in ]u_{i,n}^v(j-1), u_{i,n}^v(j-1)+\ell(\Psi_{\tau}(v))[ ,\  N_{i,n}^v(u)-N_{i,n}^v(u_{i,n}^v(j-1))\geq 1\}\nonumber\\& \wedge(u_{i,n}^v(j-1)+\ell(\Psi_{\tau}(v))) 
\end{align}

It is defined in such a way that : $\mathbb P(N_{i,n}^v(u_{i,n}^v(j-1)+\ell(\Psi_{\tau_k}(v)) - N_{i,n}^v(u_{i,n}^v(j-1)) = 0 = \frac{\varrho V_{\tau_k}^\alpha(v)}{\lambda +1 +\varrho \Psi_{\tau_k}^\alpha(v)}$
If $u_{i,n}^v(j) = u_{i,n}^v(j-1)+\ell(V_{\tau_k})$, then the particle $y$ dies. Otherwise, there is a point in $N_{i,n}^v$ at time $u_{i,n}(j)$. If this point is a branching point, a new particle is added to $v$ and it will belong to the local lineage $(v,i',n)$. If the point is a jumping point, we look at the neigbour $v'$ of $v$ with which it is associated and the particle $y$ jumps onto $v'$ where it will activate the next local lineage in the pile $((v',j))_j$. If this particle $y$ ever come back to $v$ it will activate a new local lineage in $((v,i,n))_{i,n}$.

The absence of memory, and the construction of $\ell$ allows this construction to correspond to our process.

We will also define a \textit{tower} $T^v_{i,n}$  by : $$T^v_{i,n} = \sup\{\text{$u_{i,n}^v(j)$ constructed in the BRWSE}\} \in  [0,\infty].$$

\subsection{Stochastic domination}\label{subsec:BRWFE}
Now, we will construct another process that we will call : \textit{branching random walk with family exhaustion} (BRWFE) and that we will be coupled with the BRWSE constructed in \ref{subsec:localconstruction}.

We use the same labelization introduced in \ref{subsec:labelization}, replacing respectively, 
$f_n, F_n, L_n, L(x,n)$ by $\widetilde f_n\widetilde F_n, \widetilde L_n$ and $\widetilde L(x,n)$.

The BRWFE starts with one particle at the site $0$ and 
At each time $t$, we denote $\widetilde I_t(v)$ the set of local lineages having been created on $v$ by time $t$ by the BRWFE.  For each local lineage $(v,i,n)$, we denote $\widetilde \Psi_t(v,i,n)$ the number of particles in the BRWFE in the local lineage $(v,i,n)$ having been on $v$ at time $t$. Particles are then chosen on sites according to the construction in \ref{sec:construction} by replacing $\Psi_t(v)$ by $\displaystyle \sum_{(v,i,n)\in I_t(v)}\widetilde \Psi_t(v,i,n)$.

For all site $v$, for all $i,n> 0$, we define, $$\widetilde u_{i,n}^v(0) = 0$$
When we choose a particle $y$ at time $t$ in the BRWFE to have its fate decided, as in the previous construction, we look at its local lineage. 
If the local lineage is $(v,i,n)$ and $y$ is the $j^{th}$ particle of this local lineage to have been chosen in this process we assume $\widetilde u_{i,n}^v(j-1)$ constructed.
We define then $\widetilde u_{i,n}^v(j)$ as : 
\begin{align}\label{uBRWFE}\widetilde u_{i,n}^v(j) &= \nonumber\\
& \inf \{u \in (\widetilde u_{i,n}^v(j-1), \widetilde u^v_{i,n}(j-1)+\ell(\widetilde \Psi_{t}(v,i,n))) \nonumber\\ & \ \ \ \ \ \ \ \ , N_{i,n}^v(u)-N_{i,n}^v(\widetilde u_{i,n}^v(j-1))\geq 1\}\wedge(\widetilde u_{i,n}^v(j-1)+\ell(\widetilde \Psi_{t}(v,i,n))
\end{align}
Again, if $\widetilde u_{i,n}^v(j) =\widetilde  u_{i,n}^v(j-1)+\ell(\Psi_{t}(v,i,n)$, the particle $y$ dies. Otherwise, it means that $N_{i,n}^v(\widetilde u_{i,n}^v(j)^+)-N_{i,n}^v(\widetilde u_{i,n}^v(j)^-) = 1$, and we have then a point of $N_{i,n}^v$ at $\widetilde u_{i,n}^v(j)$. If this is branching point, we add a new particle on $v$ which will belong to the local lineage $(v,i,n)$ and then $\widetilde \Psi_{t+}(v,i,n) = \widetilde \Psi_{t-}(v,i,n)+1$. If the point is a jumping point, the particle $y$ jumps on the neighbour $v'$ of $v$ associated to this point and activates a new local lineage on $v'$ (as in the local construction \ref{subsec:localconstruction} of the BRWSE).

In particular, if the local lineage $(v,i,n)$ has been activated by a particle $\widetilde x_{i,n}$ jumping onto $v$ in the BRWFE with label $n$, the odometer $\widetilde \Psi_t(v,i,n)$ depends only on the births in the BRWFE in the local lineage $(v,i,n)$.

Thus, the process BRWFE is well constructed
We may also construct the same tower $\widetilde T^v_{i,n}$ for the BRWFE :
$$\widetilde T^v_{i,n} = \sup\{\text{$\widetilde u_{i,n}^v(j)$ constructed in the BRWFE}\} \in  [0,\infty].$$

In particular, $\widetilde T^v_{i,n}$ is a function only of $N^v_{i,n}$

\begin{lemma}\label{BRWFE/BRWSE}
    If the population in the BRWFE extincts, then, the population extincts also in the BRWSE.
\end{lemma}
\begin{proof}

If the population extincts in the BRWFE it means, by absence of explosion, that we can surround the origin by sites $v$ such that, $$\widetilde T^v_{i,n} = 0$$

It is then enough to show that for all site $v$, for all $i$
$$ T^v_{i,n}\leq \widetilde T^v_{i,n}.$$ 

First of all, for all $(v,i,n)$, if we denote $k_0$ (resp.\ $\tilde k_0$) the largest index such that $u_{i,n}^v(k_0)$ (resp.\ $\tilde u_{i,n}^v(k_0)$) is constructed, for all $k\geq k_0$ (resp.\ $\tilde k_0$), we fix $u_{i,n}^v(k) = u_{i,n}^v(k_0)$ (resp.\ $\tilde u_{i,n}^v(k) = \tilde u_{i,n}^v(k_0)$).

We will prove something a bit stronger than the stated lemma.

We will show this assertion by recursivity on the family engendered by particles with some label.
If we denote $\mathbf F_n$ and $\widetilde{\mathbf F}_n$ the set of local lineages activated by particles with label (constructed in \ref{subsec:labelization}) $n$ respectively in the BRWSE and in the BRWFE, we state the followin recursivity hypothesis : 
\begin{align}\label{hypothesisdom}"\mathbf F_{n+1} \subset \widetilde{\mathbf F}_{n+1} \text{ and for all local lineage }(v,i,n)  \in \mathbf F_n, T^{v}_{i,n} \leq \widetilde T^v_{i,n}."\end{align}

For the label $0$ : In this case, we have only one tower, the tower $T^O_{1,0}$ to study.
Let us suppose that $T^O_{1,1-0} > \widetilde T^O_{1,0}$.
We denote $h$ the maximum number of steps made on the local lineage $(O,1,0)$ in the BRWSE or in the BRWFE, i.e.\ the maximum number of marks where a particle in the local lineage $(O,1,0)$ has been chosen on $O$ in the BRWSE or in the BRWFE.  Then, $$T^O_{1,0} = \displaystyle \sum_{j=1}^hu_{1,0}^O(j)-u_{1,0}^O(j-1).$$
We will then show that for all $j\leq h$, $$u_{1,0}^O(j) \leq \widetilde u_{1,0}^O(j).$$

If there exists $j$ such that $u^O_{1,0}(j) > \widetilde u^O_{1,0}(j)$, we denote $$j_0 = \inf\{j \geq 0 \vert u^O_{1,0}(j) > \widetilde u^O_{1,0}(j)\}.$$ 
For all $j$, we denote $b_{1,0}^O(j-1)$ and $\widetilde b_{1,0}^O(j-1)$ the number of branching points in $N^O_{1,0}$ respectively between $0$ and $u^O_{1,0}(j-1)$ and between $0$ and $\widetilde u^O_{1,0}(j-1)$ . 

By recursivity, for all $j< j_0$, $b_{1,0}^O(j-1) \leq \widetilde b_{1,0}^O(j-1)$ since $u^O_{1,0}(j-1) \leq \widetilde u^O_{1,0}(j-1)$, and in particular, 
$$b_{1,0}^O(j_0-1) = \widetilde b_{1,0}^O(j_0-1),$$
as by construction, $N_{1,0}^O(u^O_{1,0}(j_0)) \leq b_{1,0}^O(j_0-1)+1$.

For all $(v,i,n),j$, we denote $t^j_{(v,i,n)}$ and $\widetilde t^j_{(v,i,n)}$ the times respectively where the $u_{i,n}^v(j)$ and $\widetilde u_{i,n}^v(j)$ are constructed.

Since $\widetilde \Psi_{\widetilde t_{(O,1,0)}^j}(O,1) = \widetilde b_{1,0}^O(j-1)+1 $ and $\Psi_{t_{(O,1,0)}^j}(O) \geq b_{1,0}^O(j-1) +1$, since the function $\ell$ is decreasing, $$\ell\left(\Psi_{t_{(O,1,0)}^j}(O)\right) \leq \ell\left(\widetilde \Psi_{\widetilde t_{(O,1,0)}^j}(O,1,0)\right).$$
Then, by definition of $j_0 \ne 0$ (since $u^O_{1,0}(0) = \widetilde u_1^O(0) = 0$), $u^O_{1,0}(j_0-1)\leq \widetilde u^O_{1,0}(j_0-1)$, and we have as seen in figure $4$ : 
\begin{align}
     u^O_{1,0}(j_0-1) + \ell\left(\Psi_{t_{(O,1,0)}^{j_0}}(O)\right) \leq \widetilde u^O_{1,0}(j_0-1) + \ell\left(\widetilde \Psi_{\widetilde t_{(O,1,0)}^{j_0}}(O,1,0)\right)
\end{align}
Then, by construction of $u$, using \eqref{uBRWSE} and \eqref{uBRWFE} : 
\begin{align}
   \exists u_0 \in (\widetilde u^O_{1,0}(j_0-1), \widetilde u^O_{1,0}(j_0-1) + \ell(\widetilde \Psi_{\widetilde t_{(0,1),j_0}}(O,1))\ N_1^O(u_0)-N_1^O(\widetilde u^O_{1,0}(j_0-1) = 1
\end{align}
And then, $\widetilde u^O_{1,0}(j_0) = u_0$. But then, 
\begin{align}
   N_1^O(u_0)-N_1^O(u^O_{1,0}(j_0-1)) \geq N_1^O(u_0)-N_1^O(\widetilde u^O_{1,0}(j_0-1)) = 1
\end{align}
And by \eqref{uBRWSE}, $u^O_{1,0}(j_0) \leq u_0 = \widetilde u^O_{1,0}(j_0)$. 

Thus, for all $j$, $u^O_{1,0}(j) \leq \widetilde u^O_{1,0}(j)$.

This proves that $T^O_{1,0} \leq \widetilde T^O_{1,0}$ and that the number of particles sent by the local lineage $(O,1,0)$  on each neighbour of $O$ is larger in the BRWFE than in the BRWSE. Indeed, since the direction of the jump is associated to the jumping point and since the tower $\widetilde T_{1,0}^O$ is taller than $T_{1,0}^O$, more jumping points are visited in the BRWFE. Hence, there is more local lineage started by particles changing their label from $0$ to $1$ in the BRWFE than in the BRWSE and $\mathbf F_1 \subset \mathbf{ \widetilde F}_1$, since the jumps made in the BRWSE are also made in the BRWFE.

\begin{center}
    \includegraphics[scale = 0.5]{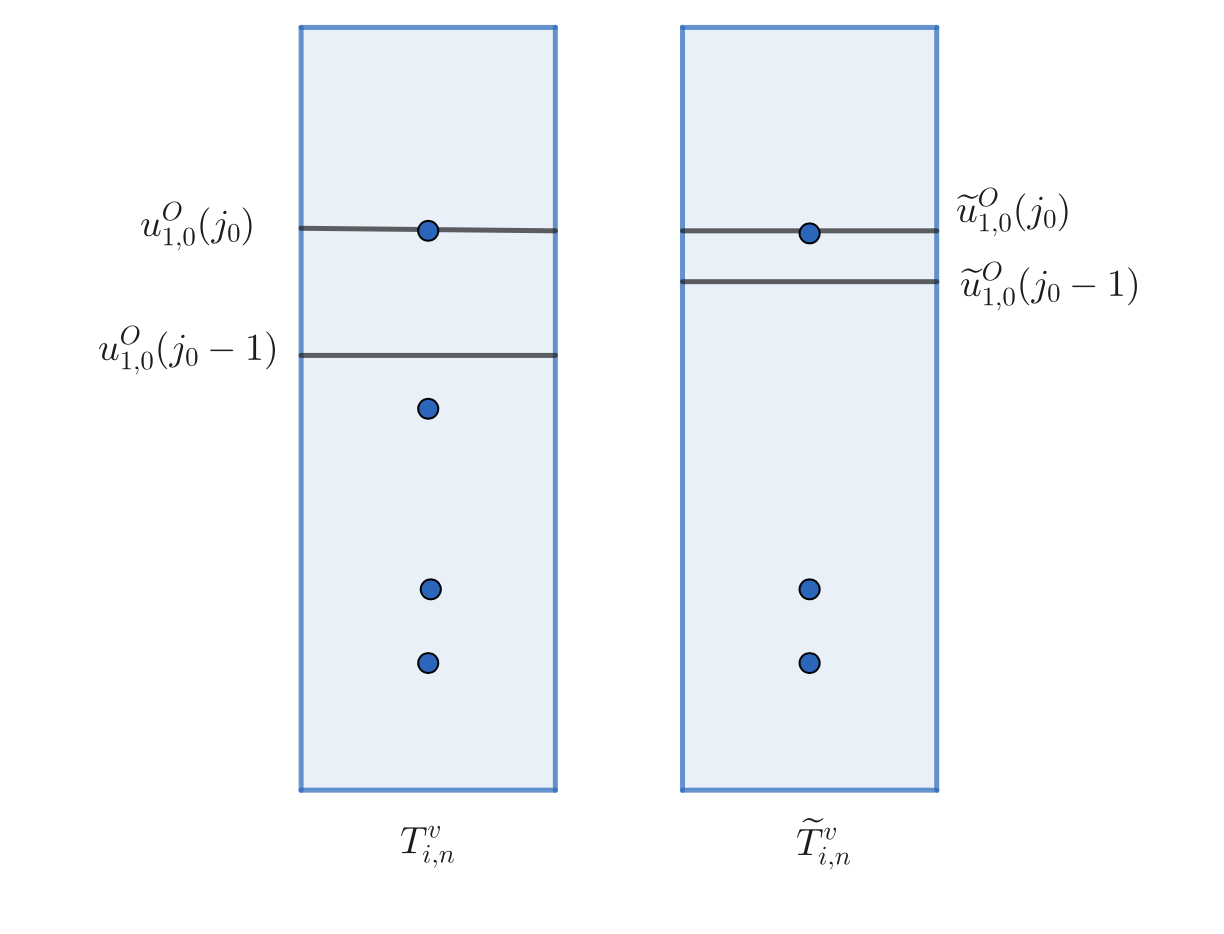}\\
    Fig. $4$. Comparison between the tower in BRWSE and BRWFE.
\end{center}

Now, Let suppose the hypothesis (\ref{hypothesisdom}) true for $n-1$. 

Then, the recursivity is the same than the initialization, using the fact that each local lineage $(v,i,n)$ 'activated'  by a particle with label $n$ in the BRWSE will be also activated by a particle with label $n$ in the BRWFE by recurrence, we can compare the two towers $T^v_{i,n}$ and $\widetilde T^v_{i,n}$ as in the initialization. 

This would ensure that for the local lineage $(v,i,n)$ in $\mathbf F_n$, $$T^v_{i,n} \leq \widetilde T^v_{i,n},$$ and then, all the jumps made by particles with label at $n$ made in the BRWSE are also made in the BRWFE with particles with label $n$.

This implies that $$\mathbf F_{n+1} \subset \mathbf{\widetilde F}_{n+1},$$ as $\mathbf F_{n+1}$ and $\mathbf{\widetilde F}_{n+1}$ correspond to the local lineages activated by the jumps of particles with a label smaller or equal than $n$ (as they will get a label increased by one by jumping) respectively in the BRWSE and the BRWFE.

Thus, the hypothesis (\ref{hypothesisdom}) holds for $n+1$ if it holds for $n$, and hence holds for all $n\geq 1$. 

\end{proof}

\subsection{End of the proof}
\begin{proof}[Proof of Theorem 3]
For the rest of this section, we will now consider the BRWFE.
We will firt show that $\widetilde f_n$ (defined in \ref{def:fn} and adapted to the BRWFE) is an integer-valued supermartingale (bounded from below by $0$). 

We will then show that it converges almost surely to $0$, which will prove the extinction, by proving that the population will not do more than a random, but finite number of jumps.

\paragraph{Preparation}

Let $n \geq 1$, we note $\mathcal{T}_n$ the filtration adapted to $(f_m)_{m \leq n}$.

Since each local lineage $(v,i,n)$ is activated by a particle with label $n$, and that a particle $x$ will activate one and only one local lineage by changing their labels from $n-1$ to $n$, it is possible to identify a local lineage $(v,i,n)$ by the particle $x$ who activated it, and the label $n$ it gained when jumping on $v$.

We denote then :
$$\widetilde \Psi_t(v,i,n) = \widetilde{\Psi}'_t(x,n).$$

In the following calculations, $k$ will play the role of $ \widetilde{\Psi}'_\star(x,n) = \displaystyle \lim_{t \rightarrow + \infty}\widetilde{\Psi}'_t(x,n)$ for a particle $x$, and $j$ the rank of a particle in $L(x,n)$ when it is born on $v$. This rank of a particle $y$ born arriving on the site $v$ at time $t_{y,x,n}$ is the odometer of $v$ : $\displaystyle \lim_{t\rightarrow t_{y,x,n},t< t_{x,y,n}}\widetilde{\Psi}_t(x,n)$.

In particular, $\frac{1}{1+\varrho j^\alpha}$ is an upper bound for the probability of the $j^{th}$ particles to jump before it dies.

In the BRWFE, for all particle $x$ getting the label $n$ on $v$, the behaviour of the particles in $\widetilde L(x,n)$ is independent from $\mathcal T_n$, as it does not depend on the other ''father" with label $n$ since we separated the odometer for the local lineages in the BRWFE. 

The following partition of $L_n$ holds :

\begin{align}\label{eq:partitionfather1}
    \displaystyle \bigcup_{x \in \widetilde F_n^\star}\widetilde L(x,n) = \widetilde L_n,
\end{align}
and then, 

\begin{align}\label{eq:partitionfather2}
    \displaystyle \bigcup_{x \in F_n} \{y \in \widetilde L(x,n), \text{ $y$ jumps out of $v_{x,n}$}\} = \widetilde F_{n+1},
\end{align}

Let us introduce the stopping time $$\tau_{x,n} = \displaystyle\inf\{t|\widetilde{\Psi}'_t(x,n) \geq \left(\frac{\lambda}{\varrho}\right)^\frac{1}{\alpha}\},$$
and the following random variables : 
\begin{align*}
    A_1(x,n) &= |\text{\{particles in $\widetilde L(x,n)$ jumping before $\tau_{x,n}$\}}|,\\
    A_2(x,n) & = |\text{\{particles in $\widetilde L(x,n)$ with rank lower than $\left(\frac{\lambda}{\varrho}\right)^\frac{1}{\alpha}$ on $v$ jumping after $\tau_{x,n}$\}}|,\\
    A_3(x,n) & = |\{\text{particles in $\widetilde L(x,n)$ with rank larger than $\left(\frac{\lambda}{\varrho}\right)^\frac{1}{\alpha}$ on $v$ jumping after $\tau_{x,n}$\}}|.
\end{align*}
In particular, 

$$|\{\text{particles in $\widetilde L(x,n)$ jumping out of $v_{x,n}$}\}| = A_1(x,n) + A_2(x,n) + A_3(x,n)$$.
First, it is immediate that $\widetilde f_0$ is integrable. then,

\begin{align}
    \mathbb{E}(\tilde f_{n+1}|\mathcal{T}_n) & =\widetilde f_n\left(\mathbb{E}[A_1(x,n)\vert \mathcal T_n] + \mathbb{E}[A_2(x,n)\vert \mathcal T_n] +\mathbb{E}[A_3(x,n)\vert \mathcal T_n] \right)\nonumber\\
    & \leq  \widetilde f_n\left(\mathbb{E}[A_1(x,n)\vert \mathcal T_n]+ \left(\frac{\lambda}{\varrho}\right)^\frac{1}{\alpha}.\frac{1}{1+\lambda} + \displaystyle\sum_{k=\left(\frac{\lambda}{\varrho}\right)^\frac{1}{\alpha}+1}^{\infty}\mathbb{P}\left(\widetilde{\Psi}'_\star(x,n)=k\right)\displaystyle \sum_{j = \left(\frac{\lambda}{\varrho}\right)^\frac{1}{\alpha}+1}^k\frac{1}{1+\varrho j^\alpha}\right)
\end{align}
Since, if a particle has rank $j$ in the local lineage $(v_{x,n},i)$, the probability that it will jump out of $v_{x,n}$ before dying is smaller than $\frac{1}{1+\varrho j^\alpha}$.

Hence, 
\begin{align*}
 \mathbb{E}[\tilde f_{n+1}|\mathcal{T}_n] & \leq \tilde f_n\left(\mathbb{E}[A_1(x,n)\vert \mathcal T_n]+ \left(\frac{\lambda}{\varrho}\right)^\frac{1}{\alpha}.\frac{1}{1+\lambda} + \displaystyle\sum_{k=\left(\frac{\lambda}{\varrho}\right)^\frac{1}{\alpha}+1}^{\infty}\mathbb{P}(\widetilde{\Psi}'_\star(x,n)=k)\displaystyle \sum_{j = \left(\frac{\lambda}{\varrho}\right)^\frac{1}{\alpha}+1}^k\frac{1}{1+\varrho j^\alpha}\right)\nonumber\\
    &= \tilde f_n\left(\mathbb{E}[A_1(x,n)\vert \mathcal T_n)
    ]
  + \left(\frac{\lambda}{\varrho}\right)^\frac{1}{\alpha}.\frac{1}{1+\lambda} + \displaystyle\sum_{j=\left(\frac{\lambda}{\varrho}\right)^\frac{1}{\alpha}+1}^{\infty}\mathbb{P}(\widetilde{\Psi}'_\star(x,n)\geq j)\frac{1}{1+\varrho j^\alpha}\right) \nonumber\\
    & =  \tilde f_n\left(\mathbb E[A_1(x,n)| \mathcal T_n]
     + \left(\frac{\lambda}{\varrho}\right)^\frac{1}{\alpha}.\frac{1}{1+\varrho\frac{\lambda}{\varrho}} +\displaystyle\sum_{j=\left(\frac{\lambda}{\varrho}\right)^\frac{1}{\alpha}+1}^{(3\frac{\lambda}{\varrho})^\frac{1}{\alpha}}\mathbb{P}(\widetilde{\Psi}'_\star(x,n)\geq j)\frac{1}{1+\varrho j^\alpha}\right)\\
     & \ \ +\tilde f_n\left(\displaystyle\sum_{j=(3\frac{\lambda}{\varrho})^\frac{1}{\alpha}+1}^{\infty}\mathbb{P}(\widetilde{\Psi}'_\star(x,n)\geq j)\frac{1}{1+\varrho j^\alpha} \right)\\
    & \leq  \tilde f_n\left(\mathbb{E}[A_1(x,n)\vert \mathcal T_n] + \left(\frac{\lambda}{\varrho}\right)^\frac{1}{\alpha}.\frac{1}{1+\lambda} +\displaystyle\sum_{j=\left(\frac{\lambda}{\varrho}\right)^\frac{1}{\alpha}+1}^{(3\frac{\lambda}{\varrho})^\frac{1}{\alpha}}\frac{1}{1+\varrho j^\alpha}\right)\\
    & \ \ +\tilde f_n\left(\displaystyle\sum_{j=(3\frac{\lambda}{\varrho})^\frac{1}{\alpha}+1}^{\infty}\mathbb{P}(\widetilde{\Psi}(x,n)\geq j)\frac{1}{1+\varrho j^\alpha} \right).
\end{align*}

Then, we have,
\begin{align}\label{expression f_{n+1}}
      \mathbb{E}[\tilde f_{n+1}|\mathcal{T}_n] &\leq   \tilde f_n\left(\mathbb{E}[A_1(x,n)|\mathcal T_n]  + \frac{\lambda^\frac{1}{\alpha}}{\varrho^\frac{1}{\alpha}(1+\lambda)} +\displaystyle\sum_{j=\left(\frac{\lambda}{\varrho}\right)^\frac{1}{\alpha}+1}^{(3\frac{\lambda}{\varrho})^\frac{1}{\alpha}}\frac{1}{1+\varrho j^\alpha} +\displaystyle\sum_{j=(3\frac{\lambda}{\varrho})^\frac{1}{\alpha}+1}^{\infty}\mathbb{P}(|\widetilde{\Psi}_{x,n}|\geq j)\frac{1}{1+\varrho j^\alpha}\right).
\end{align}

We are now going to control the different terms of the coefficient in front of $f_n$.

\paragraph{Control of $A_1(x,n) $ :}
We denote $(v,i,n)$ the locale lineage associated to $\widetilde L(x,n)$.
If we denote $$w(v,i,n) = \inf\left\{s\colon |\{\text{branching points of $N^v_{i,n}([0,s])$}\}|\geq \left(\frac{\lambda}{\varrho}\right)^\frac{1}{\alpha}-1\right\}, $$ 
we have that : 
$$A_1(x,n) \leq |\{\text{ jumping points in $N^v_{i,n}([0,w(v,i,n)\wedge \widetilde{T}_v^i]$}\}|.$$

Then, since each point in $N^v_{i,n}$ is a branching point with probability $\frac{\lambda}{1+\lambda}$, by the properties of a Poisson Point Process, $A_1(x,n)$ is a sum of $\left(\frac{\lambda}{\varrho}\right)^\frac{1}{\alpha}$ independent geometric random variables of parameter $\frac{\lambda}{1+\lambda}$. Then, 
\begin{align}\label{eq:A_1(x,n)}
\mathbb E[A_1(x,n)\vert \mathcal T_n] \leq \left(\left(\frac{\lambda}{\varrho}\right)^\frac{1}{\alpha}-1\right)\frac{\lambda+1}{\lambda}-\left(\frac{\lambda}{\varrho}\right)^\frac{1}{\alpha} =\frac{\left(\frac{\lambda}{\varrho}\right)^\frac{1}{\alpha}-1}{\lambda}.
\end{align}

\paragraph{Control of $\mathbb{P}(\widetilde{\Psi}'_\star(x,n)\geq j\vert \mathcal T_n)$ for $j \geq (3\frac{\lambda}{\varrho})^\frac{1}{\alpha}$ : }
Let $x \in \widetilde F_n$.
If $\widetilde{\Psi}'(x,n)$ reaches $j \geq (3\frac{\lambda}{\varrho})^\frac{1}{\alpha}$, then, there exists $T_0 < \infty$ minimal such that for all, 
$$t\geq T_0, \ \widetilde{\Psi}_t(x,n) \geq \left(2\frac{\lambda}{\varrho}\right)^\frac{1}{\alpha}.$$

We denote $j_{x,n}$ the rank of the particle $x$ getting the label $n$ on $v$. We will bound by below the death rate by $\varrho((2\frac{\lambda}{\varrho})^\frac{1}{\alpha})^\alpha=2\lambda$ in a stochastic domination.

For the local lineage on the site $v$ started by the particle $x$ which gained the label $n$, we denote $\widetilde \xi_t(x,n)$ the number of particles in this local lineage alive with label $n$ at time $t$.

Since, for all $t> 0$, $\widetilde \xi_t(x,n) \leq \widetilde{\Psi}'_t(x,n)$, $\widetilde \xi_{T_0} \leq \left(2\frac{\lambda}{\varrho}\right)^\frac{1}{\alpha}$.

Since the death rate on for $(\widetilde \xi_t({x,n})_{t\geq T_0}$ is increasing, $(\widetilde \xi_t({x,n})_{t\geq T_0}$ is stochastically dominated by an absorbed continuous time random walk $M$ starting at $(2\frac{\lambda}{\varrho})^\frac{1}{\alpha}$ at time $ T_0$ with jumping with independent jumps of law $\frac{1}{3}\delta_{+1}+\frac{2}{3}\delta_{-1}$ when a new mark is constructed after the time $T_0$.

Recalling that in the BRWSE, jumping does not affect the individual death/jump and branching rates on the local lineage $(v,i,n)$, the probability that the $\widetilde \xi(x,n)$ reaches $j$ is then bounded above by :
\begin{align*}
  \mathbb P(\{\text{$M$ reaches $j$ before reaching $0$}\}\vert \mathcal T_n) = &1-\frac{2^j-2^{(\frac{2\lambda}{\varrho})^\frac{1}{\alpha}}}{2^j-1} \leq 2^{(\frac{2\lambda}{\varrho})^\frac{1}{\alpha}-j}. 
\end{align*}

If we denote $\mathcal N$ the number of positive jumps made by $M$ before it reaches $0$ or $j$, 
\begin{align}\label{eq:psidomination}
   \left\{ \widetilde{\Psi}'_\star(x,n)\geq j\right\}& \subset\{M \text{ reaches } j\}\cup\{(2\frac{\lambda}{\varrho})^\frac{1}{\alpha} + \mathcal{N}\geq j\}.
\end{align}

The conditional expectation $\mathbb{E}[\mathcal{N}\vert \mathcal T_n]$ is known \cite{MEL16}, and is :
\begin{align}\label{eq:EconditionalN}
\mathbb{E}[\mathcal{N}\vert \mathcal T_n] &=\frac{1}{1-\frac{2}{3}}\left(\left(2\frac{\lambda}{\varrho}\right)^\frac{1}{\alpha}-j\frac{1-2^{(\frac{2\lambda}{\varrho})^\frac{1}{\alpha}}}{1-2^{j}}\right) \leq3\left(2\frac{\lambda}{\varrho}\right)^\frac{1}{\alpha}.
\end{align}

We then use the Markov inequality : 
\begin{align}\label{eq:PconditionalN}
    \mathbb{P}(\mathcal{N} \geq j-(2\frac{\lambda}{\varrho})^\frac{1}{\alpha}\vert \mathcal T_n) \leq \frac{3(2\frac{\lambda}{\varrho})^\frac{1}{\alpha}}{j-(2\frac{\lambda}{\varrho})^\frac{1}{\alpha}}.
\end{align}
Then, using \eqref{eq:psidomination} and \eqref{eq:PconditionalN}, for $j \geq (3\frac{\lambda}{\varrho})^\frac{1}{\alpha},$
\begin{align*}
\mathbb{P}(\widetilde{\Psi}'_\star(x,n) \geq j\vert \mathcal T_n) 
& \leq  \mathbb{P}(\text{\{$M$ reaches $j$ before $0$\}}\cup\{\mathcal{N}\geq j - (\frac{2\lambda}{\varrho})^\frac{1}{\alpha}\}\vert \mathcal T_n) \\
& \leq  \mathbb{P}(\text{\{$M$ \ reaches\  $j$\ before \ $0$\}}) + \mathbb{P}(\mathcal{N}\geq j-(2\frac{\lambda}{\varrho})^\frac{1}{\alpha}\vert \mathcal T_n)\\
& \leq  2^{(2\frac{\lambda}{\varrho})^\frac{1}{\alpha}-j}+\frac{\frac{3}(2\frac{\lambda}{\varrho})^\frac{1}{\alpha}}{j-(2\frac{\lambda}{\varrho})^\frac{1}{\alpha}}.
\end{align*}

We have then :
\begin{align}\label{P(Psi(x,n))}
\mathbb{P}(\widetilde{\Psi}'_\star(x,n)\geq j\vert \mathcal T_n) \leq 2^{(2\frac{\lambda}{\varrho})^\frac{1}{\alpha}-j} +\frac{3(2\frac{\lambda}{\varrho})^\frac{1}{\alpha}}{j-(2\frac{\lambda}{\varrho})^\frac{1}{\alpha}}.
\end{align}

\paragraph{Proof of $\mathbb{E}[\tilde f_{n+1}|\mathcal{T}_n] \leq b\tilde f_n$ for some $b <1$ for $\varrho $ large enough}
In order to prove this, according to \eqref{expression f_{n+1}}, it is enough to show that : 
\begin{align}
\mathbb{E}(A_1(x,n)\vert \mathcal T_n) 
 + \left(\frac{\lambda}{\varrho}\right)^\frac{1}{\alpha}.\frac{1}{1+\lambda} +\displaystyle\sum_{j=\left(\frac{\lambda}{\varrho}\right)^\frac{1}{\alpha}+1}^{(3\frac{\lambda}{\varrho})^\frac{1}{\alpha}}\frac{1}{1+\varrho j^\alpha} +\displaystyle\sum_{j=(\frac{3\lambda}{\varrho})^\frac{1}{\alpha}+1}^{\infty}\mathbb{P}(\Psi(x,n)\geq j\vert \mathcal T_n)\frac{1}{1+\varrho j^\alpha} &< 1. \ \ \ 
\end{align}
But, $\displaystyle\sum_{j=\left(\frac{\lambda}{\varrho}\right)^\frac{1}{\alpha}+1}^{(3\frac{\lambda}{\varrho})^\frac{1}{\alpha}}\frac{1}{1+\varrho j^\alpha} \leq \int_{\left(\frac{\lambda}{\varrho}\right)^\frac{1}{\alpha}}^{(3\frac{\lambda}{\varrho})^\frac{1}{\alpha}}\frac{1}{1+\varrho u^\alpha}\mathrm d u$

Here, we distinguish two cases, $\alpha = 1$ and $\alpha \ne 1$: 

\textbf{Case $\alpha = 1$ : }
We have this explicit calculation : 
\begin{align}\label{Controlsum}
\displaystyle\sum_{j=\left(\frac{\lambda}{\varrho}\right)^\frac{1}{\alpha}+1}^{(3\frac{\lambda}{\varrho})^\frac{1}{\alpha}}\frac{1}{1+\varrho j^\alpha} \leq \int_{\left(\frac{\lambda}{\varrho}\right)^\frac{1}{\alpha}}^{(3\frac{\lambda}{\varrho})^\frac{1}{\alpha}}\frac{1}{1+\varrho u^\alpha}\mathrm d u = \frac{1}{\varrho}\ln(\frac{1+3\lambda}{1+\lambda})\leq \frac{1}{\varrho}\ln(3)
\end{align}

And also, according to \eqref{P(Psi(x,n))}, for $j \geq \frac{3}{\lambda\varrho}$ : 
\begin{align*}
    \mathbb{P}(\widetilde{\Psi}'_\star(x,n) \geq j\vert \mathcal T_n) \leq 2^{(2\frac{\lambda}{\varrho})^\frac{1}{\alpha}-j}+\frac{3(2\frac{\lambda}{\varrho})^\frac{1}{\alpha}}{j-(2\frac{\lambda}{\varrho})^\frac{1}{\alpha}} \leq \frac{6\frac{\lambda}{\varrho}}{j-2\frac{\lambda}{\varrho}}.
\end{align*}
And then, since $\displaystyle\sum_{j = \frac{3\lambda}{\varrho}+1}^{\infty}2^{\frac{2\lambda}{\varrho}-j}\leq 2$,
\begin{align*}
\displaystyle\sum_{j=\frac{3\lambda}{\varrho}+1}^{\infty}\mathbb{P}(\widetilde{\Psi}'_\star(x,k)\geq j\vert \mathcal T_n)\frac{1}{1+\varrho j^\alpha} & \leq \displaystyle\sum_{j=\frac{3\lambda}{\varrho}+1}^{\infty} (2^{2\frac{\lambda}{\varrho}-j}+\frac{6\frac{\lambda}{\varrho}}{j-2\frac{\lambda}{\varrho}})\frac{1}{1+\varrho j^\alpha} \\
& \leq \frac{2}{1+3\lambda}+\displaystyle\sum_{j=\frac{\lambda}{\varrho}+1}^{\infty} (\frac{6\frac{\lambda}{\varrho}}{j})\frac{1}{1+\varrho j}\\
 & \leq  \frac{2}{1+3\lambda} + 6\lambda\int_{u =\frac{\lambda}{\varrho}}^{\infty}\frac{1}{\varrho^2 u^2}du\\
 & =  \frac{2}{1+3\lambda} + \frac{6\lambda}{\varrho}\frac{1}{\lambda}.
\end{align*}

Thus,
\begin{align}\label{ControlPsum}
    \displaystyle\sum_{j=\frac{3\lambda}{\varrho}+1}^{\infty}\mathbb{P}(\widetilde{\Psi}(x,n)\geq j\vert \mathcal T_n)\frac{1}{1+\varrho j^\alpha} \leq \frac{2}{1+3\lambda} + \frac{6\lambda}{\varrho}\frac{1}{\lambda}.
\end{align}
Combining \eqref{Controlsum}, \eqref{ControlPsum} and \eqref{eq:A_1(x,n)}, it is then enough for $\lambda$ and $\varrho$ to satisfy :
\begin{align}\label{eq:condition1}
\frac{1}{\varrho}-\frac{1}{\lambda}+(\frac{\lambda}{\varrho}).\frac{1}{1+\lambda}+\frac{\ln(3)}{\varrho}+\frac{2}{1+3\lambda}+\frac{6}{\varrho} < 1.
\end{align}
But, 
\begin{align*}
\frac{1}{\varrho}-\frac{1}{\lambda}+(\frac{\lambda}{\varrho}).\frac{1}{1+\lambda}+\frac{\ln(3)}{\varrho}+\frac{2}{1+3\lambda}+\frac{6}{\varrho} &\leq & \frac{1}{\varrho}+(\frac{\lambda}{\varrho}).\frac{1}{\lambda}+\frac{\ln(3)}{\varrho}-\frac{1}{\lambda}+\frac{2}{3\lambda}+\frac{6}{\varrho} \\
& = & (8+\ln(3))\frac{1}{\varrho}-\frac{1}{3\lambda}
\end{align*}
So, for $\varrho >\frac{8+\ln(3)}{1+\frac{1}{3\lambda}} $, writing 
$$ b = \mathbb{E}[A_1(x,n)\vert \mathcal T_n]
 + (\frac{\lambda}{\varrho}).\frac{1}{1+\varrho\frac{\lambda}{\varrho}} +\displaystyle\sum_{j=\frac{\lambda}{\varrho}+1}^{3\frac{\lambda}{\varrho}}\frac{1}{1+\varrho j} +\displaystyle\sum_{j=\frac{3\lambda}{\varrho}+1}^{\infty}\mathbb{P}(\Psi(x,n)\geq j\vert \mathcal T_n)\frac{1}{1+\varrho j}.$$
According to \eqref{expression f_{n+1}}, 
\begin{align}
    \mathbb E[\tilde f_{n+1}|\mathcal T_n] &\leq b\tilde f_n,
\end{align}
with $b<1$.
Hence, since $\tilde f_0$ is integrable,  $(\tilde f_n)_n$ is a supermartingale, bounded below by $0$ such that there exists $ 0 <b <1$ such that, for all $n$, $\mathbb{E}[\tilde f_{n+1}|\mathcal{T}_n]\leq b\tilde f_n$.
Then $(\tilde f_n)$ converges almost surely to random variable bounded by below by $0$ $f_{\infty} \in L^1$. Furthermore, for all $n$,$ \ \mathbb{E}[f_{\infty}] \leq \mathbb{E}[f_n] \underset{n\rightarrow \infty}\rightarrow 0$. Thus, $\mathbb{E}[f_{\infty}] = 0$ and $f_{\infty} = 0$ almost surely.

Then, since $(f_n)$ is $\mathbb{N}$-valued, almost surely, there exists $n_0 \in \mathbb{N}$ such that $\forall n \geq n_0$, $f_n = 0$. Then, the population almost surely extincts for $\varrho > \frac{8+\ln(3)}{1+\frac{1}{3\lambda}}$.  
Thus, $$\forall \lambda, \forall \varrho > \frac{8+\ln(3)}{1+\frac{1}{3\lambda}}, \ \mathbb{P}_{\lambda, \varrho, 1}(PS) = 0.$$

\textbf{Case $\alpha \ne 1$ : }
We have this explicit bound : 
\begin{align}\label{Controlsum2}
\displaystyle\sum_{j=\left(\frac{\lambda}{\varrho}\right)^\frac{1}{\alpha}+1}^{(3\frac{\lambda}{\varrho})^\frac{1}{\alpha}}\frac{1}{1+\varrho j^\alpha} \leq \int_{\left(\frac{\lambda}{\varrho}\right)^\frac{1}{\alpha}}^{(3\frac{\lambda}{\varrho})^\frac{1}{\alpha}}\frac{1}{1+\varrho u^\alpha}\mathrm d u \leq  \int_{\left(\frac{\lambda}{\varrho}\right)^\frac{1}{\alpha}}^{(3\frac{\lambda}{\varrho})^\frac{1}{\alpha}}\frac{1}{\varrho u^\alpha}\mathrm d u = -\frac{1}{\varrho^\frac{1}{\alpha}}\frac{1}{\alpha-1}[(3\lambda)^{\frac{1}{\alpha}-1}-\lambda^{\frac{1}{\alpha}-1}]
\end{align}

And according to \eqref{P(Psi(x,n))}, since $\displaystyle\sum_{j = (\frac{3\lambda}{\varrho})^\frac{1}{\alpha}+1}^{\infty}2^{(\frac{2\lambda}{\varrho})^\frac{1}{\alpha}-j}\leq 2$,
\begin{align*}
\displaystyle\sum_{j=(\frac{3\lambda}{\varrho})^\frac{1}{\alpha}+1}^{\infty}\mathbb{P}\left(\widetilde{\Psi}'_\star(x,n)\geq j\vert \mathcal T_n\right)\frac{1}{1+\varrho j^\alpha} & \leq  \displaystyle\sum_{j=(\frac{3\lambda}{\varrho})^\frac{1}{\alpha}+1}^{\infty} \left(2^{(2\frac{\lambda}{\varrho})^\frac{1}{\alpha}-j}+\frac{3(2\frac{\lambda}{\varrho})^\frac{1}{\alpha}}{j-(2\frac{\lambda}{\varrho})^\frac{1}{\alpha}}\right)\frac{1}{1+\varrho j^\alpha} \\
& \leq  \frac{2}{1+3\lambda}+\displaystyle\sum_{j=\left(\frac{3\lambda}{\varrho}\right)^\frac{1}{\alpha}+1-\left(\frac{2\lambda}{\varrho}\right)^\frac{1}{\alpha}}^{\infty} \left(\frac{3\left(2\frac{\lambda}{\varrho}\right)^\frac{1}{\alpha}}{j}\frac{1}{1+\varrho j^\alpha}\right)\\
 & \leq   \frac{2}{1+3\lambda} + \left(3(2\lambda)^\frac{1}{\alpha}\right)\int_{u =(3^\frac{1}{\alpha}-2^\frac{1}{\alpha})\left(\frac{\lambda}{\varrho}\right)^\frac{1}{\alpha}}^{\infty}\frac{1}{\varrho^{1+\frac{1}{\alpha}}u^{1+\alpha} }\mathrm d u\\
 & =  \frac{2}{1+3\lambda} + \left(3(2\lambda)^\frac{1}{\alpha}\right)\left(\frac{1}{\varrho^\frac{1}{\alpha}}\frac{1}{\alpha}\frac{1}{(3^\frac{1}{\alpha}-2^\frac{1}{\alpha})^\alpha\lambda}\right)
\end{align*}

Thus, we have,
\begin{align}\label{controlPsum2}
    \displaystyle\sum_{j=(\frac{3\lambda}{\varrho})^\frac{1}{\alpha}+1}^{\infty}\mathbb{P}\left(\widetilde{\Psi}(x,n)\geq j\vert \mathcal T_n\right)\frac{1}{1+\varrho j^\alpha} & \leq \frac{2}{1+3\lambda} + \left(3(2\lambda)^\frac{1}{\alpha}\right)\left(\frac{1}{\varrho^\frac{1}{\alpha}}\frac{1}{\alpha}\frac{1}{(3^\frac{1}{\alpha}-2^\frac{1}{\alpha})^\alpha\lambda}\right).
\end{align}
Thus, combining \eqref{eq:A_1(x,n)}, \eqref{Controlsum2} and \eqref{controlPsum2}, it is enough in order to conclude as in the case $\alpha = 1$, to have $\lambda, \varrho, \alpha$ satisfying the following inequality : 
\begin{align*}\frac{\left(\frac{\lambda}{\varrho}\right)^\frac{1}{\alpha}-1}{\lambda} + \left(\frac{\lambda}{\varrho}\right)^\frac{1}{\alpha}.\frac{1}{1+\lambda} - \frac{1}{\varrho^\frac{1}{\alpha}}\frac{1}{\alpha-1}\left[(3\lambda)^{\frac{1}{\alpha}-1}-\lambda^{\frac{1}{\alpha}-1}\right] + \frac{2}{1+3\lambda}& \\+ \left(3(2\lambda)^\frac{1}{\alpha}\right)\left(\frac{1}{\varrho^\frac{1}{\alpha}}\frac{1}{\alpha}\frac{1}{(3^\frac{1}{\alpha}-2^\frac{1}{\alpha})^\alpha\lambda}\right) &< 1
\end{align*}

This is equivalent to have : 
\begin{align*}
\left(\frac{1}{\varrho}\right)^\frac{1}{\alpha}\left[\lambda^{\frac{1}{\alpha}-1}+\frac{\lambda^\frac{1}{\alpha}}{1+\lambda}-\lambda^{\frac{1}{\alpha}-1}\left(\frac{3^{\frac{1}{\alpha}-1}-1}{\alpha-1}\right)+\frac{3}{\alpha}2^\frac{1}{\alpha}\frac{1}{\left(3^\frac{1}{\alpha}-2^\frac{1}{\alpha}\right)^\alpha}\lambda^{\frac{1}{\alpha}-1}\right] - \frac{1}{\lambda}+\frac{2}{1+3\lambda} &< 1.
\end{align*}
Using, the fact that, $\frac{3^{1/\alpha-1}-1}{\alpha-1}<0$, $\frac{2}{1+3\lambda}<\frac{2}{3\lambda}$, $1+\frac{\lambda}{3} > 1$ and $\frac{\lambda^\frac{1}{\alpha}}{1+\lambda}<\lambda^{\frac{1}{\alpha}-1}$ the previous inequality holds if : 
\begin{align}
\left(\frac{1}{\varrho}\right)^\frac{1}{\alpha}\left[\lambda^{\frac{1}{\alpha}-1}+\lambda^{\frac{1}{\alpha}-1}+\lambda^{\frac{1}{\alpha}-1}\left(\frac{3^{\frac{1}{\alpha}-1}-1}{1-\alpha}\right)+\frac{1}{\alpha}\left(\frac{1}{1-\left(\frac{2}{3}\right)^\frac{1}{\alpha}}\right)2^\frac{1}{\alpha}\frac{1}{(3^\frac{1}{\alpha}-2^\frac{1}{\alpha})^\alpha}\lambda^{\frac{1}{\alpha}-1}\right] & <  1.
\end{align}
 Which is equivalent to have : 
\begin{align}
 \varrho^\frac{1}{\alpha}&>[\lambda^{\frac{1}{\alpha}-1}+2^\frac{1}{\alpha}\frac{3}{(3^\frac{1}{\alpha}-2^\frac{1}{\alpha})^\alpha}\lambda^{\frac{1}{\alpha}-1}+(\frac{3^\frac{1}{\alpha}-1}{1-\alpha})\lambda^{\frac{1}{\alpha}-1}].
\end{align}

Thus, there exists some positive constant $K$ depending on $\alpha$ such that if $\varrho > K \lambda^{1-\alpha}$, $\mathbb P(PS) = 0$.

\end{proof}

%

\section{Proof of theorem~\ref{thm:smallepsilon} : Survival for \texorpdfstring{$\alpha = 1$}{alpha:1} and \texorpdfstring{$\varrho$}{varrho} fixed small, when \texorpdfstring{$\lambda\rightarrow \infty$}{lambda infty}.}\label{TheoremSurvivalalpha1}
We fix some $\varrho $ and $\alpha=1$ for the rest of this section.
\subsection{Change in the construction}\label{subsec:localconstruction2}
Similarly to section \ref{sec:largepsilon}, we define the function : $$\ell : x>0 \mapsto \ln\left(1+\frac{1}{\varrho x}\right).$$
For this section, we will again change slightly the construction of the process. To each site $v$, we independently associate a Poisson Point Process $N^v$ on $\mathbb R_+$ of parameter $1$.

When an inner event happens on a site $v$ at time $t$, as in \ref{sec:construction}, if the random $U_k^v$ which was pulled from $\mathcal U^v$ is smaller than $\frac{\lambda}{1+\lambda+\varrho \Psi_{\tau_k}(v)}$, a branching occurs on $v$ (as it is the case in \ref{sec:construction}).

Otherwise, we process as explained below : 

We fix $u_0^v = 0.$

For the smallest $k_0$ such that $U_{k_0}^v > \frac{\lambda}{1+\lambda +\varrho \Psi_{\tau_{k_0}}(v)}$, when this $U_{k_0}^v$ is drawn at time $\tau_{k_0}$, we choose a particle on $v$ according to section \ref{sec:construction} and we look at the point Process $(N_u^v)_{u \in \left[0, \ell\left(\Psi_{\tau_{k_0}(v)}\right)\right]} $ with $\ell$ chosen in such a way that $\mathbb{P}\left(N_{\ell\left(\Psi_{\tau_{k_0}}(v)\right)}^v \geq 1\right) = \frac{1}{1+\varrho \Psi_{\tau_{k_0}}(v)} $ (id est the probability that the particle chosen jumps out of $v$). 

If $N_{\ell\left(\Psi_{\tau_{k_0}(v)}\right)}^v = 0$, the particle chosen dies and we denote $u_1^v = \ell\left(\Psi_{\tau_{k_1}(v)}(v)\right) $. If $N_{\ell\left(\Psi_{\tau_{k_0}}(v)\right)}^v\geq 1$, we pull an element in $\mathcal J^v$, the particle jumps on the neighbour of $v$ pulled, and we denote $u_1^v = \displaystyle \inf\{u\geq 0|N_u^v\geq 1\}$.

Now, to continue the process on $v$, supposing $i$ particles having left $v$ (by dying and jumping out of $v$), and $u^v_{k_i}$ constructed, we pose $k_{i+1} = \displaystyle \inf\left\{k\geq k_i +1| U_k^v > \frac{\lambda}{1+\lambda+\varrho \Psi_{\tau_k}(v)}\right\}$. Then, if $N_{u^v_i + \ell\left(\Psi_{\tau_{k_{i+1}}}(v)\right)}^v-N_{u_i}^v = 0$, the particle chosen dies and $u^v_{i+1} = u_i + \ell(V_{\tau_{k_{i+1}}})$. Otherwise, we pull a neighbour of $v$ from $\mathcal J^v$, the particle chosen jumps on it and we fix $u_{i+1} = \displaystyle \inf \{u\geq u_i | N_{u}^v-N_{u_i}^v \geq 1\} $.

The absence of memory of the Poisson Point Process and the choice of $\ell$ ensures that this construction corresponds to our process.

In particular, this construction ensures that for all $m \in \mathbb N$, if $\Psi_\star(v) = m$, the number $J_v$ of particles having jumped out of $v$ is : $N_{u_{m}}^v$. 

\subsection{End of the proof}
Let $M_\varrho> 0$, that we will take large that we will choose later.
We will now introduce the following events : 
\begin{align*}
\mathcal E_v^{(1)} & = \left\{\forall 1\leq k \leq M_\varrho, U_k^v \leq \frac{\lambda}{1+\lambda+\varrho M_\varrho}\right\},\\
\mathcal E_v^{(2)} & = \left\{N^v_{\left(M_\varrho-\frac{1}{2\varrho}\right)\ell\left(M_\varrho\right)}\geq \frac{1}{2\varrho}\right\},\\
\mathcal E_v^{(3)} & = \displaystyle \bigcap_{v', ||v'-v||=1}\left\{\exists 1\leq k \leq \frac{1}{2\varrho}, \mathcal J^v(k) = v'\right\},\\
\mathcal E_v & = \displaystyle \bigcap_{s = 1}^{3}\mathcal E_v^{(s)}.
\end{align*}

We say that a site $v$ is good if the event $\mathcal E_v$ holds.
\begin{lemma}\label{Lemma:epsilonbound}
    If $O$ is in an infinite cluster of good sites, then $PS$ holds.
\end{lemma}
\begin{proof}
    Recalling the previous similar proofs, it is enough to show that if $\mathcal E_v^{(1)}\cap \mathcal E_v^{(2)}$ holds, at least $\frac{1}{2\varrho}$ particles jump out of $v$. If $\mathcal E_v^{(3)}$ holds also, these particles will be sent to all the neigbours of $v$.

    Similarly to the proof in sections \ref{sec:largelambda1} and \ref{sec:largelambda2}, if $\mathcal E_v^{(1)}$ holds, then $\Psi_\star(v) \geq M$.
    Then, if $\mathcal E_v^{(1)}$ holds and $\Psi_\star(v) = m\geq M$, all the points of $(N^v_{u})_{u \in [0,u_m]}$ will be explored. Recalling $u_0 = 0$, for all $1\leq i \leq m$, we fix $\delta_i = u_{i}-u_{i-1}$. Since $\Psi_\star(v) = m$ and $\ell$ is decreasing, according to the construction of our process, if $\delta_i < \ell(m)$, then the $i^{th}$ particles chosen in our process jumps out of $v$.
    
    Since $\ell$ is decreasing, if $u_m < \left(m- \frac{1}{2\varrho}\right)\ell(m)$, there is  at least $\frac{1}{2\varrho}$ indexes $i$ such that $\delta_i$ is strictly inferior to $\ell(m)$ and then, at least $\frac{1}{2\varrho}$ particles have jumped out of $v$.
    Otherwise,  if  $u_m \geq \left(m-\frac{1}{2\varrho}\right)\ell(m) \geq \left(M-\frac{1}{2\varrho}\right)\ell\left(M\right)$, since $x \mapsto x\ell(x)$ is increasing and $\ell$ is decreasing. Using the fact that the number of particles having jumped out of $v$ is $N_{u_{m}}^v$, and since $N_{u_m}^v \geq N_{\left(M-\frac{1}{2\varrho}\right)\ell\left(M\right)}^v$, if $\mathcal E_v^{(2)}$ holds, at least $\frac{1}{2\varrho}$ particles will jump out of $v$.
    Thus, if $\mathcal E_v^{(1)}\cap \mathcal E_v^{(2)}$ holds, at least $\frac{1}{2\varrho}$ particles will jump out of $v$.
\end{proof}
\begin{proof}[Proof of Theorem 4]
Let $v$ be a site.
Looking at $\mathcal E_v^{(1)}$, we have,
 
\begin{align}\label{eq:90}
   \forall M>0 \displaystyle \lim_{\lambda \rightarrow \infty}\mathbb P\left(\mathcal E_v^{(1)}\right) = 1.
\end{align}

Furthermore, we have :
\begin{align*}
    \mathbb P\left(\mathcal E_v^{(2)}\right) &= \mathbb P\left(N_{\left(M-\frac{1}{2\varrho}\right)\ell\left(M\right)}\geq \frac{1}{2\varrho}\right).
\end{align*}
But using a classic lower tail of Poisson random variable, 
\begin{align*}
    &\mathbb P\left(N_{\left(M-\frac{1}{2\varrho}\right)\ell\left(M\right)}\leq \frac{1}{2}\left( M-\frac{1}{2\varrho}\right)\ell\left(M\right)\right)\\ &\leq \frac{1}{2}\left( M-\frac{1}{2\varrho}\right)\ell\left(M\right)\exp\left[-\frac{1}{2}\frac{1}{4} \left(M-\frac{1}{2\varrho}\right)\ell\left(M\right)\right].
\end{align*}
But, recalling $\ell(x) = \ln(1+\frac{1}{\varrho x})$ : 
\begin{align*}
\displaystyle \lim_{M\rightarrow \infty}\lim_{\lambda \rightarrow \infty} \frac{1}{2}\left( M-\frac{1}{2\varrho}\right)\ell\left(M\right)\exp\left[-\frac{1}{2}\frac{1}{4} \left(M-\frac{1}{2\varrho}\right)\ell\left(M\right)\right] & = \frac{1}{2\varrho}\exp\left[-\frac{1}{8\varrho}\right].
\end{align*}

Thus, since $N_{\left(M-\frac{1}{2\varrho}\right)\ell\left(M\right)}$ is interger, 
\begin{align}\label{eq:92'}
    \displaystyle \lim_{\varrho  \rightarrow 0}\lim_{M\rightarrow \infty}\lim_{\lambda \rightarrow \infty}\mathbb P(\mathcal E_v^{(2)}) & = 1.
\end{align}
 We can then fix $\varrho_1$ depending on $p_c$ ($\varrho_1 \propto \frac{1}{\log(1-p_c)} $) such that  : 
\begin{align}\label{eq:93}
   \forall \varrho \leq \varrho_1, \exists M_0> 0, \forall M> M_0, \lim_{\lambda \rightarrow \infty}\mathbb P(\mathcal E_v^{(2)}) & \geq \frac{2+p_c}{3}.
\end{align}
It is also immediate, since the number of neighbours of $v$ is bounded from above by $d$ , that : 
\begin{align} \label{eq:94}
    \displaystyle \lim_{\varrho \rightarrow 0}\mathbb P(\mathcal E_v^{(3)}) & = 1.
\end{align}
Since $\mathcal E_v{(3)}$ is not depending on $M$, using \eqref{eq:94}, we fix $\varrho_2(d)$ such that : 
\begin{align}\label{eq:95}
    \forall \varrho < \varrho_2(d), \forall M>0, \mathbb P(\mathcal E_v^{(3)}) & > \frac{2+p_c}{3}.
\end{align}
We denote $\varrho_0 = \varrho_1\wedge \varrho_2(d)$.

Then, using \eqref{eq:90} \eqref{eq:93} and \eqref{eq:95}, since $$\mathbb P(\mathcal E_v) \geq \mathbb P(\mathcal E_v^{(2)}) - 1 +\mathbb P(\mathcal E_v^{(1)}) -1 +\mathbb P(\mathcal E_v^{(3)}),$$ we have :
\begin{align}
    \forall \varrho < \varrho_0, \displaystyle \liminf_{\lambda\rightarrow \infty} \mathbb P(\mathcal E_v) > p_c.
\end{align}
Which, using Lemma \ref{Lemma:epsilonbound} ends the proof.
\end{proof}

\section{Proof of theorem~\ref{thm:nolocalsurvival} : Absence of local survival }\label{sec:nolocalsurvival}
In this section, we prove the absence of local survival of the BRWSE. This result can be compared to the result obtained by Baldasso and Stauffer  \cite{BS23} for the SIR in $\mathbb Z^d$. 

Let $\alpha, \varrho, \lambda >0 $, and the process starts with one particle at on $O$ at time $t = 0$.

\textbf{Notations : }
\begin{itemize}
    \item For all $k$, we denote $\mathbb{S}_k$ the set of sites at a distance $i$ of the origin $O$. The distance is calculated as a distance on a graph (norm $\vert\vert .\vert\vert_1$).
    \item For all $k$, we denote $\mathbb{B}_k = \{v \in \mathcal{S}|\ \ \vert\vert v\vert\vert_1 \leq k\}$
    \item For a particle $x$, we denote $\alpha(x)$ the time of its birth and $\beta(x)$ the time of its death.
    \item For a particle $x$, we denote $P_x(t) \in \mathrm V$ the position of this particle at time $t$.
\end{itemize}

We denote $X_O$ the total number of particles coming across the origin $O$. We fix \begin{align}\label{nsubcritical}n  = \left(\frac{4d(\lambda+1)}{\varrho}\right)^\frac{1}{\alpha}.\end{align}

It is fixed in such a way that the birth death process on $v$ without immigration is highly subcritical as soon as $\Psi(v)\geq n$.

\subsection{Labelization of the particles}\label{subsec:labelizationaway}
 
At time $t = 0$, we give the label $0$ to the particle at the origin. When a particle is born, we give it the label of its father. Then, for a particle $x$ born with label $i$ at time $\alpha(x)$, the label of $x$ at time $t$ is denoted $l_x(t)$ and defined by : $$l_x(t) = i\vee \displaystyle \max_{u \in [\alpha(x), t]} \vert\vert P_x(u)\vert\vert_1.$$

\subsection{Local construction BRWSE/BRWSC}\label{subsec:localconstruction3}
We give a tweak in the construction of the BRWSE and we construct simultaneously a new process : the Branching Random Walk with Stamp Collection (BRWSC).

To each site $v$, we associate independently two families Poisson Point Process $(N_v^i)_{i\in \mathbb N}$ and $(M_v^i)_{i\in \mathbb N}$ on $\mathbb R_+$ of parameter $1$, with each point of the processes $(N^i_v)$ marked independently as a branching point with probability $\frac{\lambda}{1+\lambda}$ and otherwise as a jumping point. To each jumping point of $N_v^i$, we associate a direction chosen uniformly among the neighbours of $v$.

For all $i$, We denote $t_v^i\geq 0$ (resp. $\tilde t_v^i$ the time when the $i^{th}$ particle arrives - by birth or jumping - on $v$ in the BRWSE (resp. in the BRWSC ) – if a particle leaves $v$ and comes back on it, it is counted again –.
For each $v$, we denote the stopping time $T_v^i$ (resp. $\widetilde T_v^i$) the time when the $i^{th}$ particle to arrive on $v$ in the BRWSE (resp. in the BRWSC) jumps out of $v$ or dies.
Then, on a site $v$, we introduce four collection of processes $(X_v^i(t))_{t\in \mathbb R_+}$, $(D_v^i(t))_{t\in \mathbb R_+}$, $(\widetilde X^i_v(t))_{t\in \mathbb R_+}$ and $(\widetilde D^i_v(t))_{t\in \mathbb R_+}$ : 
$$X_v^i(t) = (\lambda +1)\int_0^t\mathbbm 1(t_v^i \leq u \leq T_v^i)\mathrm d u,$$
$$\widetilde X_v^i(t) = (\lambda +1)\int_0^t\mathbbm 1(\tilde t_v^i \leq u \leq \widetilde T_v^i)\mathrm d u,$$
$$ D_v^i(t) = \int_0^t\mathbbm 1( t_v^i \leq u \leq T_v^i)\varrho \Psi_u(v)^\alpha\mathrm d u,$$
$$
 \widetilde D_vi(t)= \left\{
    \begin{array}{ll}
         \int_0^t\mathbbm 1(\tilde t_v^i \leq u \leq \widetilde T_v^i)\varrho n^\alpha \mathrm d u& \mbox{if $i > n$}  \\
        0 & \mbox{otherwise.}
    \end{array}
\right.$$

At time $t$ , if $M_v^i(D_v^i(t))\ne M_v^i(D_v^i(t-))$ (resp. $M_v^i(\widetilde D_v^i(t))\ne M_v^i(\widetilde D_v^i(t-))$) , then, the $i^{th}$ particles on the BRWSE (resp. in the BRWSC) dies and $T_v^i = t$ (resp. $\widetilde T_v^i(t) = t$).

If $N_v^i(X_v^i(t))\ne N_v^i(X_v^i(t-))$ (resp. $M_v^i(\widetilde X_v^i(t))\ne M_v^i(\widetilde X_v^i(t-))$) , then, we check the point of $N_v^i$ located at $X_v^i(t)$ (resp. $\widetilde X_v^i(t)$). If this a branching point, a new particle is added on $v$ in the BRWSE (resp. to the BRWSC). If this particle is the $j^{th}$ particle to arrive on $v$, we fix $t_v^j = t$ (resp. $\tilde t_v^j = t$).

Otherwise, if it is a jumping point, the $i^{th}$ particles to have arrived on $v$ jumps out of $v$ to the neighbour $v'$ of $v$ associated to this jumping point, and $T_v^i(t) = t$ (resp. $\widetilde T_v^i(t) =t$), and if the jumping particle is the $j^{th}$ to arrive on $v'$, $t_{v'}^j(t) = t$ (resp. $\tilde t_{v'}^j(t) = t$).

When a particle arrives (by birth or jumping in) among the $n$ first particle on a site $v$ in the BRWSC, we said that $x$ \textit{ collects a stamp on } $v$.

\remark{ the BRWSC is constructed to be a highly subcritical branching random walk, but ignoring the deaths for the $n$ first particles to arrive on a site.}

 It is easy to check that this construction of the BRWSE corresponds in law to the one made in \ref{sec:construction}.

\begin{lemma}[Comparison BRWSC/BRWSE ]\label{BRWSC/BRWSE}
   The BRWSC and the BRWSE can be coupled in such a way that  every jumps and branchings made in the BRWSE are also made in the BRWSC
\end{lemma}
\begin{proof}

 We define the property : 
$$\mathcal P(t) :\text{"At time $t$, for all $v$, $X_v^i(t) \leq \widetilde X_v^i(t)$"}.$$
It is enough to prove that $\mathcal P(t)$ holds for all $t$ to prove the lemma, as the jumps and branchings made by time $t$ are completely described by the collections $\left(N_v^i(X_v^i(t)), N_v^i(\widetilde X_v^i(t))\right)_{v,i}$.
   It is  true at time $t = 0$.
   Let us write $$\tau = \inf\{t\geq 0 | \exists v,i, X_v^i(t))> \widetilde X_v^i(t)\}.$$

    In particular this implies that,
    \begin{align}\label{prevbirthsdomination}
    \forall t_v^i< \tau, &\  \tilde t_v^i\leq t_v^i,
    \end{align}
    as for all $t<\tau$, all the jumps and branchings made in the BRWSE by time $t$ are also made in the BRWSC since they are determined by $N_v^i(X_v^i(t))$ and $N_v^i(\widetilde X_v^it(t))$.
    
    Assume $\tau <\infty$.
    Hence, since new particles arriving on a site $v$ are the consequences of branchings or jumps made by particles alive before, there exists $v,i$, such that $\tilde t_v^i\leq t_v^i\leq \tau $, and $X_v^i(\tau+)>\widetilde X_v^i(\tau+)$.
    Let us fix such site $v$ and $i$. Then,
    $$X_v^i(\tau) = (\lambda +1)\int_{t_v^i}^{\tau\wedge T_v^i} \mathrm d u = (\lambda +1)(\tau\wedge T_v^i-t_v^i),$$
    $$\widetilde X_v^i(\tau) = (\lambda +1)\int_{\tilde t_v^i}^{\tau\wedge \widetilde T_v^i} \mathrm d u = (\lambda +1)(\tau\wedge \widetilde T_v^i-\tilde t_v^i)$$

    Now, since $\tilde t_v^i\leq t_v^i$ and $X_v^i(\tau+) > X_v^i(\tau+)$,
    \begin{align}\label{eq:inequalitylemma}
    \widetilde T_v^i-\tilde t_v^i< T_i^v-t_v^i \text{ and }\widetilde T_v^i< \tau.
    \end{align}
    In particular, this means that the $i^{th}$ particle on $v$ in the BRWSC has died and not jumped out at time $T_v^i$.
    This implies that $i > n$.

    We introduce $$\Delta_v^i =\inf\{u | M_v^i(u)\geq 1\}.$$
    Then, $$\widetilde T_v^i-\tilde t_v^i = \frac{\Delta_v^i}{\varrho n^\alpha}.$$
    But, by definition, 
    $$\int_{t_v^i}^{T_v^i}\varrho \Psi_u(v)^\alpha\mathrm d u \leq \Delta_v^u.$$
But, remarking that for all $i> n$, $\Psi_{t_v^i}(v)> n$ by definition of the odometer,
$$T_v^i-t_v^i < \frac{\Delta_v^i}{\varrho n^\alpha} =\widetilde T_v^i-\tilde t_v^i, $$
which contradicts \ref{eq:inequalitylemma}.
Thus, $\tau = \infty$ and this concludes the proof.
\end{proof}

 In particular,  Lemma \ref{BRWSC/BRWSE} implies that the absence of local survival in the BRWSC implies the absence of local survival in the BRWSE.
\begin{proof}[Proof of Theorem \ref{thm:nolocalsurvival}]

\textbf{Bound on the conditional expectation of the number of particles dying with label smaller than $j$ coming back to $O$:}\\ 

We will now work on the BRWSC.

For all $k \in \mathbb N$, we denote $N_k$ the total number of particles that had the label $k$ at some time, id est : $$N_k = |\{x |\exists t, l_x(t) = k\}|.$$ In particular, $N_k$ is non-negative.

We fix for all $j\in \mathbb N$ : 
$$R_j = \#\{x, \exists t, P_x(t) = O \text{ and } l_x(t) \leq j\}.$$

 We will show that :
\begin{align}
        \forall j \in \mathbb N, \mathbb{E}[R_j]   \leq  3nd+\displaystyle \sum_{k=0}^jp^k\mathbb E[N_k].
\end{align}
Let $j \in \mathbb{N}$.
Knowing $N_0, ..., N_j$, we number the particles in $\{x | \exists t, \ell_x(t) \leq j\}$, according to the $(N_k)_{k\leq j}$, by $(x_u^k)_{k \in \{0, ..., j\}, u \in \{1, N_k\}}$, $k$ representing $\ell_x(\beta(x))$. Some particles are counted several times if they had several labels. 

With $j \in \mathbb N$, fixed previously, we fix :
$$C_{x} :\text{\{there exists $s\in \{1,..., j\}$ and $v \in \mathbb{S}_s$ such that, $x$ collect a stamp on a site $v$ in $\mathbb S_s$\}}.$$

Using these notations we can do the following calculations :
    \begin{align*}
         \mathbb{E}\left[R_j\right] \leq & \mathbb{E}\left[\displaystyle \sum_{h = 0}^j\displaystyle \sum_{u = 1}^{N_k}\mathbbm{1}\lr{\text{\{$x_u^k$ reaches $O$\}}}\right] \\
          \leq & \mathbb E[N_0] + \displaystyle \sum_{k=1}^j\mathbb{E}\left[\displaystyle\sum_{u=1}^{N_k} \mathbbm{1}\lr{\text{\{$x_u^k$ reaches $O$\}}}\right] \\
           \leq & \mathbb E[N_0]+ \displaystyle\sum_{k=1}^j\mathbb E\left[\sum_{u=1}^{N_k}\mathbbm{1}\lr{\text{\{$x_u^k$ reaches $O$\}}\cap C_{x_u^k}} + \mathbbm{1}\lr{\text{\{$x_u^k$ reaches $O$\}}\cap C_{x_u^k}^c}\right]\\
          = &  \mathbb E[N_0] + \displaystyle\sum_{k=1}^j\mathbb E\left[\sum_{u=1}^{N_k}\mathbb{E}\left[ \mathbbm{1}\lr{\text{\{$x_u^k$ reaches $O$\}}\cap C_{x_u^k}^c}|N_k\right]\right] \\
         &+ \displaystyle\sum_{k=1}^j\mathbb E\left[\sum_{u=1}^{N_k}\mathbb{E}\left[\mathbbm{1}\lr{\text{\{$x_u^k$ reaches $O$\}}\cap C_{x_u^k}}|N_k\right]\right].
\end{align*}
By construction of the BRWSC and the events $C_{x}$, we have the following inequality for the first sum, if $C_x^c$ holds, the particles in $\mathcal D(x)$ behave as in a branching random walk with branching rate $\lambda$, jump rate $1$ and death rate $4d(\lambda+1)$, while on $v$. The expectation of the number of particles in $\mathcal D(x)$ jumping out of $v$ is then bounded by above by $p = \frac{1}{2d}$. 

We introduce the set $W_k$ of the particles $(x_u^k)$ such that $\ell(\beta(x_u^k)) = k$, that have actually reached $\mathbb S_k$, and, for all $x\in W_k$,
$$\mathcal L_k(x) = \{y\in \mathcal D(x), \forall z\in W_k\cap\mathcal D(x)\backslash\{x\}, y\notin \mathcal D(z)\}.$$
In particular, $|W_k| \leq N_k$.
Conditioning on $W_k$, the jumps and branchings of the particles in $\left(\mathcal L_k(x)\right)_{x\in W_k}$ are independent as $x$ varies in $W_k$. 

We have then following calculations : 
\begin{align*}
        &\mathbb E\left[\sum_{u=1}^{N_k}\mathbbm{1}\lr{\text{\{$x_u^k$ reaches $O$\}}\cap C_{x_u^k}^c}|N_k\right] \\ \leq & \mathbb E\left[\displaystyle\sum_{k=1}^j\sum_{x_u^k \in W_k}|\{x \in \mathcal{L}_k(x_u^k) | \text{$x$ reached $O$, $C_{x}^c$ holds}\}|\right]\\
        \leq &\mathbb{E}\left[ \displaystyle\sum_{k=1}^j\mathbb E\left[\sum_{ x_u^k\in W_k}\displaystyle \prod_{s=1}^h|\{\text{$x\in\mathcal{L}_k(x_u^k)$ passing from $\mathbb{S}^s$ to $\mathbb{S}^{s-1}$}, C_x^c \text{ holds}\}| \mid W_k\right]\right]\\
         \leq & \mathbb E\left[ \displaystyle\sum_{k=1}^j\sum_{ x_u^k \in W_k}p.p^2...p^k\right]\\
         \leq&\mathbb E\left[\displaystyle \sum_{k=1}^j\displaystyle\sum_{u=1}^{W_k}p^k\right]\\
          \leq & \displaystyle\sum_{k=1}^jp^k\mathbb E[N_k].
\end{align*}

To handle the second sum, we introduce for all $s \in \{1, ..., j\}$, $x$ such that there exists $t, l_x(t) \leq j$,
$$C_{x}^s : \text{\{There exists $v \in \mathbb{S}_s$ such that $x$ collects a stamp on a site of $\mathbb S_{s}$ to pass from $\mathbb{S}_s$ to $\mathbb{S}_{s-1}$.\}}$$
This will allow us to do the following calculations  since we have chosen $p \leq \frac{1}{2d}$ :
\begin{align*}
          \mathbb E\left[\displaystyle\sum_{k=1}^j\sum_{u=1}^{N_k}\mathbbm{1}\lr{\text{\{$x_u^k$ reaches $O$\}}\cap C_{x_u^k}}\right] = &\mathbb E\left[\displaystyle\sum_{k=1}^j\sum_{u=1}^{N_k}\mathbbm{1}\lr{\text{\{$x_u^k$ reaches $O$\}}\cap \displaystyle \bigcup_{s=1}^j C_{x_u^k}^s}\right]\\
         = & \mathbb E\left[\displaystyle\sum_{k=1}^j\sum_{u=1}^{N_k}\mathbbm{1}\lr{\text{\{$x_u^k$ reaches $O$\}}\cap C_{x_u^k}^1}\right]\\
         & +\mathbb E\left[\displaystyle\sum_{k=1}^j\sum_{u=1}^{N_k}\mathbbm{1}\lr{\text{\{$x_u^k$ reaches $O$\}}\cap \left(C_{x_u^k}^1\right)^c\cap \displaystyle \bigcup_{s=2}^jC_{x_u^k}^s}\right]\\
          & + ... \\
          & + \mathbb E\left[\displaystyle\sum_{k=1}^j\sum_{u=1}^{N_k}\mathbbm{1}\lr{\text{\{$x_u^k$ reaches $O$\}}\cap \displaystyle \bigcap_{l = 1}^{j-1}\left(C_{x_u^k}^l\right)^c\cap \displaystyle C_{x_u^k}^j}\right]\\
          \leq & (|\mathbb{S}_1|)n + (|\mathbb{S}_2|)pn + ... + (|\mathbb{S}_j|)p^{j-1}n\\
          = & \displaystyle n\sum_{k = 1}^j(|\mathbb{S}_{k}|)p^{k-1}.
\end{align*}
However, since the degree of the vertices of $G$ is bounded above by $d$, for all $k\in \mathbb{N}$, $|\mathbb{S}_k| \leq d^k$. Thus, 
\begin{center}
    $\begin{array}{ccc}
        \mathbb E\left[\displaystyle\sum_{k=1}^j\sum_{u=1}^{N_k}\mathbbm{1}\lr{\text{\{$x_u^k$ reaches $O$\}}\cap C_{x_u^k}}\right] &\leq  & \displaystyle n\sum_{h = 1}^j(\#\mathbb{S}_{k})p^{k-1}\\
         &\leq  & n\sum_{k = 1}^jd^{k}p^{k-1}\\
         & \leq & nd \sum_{k = 0}^{j-1}(\frac{1}{2})^k\\
        & \leq & 2nd.
    \end{array}$
\end{center}
Then, we have : 
\begin{align}\label{Split R_j}
    \mathbb{E}[R_j] & \leq  3nd + \displaystyle\sum_{k=0}^jp^k\mathbb E[N_k] .
\end{align}

\textbf{Control of $\left(\mathbb{E}\left[\displaystyle \sum_{k=0}^jN_k\right]\right)_j$:}\\

Once a site $v$ in the BRWSC has its $n$ stamps given, the death rate on it becomes $4d(\lambda+1)$, and since the particles $(x_u^k)_{u,k\leq j}$ don't leave $\mathbb B_j$, it is easy to adapt the proof of lemma \ref{Bounded area} to the BRWSC to have, the first $n\#\mathbb B_j$ coming from the stamps :

\begin{align}\label{Control of sum N_k}
    \mathbb E\left[\displaystyle \sum_{k = 0}^jN_k\right] \leq n\#\mathbb B_j+2n\#\mathbb B_j\leq 3n\displaystyle\sum_{k = 0}^jd^k = 3n\frac{d^{j+1}-1}{d-1}.
\end{align}

\textbf{End of the proof:}\\
We write :
$X_0 = \displaystyle \lim_{j\rightarrow \infty} \uparrow R_j.$
By construction, with \eqref{Split R_j}, we have,
\begin{align*}
        \mathbb{E}\left[X_0\right]  =  &\displaystyle \lim_{j \rightarrow \infty}\mathbb{E}[R_j] \\
        & =   \displaystyle \lim_{j \rightarrow \infty}\mathbb{E}[R_j]\\
         & \leq  \displaystyle \lim_{j \rightarrow \infty} \left(3nd+ \displaystyle\sum_{k=0}^jp^k\mathbb{E}[N_k]\right)\\
        &  = 3nd+ \displaystyle\sum_{k=0}^{\infty}p^k\mathbb{E}\left[N_k\right].
    \end{align*}
Using \eqref{Control of sum N_k}, we bound by above $\displaystyle\sum_{k=0}^{\infty}p^k\mathbb{E}[N_k]$.

We know that $p \leq \frac{1}{2d}$, then : 
\begin{center}
    $\begin{array}{ccc}
        \displaystyle\sum_{k=0}^{\infty}p^k\mathbb{E}[N_k] & \leq &\displaystyle\sum_{k=0}^{\infty}\left(\frac{1}{2d}\right)^k\mathbb{E}[N_k].
    \end{array}$
\end{center}
If we pose,  for all $k$, 
$$(y_k)_k:= \left(\mathbb{E}[N_k]\right)_h,$$
then it is enough, to obtain our upper bound to maximize : 
    $$f(y) = \displaystyle\sum_{k=0}^{\infty}\left(\frac{1}{2d}\right)^ky_k,$$

under the constraints coming from \ref{Control of sum N_k}   :
\begin{align}\label{constraints}
    \forall j \in \mathbb{N}, \displaystyle \sum_{k = 0}^jy_k \leq 3n\left(\frac{d^{j+1}-1}{d-1}\right).  
\end{align}
Under these constraints, the maximum is reached for: $y_k = 3nd^k$ for all $k$ (by the rearranging inequality, for example).

Then, we have : 
\begin{align*}
    \mathbb{E}[X_O]  \leq   & 3nd + \displaystyle \sum_{k=0}^{\infty}(\frac{1}{2d})^k(3nd^k)\\
     = & 3nd + 6n\\
    < &\infty.
\end{align*}
Then,  $ \mathbb{E}[X_O] < \infty $ and $X_O$ is finite almost surely. The origin is thus visited almost surely by a finite number of particles. Since almost surely, each particle dies out, this completes the proof of the first claim.

Now, having fixed a site $v$, labelizing the particles from the furthest their ancestors went away from $\mathbb B(O, d(O,v))$ instead of $O$, the proof can be adapted to have no local survival on any site $v$.

\end{proof}
\section{Proof of Theorem ~\ref{thm:nosurvivalonZ} : Absence of survival on \texorpdfstring{$\mathbb{Z}$}{Z} }

We use the construction of the BRWSE from Section \ref{subsec:localconstruction3}, and we keep the labelization from Section \ref{sec:nolocalsurvival}.

Let 
$$F_i = \{x | \exists, t, l_x(t-) < l_x(t) = i\}, f_i = \#F_i.$$

Let $M \in \mathbb R_+$.
Recalling the notations from Section \ref{sec:construction}, for all $i\in \mathbb N$,  we introduce the events :
$$\mathcal E_i(M) =\displaystyle \bigcap_{\epsilon \in \{-1,1\}}\bigcap_{k\leq M}\left\{\exists t, M_{\epsilon i}^{k}(\varrho t) = 1,N_{\epsilon i}^{k}((\lambda+1)t) = 0 \right\},$$

The events $\mathcal E_i(M)$ are i.i.d., hold with positive probability and imply that the first $M$ inner events on $\{-i,i\}$ are deaths. In particular, the first $M$ particles to arrive on $-i$ and $i$ die without branching or jumping out.

\subsection{Stochastic domination}
Let $i\geq 1$.
    We consider the set $S = [-i,i]$, and the blue and yellow particles according to this set according to the notation of Lemma \ref{Bounded area}. We change the process to kill particles when they leave $[-i,i]$. We call this process the \textit{sink process} on $[-i,i]$. The number of blue particles on each site at each time is dominated by particles on each site in the sink process. 
    In particular, 
    $f_i|(\mathcal E_k(M), k \geq i)$ is dominated by $g_i$, the equivalent of $f_i$ in the sink process on $[-i,i]$ (we kill particles on $\{-i-1,i+1\}$ just after they change their label to define properly $g_i$).
    In particular, the different $(g_i)_i$ are defined on different processes.

    If we denote $$\mathcal G_i = \sigma\{M^k_j, N^k_j, k, |j|\leq i \},$$
    for all $j > i$, $\mathcal E_j(M)$ is independent from $\mathcal G_i$.
\begin{lemma}\label{Techniclemma}
    On $\mathbb Z$, there exists a constant $C$ such that, for all $i$, $\mathbb P(g_i > M)\leq \frac{CK}{M},$
    with $K = \left(\frac{3(\lambda+1)}{\varrho}\right)^\frac{1}{\alpha},$ the constant from Lemma \ref{Bounded area}.
\end{lemma}
\begin{proof}
    
    Let $i\geq 1$.

    Using the notations from Lemma \ref{Bounded area}, for all $k\in [-i,i]$, we denote 
$u_t(k) = \mathbb E[M_t(k)]$.
We take $K$ large enough such that after $\tau_v$, the time when $\Psi(v)\geq K$, a particle as a probability smaller than $\frac{1}{8}$ to jump out of $v$ before dying. We split as in Lemma \ref{Bounded area}, $M_t(v)$ into $A_t(v)$ and $B_t(v)$. 
Again, for all $v$, for all $t$, $A_t(v)\leq 2K$
The site $k$ can receive particles from $k-1$ and $k+1$, these sites can send up to $K$ particles to $k$, and then if we denote $J_t(k\pm1)$, the number of particles jumping out of $k\pm1$ after $\tau_{k\pm1}$, for all $t$,
$$\mathbb E[J_t(k\pm1)]\leq \frac{1}{8}\mathbb E[B_t(k\pm1)].$$
So, for all $t$, \begin{align*}
u_t(k) & \leq CK + 2\mathbb E[A_t(k\pm1)]+(1+\frac{1}{3})\mathbb E[J_t(k\pm1)] \\
&\leq CK + (1+\frac{1}{3})\mathbb E[B_t(k\pm1)]/8,
\end{align*}
with $C$ a constant that can change through the lines.
There exists then, a constant $C > 0 $ and $c\in (0,1)$, such that forall $k \in [-i,i]$, 
$$u_t(k) \leq CK +\frac{1}{4}(u_t(k+1)+u_t(k-1)).$$
So,  $$\sup_{k\in [-i,i]}u_\infty(k) \leq 2CK. $$
Since $g_i \leq u_\infty(i)+u_\infty(-i))$,
Hence, by Markov inequality, $\mathbb P(g_i> M)\leq \frac{4CK}{M}$.
\end{proof}

\begin{proof}{Proof of Theorem \ref{thm:nosurvivalonZ}.}

According to the definition $\mathcal E_{i}(M)$, if there exists $i$ such that $\{f_i\leq M\}\cap \mathcal E_{i+1}(M)$ holds, $PS$ does not hold.

Since $f_i$ is dominated by $g_i$, it is enough to prove that 
$$\mathbb P\left(\displaystyle \bigcup_i \{g_i\leq M\}\cap \mathcal E_{i}(M)\right) = 1$$

By Fatou's Lemma, 
$$\mathbb P\left(\displaystyle \bigcap_i\bigcup_{j\geq i}\{g_i \leq M\}\right)\geq 1 - \frac{CK}{M}.$$
So, $\{g_i\leq M\}$ occurs infinitely often, and since there exists $q_M > 0$ such that for all $i$, $\mathbb P(\mathcal E_i(M)) \geq q_M$, and $\mathcal E_i(M)$ is independent from $\mathcal G_{i-1}(M)$, for all $M$, 
$$\mathbb P\left(\displaystyle \bigcup_{i}\mathcal E_i(M)\cap \{g_i\leq M\}\right) \geq 1- \frac{CK}{M}.$$

Thus, for all $M$, $\mathbb P(PS) < \frac{CK}{M},$ and then sending $M$ to infinity, almost surely, $PS$ does not hold.

\end{proof}
\section{Proof of Theorem~\ref{thm:survivalZd} \texorpdfstring{$(\alpha \leq1)$}{(alpha <= 1} : survival in \texorpdfstring{$\mathbb{Z}^d$ ($d\geq 2$)}{Z d} for \texorpdfstring{$\alpha \leq 1$}{alpha <= 1} and \texorpdfstring{$\lambda >0$}{lambda > 0} fixed for \texorpdfstring{$\varrho$}{varrho} small enough}\label{sec:Zdalpha<=1}

In this section, we take inspiration from the tesselation of $\mathbb Z^d$ into boxes as it is done in Stauffer in \cite{STA}  a and Gracar and Stauffer in\cite{GS19}.
\paragraph{Tessellation}
Let $D>0$ that we will choose large later. We tesselate $\mathbb{Z}^d$ into boxes : 
Let $L \in \mathbb{N}$ that we will fix large later. For all $i$  in $\mathbb{Z}^d$, we call the box $i$ the set $$ Q(i) = iL + [-\frac{L}{2},\frac{L}{2}]^d,$$ the central box $i$, the box $$Q_{center}(i)=iL + [-\frac{L}{6}, \frac{L}{6}],$$ and the extended box 
$$Q_{extended}(i) =  iL + [-DL/2, DL/2].$$
We choose $D$ large enough such that,
$$\forall i \in \mathbb Z^d, \forall i' \in \mathbb B(i,1), Q_{center}(i') \subset Q_{extended}(i).$$
\begin{center}
    \includegraphics[scale = 0.3]{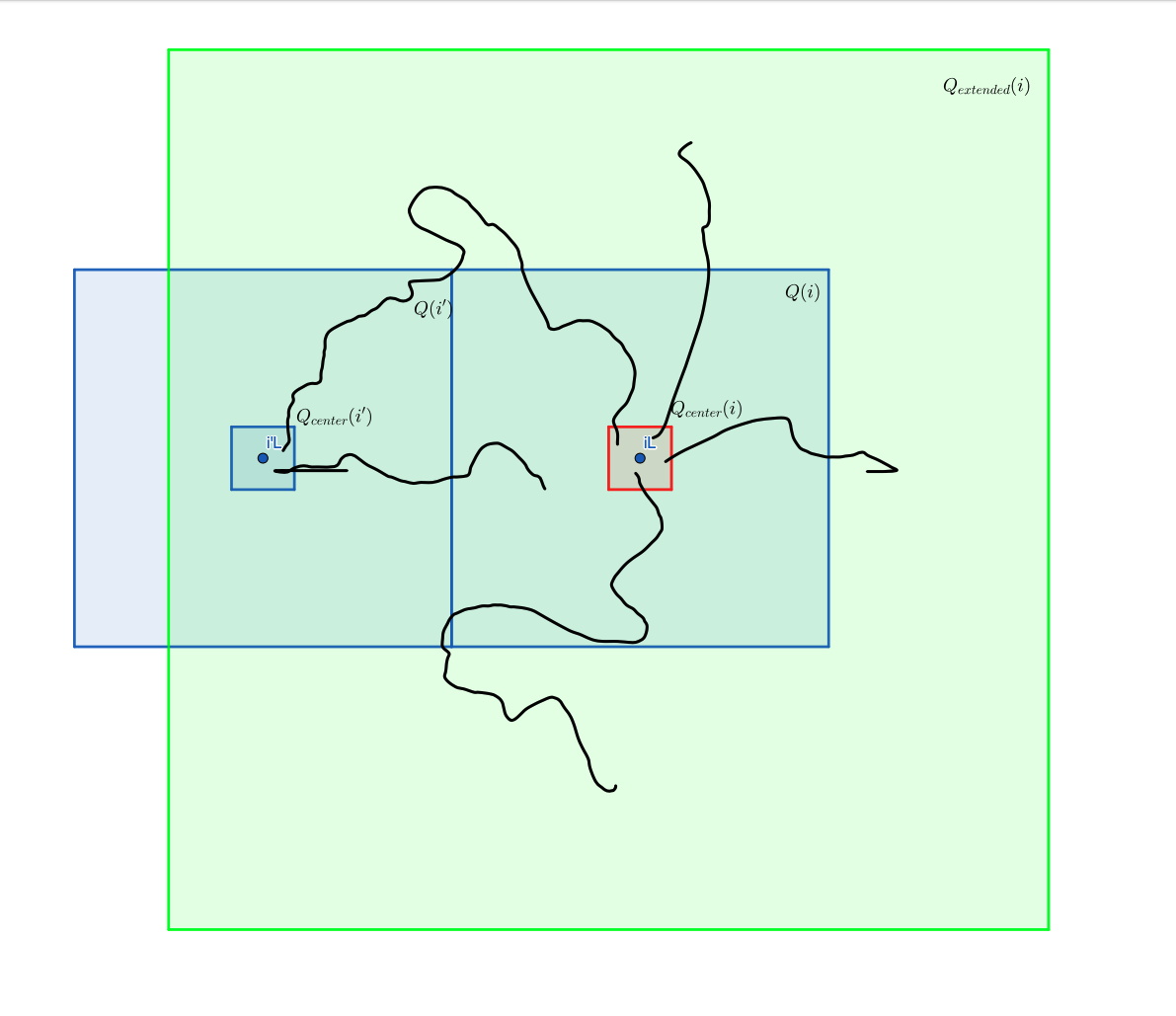}\\
    Figure 2. \\
    \textit{The particles go from the box $Q_{extended}(i)$ to the center of the neighbour boxes. In particular, it is important that for all $i$, for all $i' \in \mathbb{S}_1(i,1)$,\  $Q_{center}(i') \subset Q_{extended}(i)$.}
\end{center}

We will again use a tweak in the construction. 
\subsection{Path Construction} \label{Path Construction}
 We start by defining in general a path $\gamma$ starting at $O$ by drawing two independent Poisson Point Process $(J_\gamma(t))$ and $(B_\gamma(t))$ of parameter $1$ and $\lambda$ that will indicate respectively the time the particle who would follow $\gamma$ jumps or branches : 
To each point of $J_\gamma$, we associate independently a direction of $\mathbb Z^d$.and we translate the path to the $P_{\alpha(x)}(x)$. The path also includes the branching - only the point in time and space where there is a branching, not the paths of the new particles born. 
 
To each box, $Q(i)$, we associate randomly a path $\gamma_i$ on $\mathbb Z^d$ associated with an exponential random variable $T_{\gamma_i}$ of parameter $1$. The first time a particle $x_i$ enters $Q_{center}(i)$ at time $t_i$, we fix the path $\gamma_{x_i}$ that $x_i$ will follow to $\gamma_i$, and we set for all $t$,
$$L_{x_i}(t)  = \int_{t_i}^t\varrho \Psi_s(P_{x_i}(s))^\alpha \mathrm d s.$$
The particle $x_i$ will follow the path $\gamma_i$ until it leaves $Q_{extended}(i)$ or until it dies at the first time $t$ satisfying $L_{x_i}(t) > T_{\gamma_i}$.

We associate also to $Q(i)$ a pile $\mathcal W_i$ of $qL\lambda$ paths, and to each $\gamma\in Q(i)$, we associate an exponential random variable $T_\gamma$ of parameter $1$. For the first $qL\lambda$ descendants $x$ of $x_i$ to be born in $Q(i)$, we draw a path $\gamma$ from $\mathcal W_i$ and fix the path $\gamma_x$ that $x$ will follow, until it leaves $Q_{extended}(i)$ or dies when $\int_{\alpha(x)}^t\varrho \Psi_s(P_{x}(s))^\alpha \mathrm d s > T_\gamma$, to match the path $\gamma$.

The rest of the particles follow the process constructed in \ref{subsec:localconstruction2}.

We couple then the paths $\gamma_i$ and $\mathcal W_i$

\subsection{Preparation}\label{subsec:preparationZ^d}
For a box $Q(i)$, we introduce the following event. :
$$C_i =  \left\{\forall v \in Q_{extended}(i), \ \Psi_\star(v)\leq \left(\frac{\lambda}{\varrho}\right)^\frac{1}{2\alpha}\right\}.$$

Let $M > 0$.

For a path $\gamma$, and two sites $(v,w)\in Q(i)\times Q_{extended}(i)$, we denote $V^i_{v,w}(\gamma)$ the number of times the path $\gamma_v$ starting from $v$ visits the site $w$ or branches on $w$ before leaving $Q_{extended}(i)$.

We introduce the event,
$$\mathcal E_i^{(0)} = \{\forall \gamma \in \{\gamma_i\}\cup \mathcal W_i, \forall (v,w)\in Q(i)\times Q_{extended}(i), V^i_{v,w}(\gamma) \leq M\}$$

\subsubsection{When \texorpdfstring{$C_i$}{C i} holds}

For a path $\gamma$, we fix the time $$\tau_{out}(\gamma) = \inf\left\{t\geq 0, |\gamma(t)| > \frac{L}{3}\right\}.$$

For a path $\gamma$, and a site $v \in Q(i)$, we will denote $\gamma^v$ the realization of such a path starting at $v$. Let $i'$ such that $\vert \vert i-i'\vert \vert = 1$. We have : 
\begin{align}\label{Deathlowdeathrate}
    \forall L, \displaystyle \lim_{\varrho \rightarrow 0} \mathbb P \left(\frac{T_\gamma}{\sqrt{\lambda\varrho}} \geq L^2\right) = 1
\end{align}
And then, a corollary of Local Central Limit Theorem (see \cite{STA} Lemma B.1 for the used statement, or \cite{LL10} for a more complete result) gives also, if we denote $$u_{v, i', \gamma} = \displaystyle \inf \{u > 0 \vert \gamma^v(u) \in  Q_{center}(i')\},$$  
\begin{align}\label{takenpath}
    \mathbb P\left(\{u_{v, i', \gamma} \leq L^2\}\cap\{ \forall u \leq u_{v,i', \gamma}, \gamma^v(u) \in Q_{extended}(i)\}\right) \geq a(d) - \left(1-\exp\left[-a'(d)\frac{L^2}{D^2L^2}\right]\right)
\end{align}
Where $a(d), a'(d) >0$ are constants depending only on $d$. 
Now, we choose $D$ large enough depending on $d$ in such a way that $a(d) - \left(1-\exp\left[-a'(d)/K^2\right]\right) = p^\star>0$

We fix the event : 
$$ E(\gamma, v, i, i') = \left\{u_{v,i', \gamma} \leq L^2\right\}\cap\left\{ \forall u \leq u_{v,i', \gamma}, \gamma^v(u) \in Q_{extended}(i)\right\}\cap\left\{\frac{T_\gamma}{\sqrt{\lambda\varrho}}  \geq L^2\right\}.$$

Using \eqref{Deathlowdeathrate} and \eqref{takenpath}, we have : 
\begin{align}
    \displaystyle  \underset{L \rightarrow \infty}{\underline{\lim}} \underset{\varrho \rightarrow 0}{\underline{\lim}} \mathbb P (E(\gamma, v, i, i')) = c(d) > 0.
\end{align}
And this convergence is uniform in $v, i$ and $i'$.
We fix :
\begin{align}p := \displaystyle \inf\{ \mathbb P (E(\gamma, v, i, i')\vert v \in Q(i), i' \in \mathbb B(i,1) \}. \end{align}

In particular, $p$ does not depend on $i, i'$ or $\gamma$, and
\begin{align}\label{controlp}
\forall L, \displaystyle  \underset{\varrho \rightarrow 0}{\underline{\lim}}p \geq p^\star > 0.
\end{align}

Let consider an arbitrary complete order $\preceq$ on $\mathbb S_1^d$ the sphere of radius $1$ in $\mathbb Z^d$. For every $i \in \mathbb Z^d$, we can then rank its neighbour according to the order $\preceq$.
We associate to every box $Q(i)$ independently a pile $\mathcal K_i$ of Bernoulli random variables of parameter $p$.
If we note $x_i$ the first particle to enter $Q_{center}(i)$, for each particle $x$ direct son of $x_i$ born after $x_i$ entered $Q_{center}(i)$ and before $x_i$ has left $Q(i)$, while considering the neighbour $i'$ of $i$, we pull a random variable from $\mathcal K_i$. If it is $1$, then, we couple the trajectory of $x$ with a path $\gamma_x$ satisfying $E(\gamma_x, P_x(\alpha(x)), i, i')$, and we consider the next neigbour of $i$. If the random variable is $0$, then, we do not consider the trajectory of the particle $x$ but we couple its trajectory with the fact that the random variable drawn was $0$ (as done in \cite{STA}, Theorem $3.3$).

Let fix $q \in (0,\frac{1}{3})$. We now introduce the following events :
\begin{align*}\mathcal E_i^{(1)} &= \left\{B_{\gamma_i}\left(\left(\frac{1}{\sqrt{\lambda\varrho}}T_{\gamma_i}\right)\wedge \tau_{out}(\gamma_i)\right)\geq qL\lambda \right\},\\
\mathcal E_i^{(2)}& = \left\{\displaystyle \sum_{j =1}^{qL\lambda}\mathcal K_i(j) \geq 2d\right\}.
\end{align*}

The events $(\mathcal E_i^{(1)}\cap\mathcal E_i^{(2)})_i$ are independents.
\begin{lemma}\label{Control C_i}
    If $C_i\cap\mathcal E_i^{(1)}\cap \mathcal E_i^{(2)}$ holds, and if $Q_{center}(i)$ is visited by a particle, then for all $i'\in \mathbb Z^d$, such that $||i-i'|| = 1$, $Q_{center}(i')$ is visited by a particle. 
\end{lemma}
\begin{proof}
    Let us assume that $C_i\cap\mathcal E_i^{(1)}\cap \mathcal E_i^{(2)}$ holds and $Q_{center}(i)$ is visited by a particle.
    $C_i$ ensures that the death rate on $Q_{extended}(i)$ is smaller than $\varrho\left(\left(\frac{\lambda}{\varrho}\right)^\frac{1}{2\alpha}\right)^\alpha = \sqrt{\lambda\varrho}$.
    Since $Q_{center}(i)$ is visited, we can denote $x_i$ the first particle to visit $Q_{center}(i)$ and $\tau_i$ the time when $x_i$ entered $Q_{center}(i)$. Since $C_i$ holds, according to the path construction of Subsection \ref{Path Construction}, $$\beta(x_i) - \tau_i \geq  \frac{T_{\gamma_i}}{\sqrt{\lambda\varrho}}\ge L^2.$$
    Then, since $\mathcal E_i^{(1)}$ holds and using the size of $Q_{center}(i)$ inside $Q(i)$, $x_i$ gives birth to more than $qL\lambda$ particles inside $Q(i)$, as $d(Q_{center}(i), \partial Q_{extended}(i)) \geq \frac{L}{3}$.
    Then, $x$ has more than $qL\lambda$ sons while in $Q(i)$, and $\mathcal E_i^{(2)}$ ensures that these sons will visit all the inner boxes of the neighbours of $i$ :  if a son $x$ of $x_i$ born on $Q(i)$ while considering the neigbour $i'$ of $i$, is associated to a random variable $1$ from $\mathcal K_i$, the path $\gamma_x$ that $x$ will follow from $P_x(\alpha(x))\in Q(i)$, satisfies $E(\gamma_x, P_x(\alpha(x), i, i')$ holds. Thus, $x$ will go from $P_{x}(\alpha(x))$ to $Q_{center}(i')$ without leaving $Q_{extended}(i)$, and then, without dying since $C_i$ holds. 
\end{proof}
Then, if $C_i\cap\mathcal E_i^{(1)}\cap\mathcal E_i^{(2)}$ holds, if $Q_{center}(i)$ is visited, for every neighbour $i'$ of $i$, $Q_{center}(i')$ is visited by a particle.

\subsubsection{When \texorpdfstring{$C_i$}{C i} does not hold}

If $C_i^c$ holds, it means that there is a site $v$ in $Q_{extended}(i)$ such that $\Psi_\star(v) > \left(\frac{\lambda}{\varrho}\right)^\frac{1}{2\alpha}$. We will show that when $\varrho$ is small, the particles whose ancestors were on $v$ will be enough to cover all $Q_{extended}(i)$ and in particular, for all $i'$ neighbour of $i$, $Q_{center}(i)$ will be visited.

We will use an argument quite similar than the one used in \ref{TheoremSurvivalalpha1}. 
Let $c\in ]0,1[$ that we will fix later.
We use the same notations that the ones in \ref{TheoremSurvivalalpha1}, at the difference that we replace $\ell$ with $\ell_\alpha : x \mapsto \ln(1+\frac{1}{\varrho x^\alpha})$.
Let consider the event :
$$A_v = \displaystyle \bigcap_{v', ||v'-v||=1}\bigcap_{h \in \left[\!\left[\left(\frac{c}{8d}\right)^{(DL)^d}\left(\frac{\lambda}{\varrho}\right)^\frac{1}{2\alpha}, \left(\frac{\lambda}{\varrho}\right)^\frac{1}{2\alpha}\right]\!\right]}\left\{\#\left\{1\leq k\leq c\frac{h}{2}, \mathcal J^v(k) = v'\right\}\geq \frac{c}{4d}\frac{h}{2} \right\}.$$

We consider afterwards the following events : 

\begin{align}
\mathcal E_i^{(3)} & = \left\{\forall v \in Q_{extended}(i), \forall h \in \left[\!\left[\left(\frac{c}{8d}\right)^{(DL)^d}\left(\frac{\lambda}{\varrho}\right)^\frac{1}{2\alpha}, \left(\frac{\lambda}{\varrho}\right)^\frac{1}{2\alpha}\right]\!\right], N^v_{\left(h-c\frac{h}{2}\right)\ell_\alpha\left(h+M(1+qL\lambda)\right)} \geq c\frac{h}{2}\right\},\nonumber\\
\mathcal E_i^{(4)} &= \displaystyle \bigcap_{v \in Q_{extended}(i)}A_v\nonumber.
\end{align}
This shall ensures that for $v \in Q_{extended}(i)$, if $\Psi_\star(v) \geq (\frac{c}{8d})^{L^{2}}(\frac{\lambda}{\varrho})^\frac{1}{2\alpha}$, $v$ will send more than $c\frac{\Psi_\star(v)}{2}\wedge c\frac{(\frac{\lambda}{\varrho})^\frac{1}{2\alpha}}{2}$ particles to its neighbours (since the process $N^v$ is increasing for all $v$ - we just have to look at the argument used in section \ref{TheoremSurvivalalpha1} - the $M(1+qL\lambda)$ in $\ell_\alpha$ is coming from the particles directed by paths and not by $N^v$, combined with $\mathcal E_i^{(0)}$).

Under the event $\mathcal E_i^{(3)}$, $A_v$ this event ensures that if more than $c\frac{h}{2}$ particles leave $v$ for any $h \in [(\frac{c}{4d})^{L^2}(\frac{\lambda}{\varrho})^\frac{1}{2\alpha}, (\frac{\lambda}{\varrho})^\frac{1}{2\alpha}]$, each neighbour of $v$ will receive more than $\frac{c}{4d}\frac{h}{2}$ from $v$.

\begin{lemma}\label{Control C_i^c}
    Let $i \in \mathbb Z^d$.
    If $C_i^c\cap\mathcal E_i^{(3)}\cap \mathcal E_i^{(4)}$ holds, then for all $i'\in \mathbb Z^d$, such that $||i-i'||\leq1$, $Q_{center}(i')$ is visited by a particle. 
\end{lemma}
\begin{proof}
Let us assume that $C_i^c\cap\mathcal E_i^{(3)}\cap \mathcal E_i^{(4)}$ holds.
Since $C_i^c$ holds, there exists a site $v_0 \in Q_{extended}(i) $ such that $\Psi_\star(v) \geq (\frac{\lambda}{\varrho})^\frac{1}{2\alpha}$.
But as shown in the proof of Lemma  \ref{Lemma:epsilonbound}, $\mathcal E_i^{(3)}\cap \mathcal E_i^{(0)}$ implies that $v_0$ will send more than $c\left(\frac{\left(\frac{\lambda}{\varrho}\right)^\frac{1}{2\alpha}}{2}\right)$ particles, since the application $h \mapsto (h-c\frac{h}{2})\ell_\alpha(h+M(1+qL\lambda))$ is increasing for $\alpha \leq 1$ and $\varrho$ small enough, and the contibution from the particles coming from the paths $\gamma_i$ and $\mathcal W_i$ is bounded by $M(1+qL\lambda)$ if $\mathcal E_i^{(0}$ holds .

The event $A_{v_0}$ holding because $\mathcal E_i^{(4)}$ holds,  implies then that each neighbour of $v_0$ will receive more than $\frac{c}{4d}\left(\frac{\left(\frac{\lambda}{\varrho}\right)^\frac{1}{2\alpha}}{2}\right)$ particles. 
Then, each neighbour $v'$ of $v_0$ verifies $\Psi_\star(v') \geq \frac{c}{4d}\frac{\left(\frac{\lambda}{\varrho}\right)^\frac{1}{2\alpha}}{2} \geq  (\frac{c}{8d})^{(DL)^d}(\frac{\lambda}{\varrho})^\frac{1}{2\alpha}$. Since $v'\in Q_{extended}(i)$, $\mathcal E_i^{(3)}$ and $\mathcal E_i^{(4)}$ allow us to do the same reasoning that for $v_0$, and so on, each site $v$ sending to each of its neighbours more than $\frac{c}{8d}\times(\Psi_\star(v)\wedge(\frac{\lambda}{\varrho})^\frac{1}{2\alpha})$ as soon as $\Psi_\star(v) \geq  \left(\frac{c}{8d}\right)^{(DL)^d}\left(\frac{\lambda}{\varrho}\right)^\frac{1}{2\alpha}$. And since $Q_{extended}(i)$ is composed of $(DL)^d$ sites, an immediate recursion shows, using for each site $\mathcal E_i^{(3)}\cap \mathcal E_i^{(4)}$, that every site $v$ of $Q_{extended}(i)$ receives more than $(\frac{c}{4d})^{(DL)^d}\left(\frac{\lambda}{\varrho}\right)^\frac{1}{2\alpha}$ particles.

In particular, since for each $i' \in \mathbb Z^d$ such that $||i-i'||\leq1$, $Q_{center}(i')\subset Q_{extended}(i)$ and then, $Q_{center}(i')$ is visited by a particle.
\end{proof}

\subsection{Proof of Theorem  \ref{thm:survivalZd} in the case \texorpdfstring{$\alpha \leq 1$}{alpha <= 1}}
\begin{proof}[Proof of Theorem \ref{thm:survivalZd} in the case $\alpha \leq 1$]

\textbf{\hypertarget{argumentpercolation}{Arguments from percolation}}

 For all $i\in \mathbb Z^d$, we fix $$\mathcal A_i = \sigma\left(\left(\mathcal E_{i'}^{(k)}\right)_{0\leq k\leq 4}|i', Q_{extended}(i)\cap Q_{extended}(i') = \emptyset\right).$$
 
 For all $i$, for all $k$, $\mathcal E_{i}^{(k)}$ is independent from $\mathcal A_i$, since all $\mathcal E_{i}^{(k)}$  depends only from the Poisson Point Processes $N^v$ of sites in $Q_{extended}(i)$, the path $\gamma_i$ and the piles $\mathcal W_i$ and $\mathcal K_i$ for the box $i$.

 Lemma \ref{Control C_i} and Lemma \ref{Control C_i^c} ensures that if $\displaystyle \bigcap_{k=1}^4\mathcal E_i^{(k)}$ holds, if $Q_{center}(i)$ is visited, then for all $i'$ neighbour of $i$, $Q_{center}(i')$ is visited by a particle.
 
We say then that a box $Q(i)$ is \textit{good} if $\displaystyle \bigcap_{k=1}^4\mathcal E_i^{(k)}$ holds. It is then enough to show that good sites percolates to have : $\mathbb P(PS) > 0$.

We will use the Liggett-Schonmann-Stacey result \cite{LSS97}, defining the \textit{neighbours} of a box $Q(i)$ by all the boxes $Q(i')$ such that $Q_{extended}(i')\cap Q_{extended}(i) \ne \emptyset$. In particular, box $Q(i)$ has less than $D^d$ neighbours in his neighbourhood in order to apply Liggett-Schonmann-Stacey result.

Using the fact that for all $i$, $\displaystyle \bigcap_{k=0}^4\mathcal E_i^{(k)}$ is independent from $\mathcal A_i$, it is enough to show that $$\displaystyle \lim_{L\rightarrow\infty}\lim_{\varrho \rightarrow 0}\mathbb P\left(\displaystyle \bigcap_{k=0}^{4}\mathcal E_i^{(k)}\right) = 1.$$

\textbf{Control of $\mathbb P(\mathcal E_i^{(0)}$: }
For a box $Q_{extended}(i)$ fixed, the Green function of the Random Walk starting on $v\in Q(i)$ on the domain $Q_{extended}(i)$ is a function of $(v,L)$ (see Lawler and Limic, 2010\cite{LL10}, page 75 for example).
Paths are independent from $\varrho$, and since the average number of branching a particle makes on a site $v$ before jumping out of it or dying is bounded above by $\lambda$, there exists a function $f_{\lambda}(L)$ such 
$$\mathbb E[\displaystyle \sup_{(v,w)\in Q(i)}V^i_{v,w}(\gamma)]\leq f_\lambda(L).$$
Suming on a finite number of paths ($1+qL\lambda$), Markov inequality implies then that uniformly on $\varrho$,
\begin{align}\label{resultE0}
    \forall L, \displaystyle \lim_{M\rightarrow \infty}\mathbb P(\mathcal E_i^{(0)}) &= 1
\end{align}
\textbf{Control of $\mathbb P(\mathcal E_i^{(1)})$ :}

We recall that : 
\begin{align}\label{control epsilon (1)}
    \mathbb P(\mathcal E_i^{(1)}) &\geq \mathbb P\left(B_{\gamma_i}\left(\left(\frac{1}{\sqrt{\lambda\varrho}}T_{\gamma_i}\right)\wedge \tau_{out}(\gamma_i)\right)\geq qL\lambda\right).
\end{align}
Then, since the branching rate for the path $\gamma_i$ is constant equal to $\lambda$, it is immediate that : 
\begin{align}\label{Step1(1)}
    \forall L, \displaystyle \lim_{\varrho\rightarrow 0} \mathbb P(\mathcal E_i^{(1)}) = \mathbb P\left(B_{\gamma_i}(\tau_{out}(\gamma_i)\geq qL\lambda\right).
\end{align}
The Local Central Limit Theorem implies that there exists a constant $c$ such that : 
\begin{align}\label{step2(1)}
    \mathbb P\left(\tau_{out}(\gamma_i)\geq \frac{L}{3}\right)& =\mathbb P\left(\left\{\forall 0\leq u \leq \frac{L}{3}, \gamma_i(u) \in \mathbb B\left(O, \frac{L}{3}\right)\right\}\right)\nonumber\\
    &\geq 1- \exp[-c\frac{L}{3}]\nonumber\\
    & \underset{L\rightarrow \infty}\longrightarrow 1.
\end{align}
The number of branching made by $\gamma_i$ before local time $\frac{L}{3}$ follows a Poisson law of parameter $\lambda\frac{L}{3}$. But a Chernoff Bound for Poisson (Lemma 4, \cite{GS19}) gives us then, since $q\in (0,\frac{1}{3})$ : 
\begin{align}\label{step3(1)}
    \mathbb P\left(B_{\gamma_i}\left(\lambda\frac{L}{3}\right)\leq qL\lambda\right) & \leq q\lambda L\exp\left[-\frac{L\lambda(1-3q)^2/3}{2}\right]\nonumber\\
    & \underset{L\rightarrow \infty}\longrightarrow 0.
\end{align}
Then, \eqref{Step1(1)}, \eqref{step2(1)} and \eqref{step3(1)} imply that ,
We have then : 
\begin{align}\label{ConclusionE_i^{(1)}1}
    \displaystyle \lim_{L\rightarrow \infty}\lim_{\varrho \rightarrow 0} \mathbb P(\mathcal E_i^{(1)}) = 1.
\end{align}

\textbf{Control of $\mathbb P(\mathcal E_i^{(2)})$ :}

Recalling $\mathcal E_i^{(2)}= \left\{\displaystyle \sum_{j =1}^{qL\lambda}\mathcal K_i(j) \geq 2d\right\} $, independent from $M$, since each elements of $\mathcal K_i$ are independents and are equal $1$ with probability $p$, since according to \eqref{controlp}, $$\displaystyle \underset{L \rightarrow \infty}{\underline{\lim}} \underset{\varrho \rightarrow 0}{\underline{\lim}}p \geq a(d) > 0,$$ 

\begin{align}\label{ConclusionE_i^{(2)}1}
    \displaystyle \lim_{L\rightarrow \infty}\lim_{\varrho \rightarrow 0} \mathbb P(\mathcal E_i^{(2)}) = 1.
\end{align}

\textbf{Control of $\mathbb P(\mathcal E_i^{(3)})$}

$$\mathcal E_i^{(3)} = \left\{\forall v \in Q_{extended}(i), \forall h \in \left[\!\left[\left(\frac{c}{8d}\right)^{(DL)^d}\left(\frac{\lambda}{\varrho}\right)^\frac{1}{2\alpha}, \left(\frac{\lambda}{\varrho}\right)^\frac{1}{2\alpha}\right]\!\right], N^v_{\left(h-c\frac{h}{2}\right)\ell_\alpha\left(h+M(1+qL\lambda)\right)} \geq c\frac{h}{2}\right\}.$$

All the events $$\left(\left\{\forall h \in \left[\!\left[\left(\frac{c}{8d}\right)^{(DL)^d}\left(\frac{\lambda}{\varrho}\right)^\frac{1}{2\alpha}, \left(\frac{\lambda}{\varrho}\right)^\frac{1}{2\alpha}\right]\!\right], N^v_{\left(h-c\frac{h}{2}\right)\ell_\alpha\left(h+M(1+qL\lambda)\right)} \geq c\frac{h}{2}\right\}\right)_v,$$ are i.i.d.\. By independence, using the fact that $h$ is an integer, we have : 
\begin{align}\label{ControlE_i3}
    &\mathbb P(\mathcal E_i^{(3)}) \nonumber\\&= \left(1- \mathbb P\left(\bigcup_{h \in \left[\!\left[\left(\frac{c}{8d}\right)^{(DL)^d}\left(\frac{\lambda}{\varrho}\right)^\frac{1}{2\alpha}, \left(\frac{\lambda}{\varrho}\right)^\frac{1}{2\alpha}\right]\!\right]}\left\{N^v_{\left(h-c\frac{h}{2}\right)\ell_\alpha\left(h+M(1+qL\lambda)\right)}< c\frac{h}{2}\right\}\right)\right)^{(DL)^d}\nonumber \\ 
    & \geq \left(1-\underset{h \in\left[\!\left[\left(\frac{c}{8d}\right)^{(DL)^d}\left(\frac{\lambda}{\varrho}\right)^\frac{1}{2\alpha}, \left(\frac{\lambda}{\varrho}\right)^\frac{1}{2\alpha}\right]\!\right] }{\sup}\mathbb P\left(N^v_{\left(h-c\frac{h}{2}\right)\ell_\alpha\left(h+M(1+qL\lambda)\right)}< c\frac{h}{2}\right)\left(\frac{\lambda}{\varrho}\right)^\frac{1}{2\alpha}\left(1-\left(\frac{c}{8d}\right)^{(DL)^d}\right)\right)^{(DL)^d}
\end{align}

Let $u \in [0,1]$, and $$z = u\left(\frac{c}{8d}\right)^{(DL)^d}\left(\frac{\lambda}{\varrho}\right)^\frac{1}{2\alpha}+(1-u) \left(\frac{\lambda}{\varrho}\right)^\frac{1}{2\alpha} \in\left[\left(\frac{c}{8d}\right)^{(DL)^d}\left(\frac{\lambda}{\varrho}\right)^\frac{1}{2\alpha}, \left(\frac{\lambda}{\varrho}\right)^\frac{1}{2\alpha}\right]. $$

A classic lower tail for Poisson random variable gives, since : $\mathbb E\left[N^v_{\left(z-c\frac{z}{2}\right)\ell_\alpha\left(z+M(1+qL\lambda)\right)}\right]= \left(z-c\frac{z}{2}\right)\ell_\alpha\left(z+M(1+qL\lambda)\right)$ : 
\begin{align}\label{Control N^v}
    &\mathbb P\left(N^v_{\left(z-c\frac{z}{2}\right)\ell_\alpha\left(z+M(1+qL\lambda)\right)}\leq \frac{1}{2}\left(z-c\frac{z}{2}\right)\ell_\alpha\left(z+M(1+qL\lambda)\right)\right) \nonumber\\&\leq \frac{1}{2}\left(z-c\frac{z}{2}\right)\ell_\alpha\left(z+M(1+qL\lambda)\right)\nonumber\\
    &\times\exp\left[-\frac{1}{8}\left(z-c\frac{z}{2}\right)\ell_\alpha\left(z+M(1+qL\lambda)\right)\right]
\end{align}
But, $$\forall L, \displaystyle \lim_{\varrho \rightarrow 0}\left(z-c\frac{z}{2}\right)\ell_\alpha\left(z+M(1+qL\lambda)\right) = \infty,$$
and then,
\begin{align}
    \forall L, \displaystyle \lim_{\varrho \rightarrow 0} \mathbb P\left(N^v_{\left(z-c\frac{z}{2}\right)\ell_\alpha\left(z+M(1+qL\lambda)\right)}\leq \frac{1}{2}\left(z-c\frac{z}{2}\right)\ell_\alpha\left(z+M(1+qL\lambda)\right)\right) = 0
\end{align}
And since when $\varrho$ goes to $0$, $\ell_\alpha(z) $ goes to infinity,  for $c >0$ small enough, we have for all $L$, for all $M$, for $\varrho$ small enough: 
\begin{align} 
    \frac{1}{2}(z-c\frac{z}{2})\ell_\alpha(z+M(1+qL\lambda))\geq c\frac{z}{2}\propto \varrho^{-\frac{1}{2\alpha}}.
\end{align}
This implies that for all $L$, for $\varrho$ small enough, for all $v$, 
\begin{align}\label{eq:inclusionN3}\left\{N^v_{\left(z-c\frac{z}{2}\right)\ell_\alpha\left(z+M(1+qL\lambda)\right)}< c\frac{z}{2}\right\}\subset\left\{N^v_{\left(z-c\frac{z}{2}\right)\ell_\alpha\left(z+M(1+qL\lambda)\right)}\leq \frac{1}{2}(z\ell_\alpha(z)-cz)\right\}\end{align}

According to \eqref{ControlE_i3}, there exits $u \in [0,1]$ such that,

\begin{align*}
    \mathbb P(\mathcal E_i^{(3)}) & \geq\left(1-\mathbb P\left(N^v_{\left(z-c\frac{z}{2}\right)\ell_\alpha\left(z+M(1+qL\lambda)\right)}< c\frac{z}{2}\right)\left(\frac{\lambda}{\varrho}\right)^\frac{1}{2\alpha}\left(1-\left(\frac{c}{8d}\right)^{(DL)^d}\right)\right)^{(DL)^d}.
\end{align*}
It is then enough, in order to conclude, to show that : $$\displaystyle \lim_{\varrho \rightarrow 0}P\left(N^v_{\left(z-c\frac{z}{2}\right)\ell_\alpha\left(z+M(1+qL\lambda)\right)}< c\frac{z}{2}\right)\left(\frac{\lambda}{\varrho}\right)^\frac{1}{2\alpha} = 0 .$$ Using \eqref{Control N^v} and \eqref{eq:inclusionN3}, we have : 
\begin{align*}
   &\mathbb P\left(N^v_{\left(z-c\frac{z}{2}\right)\ell_\alpha\left(z+M(1+qL\lambda)\right)}< c\frac{z}{2}\right)^\frac{1}{2\alpha}\left(1-\left(\frac{c}{8d}\right)^{(DL)^d}\right)\\
  & \leq \\
   &\frac{1}{2}\left(z-c\frac{z}{2}\right)\ell_\alpha\left(z+M(1+qL\lambda)\right)\times\exp\left[-\frac{1}{8}\left(z-c\frac{z}{2}\right)\ell_\alpha\left(z+M(1+qL\lambda)\right)\right]\left(\frac{\lambda}{\varrho}\right)^\frac{1}{2\alpha}\left(1-\left(\frac{c}{8d}\right)^{(DL)^d}\right).
\end{align*}

Thus : 
\begin{align*}
    \forall L, \displaystyle \lim_{\varrho \rightarrow 0}P\left(N^v_{\left(z-c\frac{z}{2}\right)\ell_\alpha\left(z+M(1+qL\lambda)\right)}< c\frac{z}{2}\right)\left(\frac{\lambda}{\varrho}\right)^\frac{1}{2\alpha} = 0.
\end{align*}
Then,  
\begin{align*}
\forall L, \forall M, \displaystyle \lim_{\varrho\rightarrow 0}\mathbb P(\mathcal E_i^{(3)}) = 1,
\end{align*}
and
\begin{align}\label{ConclusionE_i^{(3)}1}
    \displaystyle\lim_{L\rightarrow \infty}\lim_{M\rightarrow \infty}\lim_{\varrho \rightarrow 0}\mathbb P(\mathcal E_i^{(3)}) = 1.
\end{align}

\textbf{Control of $\mathbb P(\mathcal E_i^{(4)})$}

For all $v$, we recall the definition of  the event $A_v$ \eqref{DefA_v} and the event $\mathcal E_i^{(4)} = \displaystyle \bigcap_{v \in Q_{extended}(i)}A_v $.
Since, the piles $\left(\mathcal J^v\right)_v$ are independent, it is enough to show that :

$$\displaystyle \lim_{L\rightarrow \infty}\lim_{M\rightarrow \infty}\lim_{\varrho \rightarrow 0} \mathbb P(A_v)^{(DL)^d} = 1.$$
Let $v$ a site in $Q_{extended}(i)$.
\begin{align}\label{DefA_v}
\mathbb P(A_v) &= \mathbb P\left(\displaystyle \bigcap_{v', ||v'-v||=1}\bigcap_{h \in [\![(\frac{c}{8d})^{(DL)^d}(\frac{\lambda}{\varrho})^\frac{1}{2\alpha}, (\frac{\lambda}{\varrho})^\frac{1}{2\alpha}]\!]}\left\{\#\left\{1\leq k\leq c\frac{h}{2},  \mathcal J^v(k) = v'\right\}\geq \frac{c}{4d}\frac{h}{2} \right\}\right).
\end{align}
The Law of Large Number gives, fixing $v'$ a neighbour of $v$, 
\begin{align}
\mathbb P\  a.s.\, \displaystyle \lim_{n\rightarrow \infty}\#\{1\leq k\leq n,  \mathcal J^v(k) = v'\}\frac{1}{n} = \frac{1}{2d} \geq \frac{1}{4d}.
\end{align}
Hence, since $\forall L, \displaystyle \lim_{\varrho \rightarrow 0}c\frac{\left(\frac{c}{8d}\right)^{(DL)^d}\left(\frac{\lambda}{\varrho}\right)^\frac{1}{2\alpha}}{2 } = \infty$, we have, taking $c\frac{h}{2}\geq c\frac{(\frac{c}{8d})^{(DL)^d}(\frac{\lambda}{\varrho})^\frac{1}{2\alpha}}{2 }$ as $n$ : 
\begin{align}\label{ConclusionE_i^{(4)}1}
    \displaystyle \lim_{L\rightarrow \infty}\lim_{\varrho \rightarrow 0}\mathbb P(\mathcal E_i^{(4)}) = 1.
\end{align}

\textbf{End of the proof}
Combining \eqref{ConclusionE_i^{(1)}1}, \eqref{ConclusionE_i^{(2)}1}, \eqref{ConclusionE_i^{(3)}1} and \eqref{ConclusionE_i^{(4)}1}, choosing $c$ small enough, we have : 
\begin{align*}
    \displaystyle \lim_{L\rightarrow \infty}\lim_{M\rightarrow \infty}\lim_{\varrho \rightarrow 0}\mathbb P\left(\displaystyle\bigcap_{k=0}^4\mathcal E_i^{(k)}\right) = 1.
\end{align*}
It is then possible to conclude with the Liggett-Schonmann-Stacey argument as explained in the beginning of the proof.
\end{proof}

\section{Proof of Theorem~\ref{thm:survivalZd} \texorpdfstring{$(\alpha > 1)$}{alpha >1} : survival in \texorpdfstring{$\mathbb{Z}^d$ $(d\geq 2)$}{Z d} for \texorpdfstring{$\alpha > 1$}{alpha > 1} and \texorpdfstring{$\lambda > 0$}{lambda > 0} for \texorpdfstring{$\varrho $}{varrho} small enough}\label{13}
In this section, the proof will take inspiration from section \ref{sec:intermediate} and section \ref{sec:Zdalpha<=1}.
\subsection{Tesselation}
We use the same tesselation as in Section \ref{sec:Zdalpha<=1}. The length $L$ is chosen in the same way, fixed large, but not depending on $\varrho$.
We introduce the border $\partial Q_{extended}(i) = \left\{v \notin Q_{extended}, \ d(v,Q_{extended}(i)) = 1\right\}$, and the outer box $Q_{outer}(i) = Q_{extended}(i)\cup\partial Q_{extended}(i)$.

\subsection{Definition of good boxes}
Since $\alpha > 1$, we cannot use the same arguments than in the case $\alpha \leq 1$ : If the odometer of a site $v$ is too large, particles will not spread as in the case $\alpha \leq 1 $, but will die on $v$.
We will take inspiration from the case $\alpha > 1$ when $\lambda \rightarrow \infty$.

Again, as in section \ref{sec:Zdalpha<=1}, for $i \in\mathbb{Z}^d$, we also introduce the event : 
$$C_i  =\{\forall v \in Q_{extended}(i), \Psi_\star(v) \leq (\frac{\lambda}{\varrho})^\frac{1}{2\alpha}\}.$$

We introduce the events $\mathcal E_i'^{(0)}$, $\mathcal E_i'^{(1)}$, $\mathcal E_i'^{(2)}$ which are the same that the events $\mathcal E_i^{(0)}$, $\mathcal E_i^{(1)}$, $\mathcal E_i^{(2)}$ in section \ref{sec:Zdalpha<=1}.

\textbf{When $C_i$ holds}
The same reasoning on $C_i$ from section \ref{sec:Zdalpha<=1} gives the same results, and Lemma \ref{Control C_i} can also be applied to the case $\alpha > 1$.

\textbf{When $C_i$ does not hold}
 Let $C > 0$ a constant that we will choose later high enough.
As in Section \ref{sec:intermediate}, recalling the notations from Section \ref{sec:construction}, for all site $v$, we introduce the event: 
\begin{align*}
    B_v = \left\{\displaystyle \sum_{i=1}^{\infty}\mathbbm{1}\left(Y_i^v \leq \frac{1}{1+\varrho i^\alpha}\right) \leq C\left(\frac{1}{\varrho}\right)^\frac{1}{\alpha}\right\}
\end{align*}

Let $a = ((2\lambda)^\frac{1}{\alpha}+2dC)(\frac{1}{\varrho})^\frac{1}{\alpha}$ and $b  = (\frac{2\lambda}{\varrho})^\frac{1}{\alpha}$. 

We fix the random variable 
$$N_v = \inf\left\{n \geq 1 | \displaystyle \sum_{k=1}^n\mathbbm{1}\left(U_k^v \leq \frac{\lambda}{1+\lambda+2\lambda}\right) \geq b \right\}.$$ 
In particular, after having pulled $U_{N_0}^v$ at time $\tau_{N_0}(v)$, $\Psi_{\tau_{N_0}(v)}(v)\geq b$ (this does not mean that $b$ branchings have occured on $v$ though).

We denote $W_v$ the absorbed random walk between $0$ and $a$ on $\mathbb{Z}$ starting at $2dC(\frac{1}{\varrho})^\frac{1}{\alpha} + b$ and with jumps being the i.i.d. Rademacher random variables $$(X_k^v)_{k \geq 1} = \left(\mathbbm{1}\left(U_{k+n_0}^v \leq \frac{1}{3}\right)-\mathbbm{1}\left(U_{k+n_0}^v > \frac{1}{3}\right)\right)_{k \geq 0}.$$
We write $C^{1/4}a = K\varrho^{-1/\alpha}$, to makes $\varrho$ appears. In particular, $C\rightarrow \infty$ implies $K\rightarrow \infty$.
We can then introduce the events :
\begin{align*}
    F_v&=\{\text{$W_v$ reaches $0$ before reaching $2a$}\},\\
    G_v &= \{N_v \leq C^{1/4}a\}= \{N_v \leq K\varrho^{-1/\alpha}\} .
\end{align*}
\textbf{Remark:} These events ($B_v$, $ F_v$ and $G_v$) are the same the events $\mathcal E_v^{(1)}$ and $\mathcal E_v^{(3)}$ in Section \ref{sec:intermediate} and have the same role.

We say that a box is \textit{acceptable} if all the following events hold : 
$$\begin{array}{cc}
\mathcal E_i'^{(5)} =&  \displaystyle \bigcap_{v \in Q_{outer}(i)}B_v,\\
\mathcal{E}_i'^{(6)} =&  \displaystyle \bigcap_{v \in Q_{extended}(i)}F_v\cap G_v.\\
\end{array}$$

Let $c\in (0,\frac{1}{3})$.
We use the same notations that the ones in \ref{TheoremSurvivalalpha1}, at the difference that we replace $\ell$ with $\ell_\alpha : x \mapsto \ln(1+\frac{1}{\varrho x^\alpha})$.
Let consider the event :
\begin{align*}
A'_v = \displaystyle \bigcap_{v', ||v'-v||=1}\bigcap_{h \in [\![(\frac{c}{4(1+K^\alpha)d})^{(DL)^d}(\frac{\lambda}{\varrho})^\frac{1}{2\alpha}, K(\frac{1}{\varrho})^\frac{1}{\alpha}]\!]}\left\{\#\{1\leq k\leq c\frac{h}{1+K^\alpha}, \mathcal J^v(k) = v'\}\geq \frac{c}{4d}\frac{h}{1+K^\alpha} \right\}.
\end{align*}
Using the same notation that in \ref{sec:Zdalpha<=1}, at the difference that we replace $\ell$ with $\ell_\alpha : x \mapsto \ln(1+\frac{1}{\varrho x^\alpha})$ we introduce the following events : 

\begin{align*}
& \mathcal E_i'^{(3)}  =\\ &\{\forall v \in Q_{extended}(i), \forall h \in \left[\!\left[\left(\frac{c}{4(1+K^\alpha)d}\right)^{(DL)^d}\left(\frac{\lambda}{\varrho}\right)^\frac{1}{2\alpha}, K\left(\frac{1}{\varrho}\right)^\frac{1}{\alpha}\right]\!\right], \\
& \ \ N^v_{\left(h-c\frac{h}{1+K^\alpha}\right)\ell_\alpha\left(h+M(1+qL\lambda)\right)} \geq c\frac{h}{1+K^\alpha}\},\\
&\mathcal E_i'^{(4)}= \displaystyle \bigcap_{v \in Q_{extended}(i)}A'_v.
\end{align*}

\begin{lemma}\label{lemma:Control C_i^c > 1}
    Let $i \in \mathbb Z^d$.
    If $C_i^c\cap \left(\displaystyle \bigcap_{\ell = 3}^6\mathcal E_i'^{(\ell)}\right)$ holds, then for all $i'\in \mathbb Z^d$ such that $||i-i'|| \leq 1$, $Q_{center}(i')$ is visited by a particle.
\end{lemma}
\begin{proof}
$\mathcal E_i'^{(5)}$ implies that every site in $Q_{extended}(i)$ will receive less than $2dC(\frac{1}{\varrho})^\frac{1}{\alpha}$ (because extending the events to $Q_{outer}(i)$, every neighbour of a site in $Q_{extended}(i)$ does not send more than $2dC(\frac{1}{\varrho})^\frac{1}{\alpha}$ particles to its neighbours). As in Section \ref{sec:intermediate}, $\mathcal E_i'^{(6)}$ implies that for every site $v \in Q_{extended}(i)$, $\Psi_\star(v) \leq K(\frac{1}{\varrho})^\frac{1}{\alpha}$.

    Afterwards, it is the same arguments used in Lemma \ref{Control C_i^c}, but since $h \mapsto \left(h-c\frac{h}{1+K^\alpha}\right)\ell_\alpha\left(h+M(1+qL\lambda)\right)$ is not increasing as it is the case for $\alpha \leq 1$, if for a site $v$, $\Psi_\star(v)$ is larger than $K(\frac{1}{\varrho})^\frac{1}{\alpha}$, $N^v_{\left(h-c\frac{h}{1+K^\alpha}\right)\ell_\alpha\left(h+M(1+qL\lambda)\right)}$ might be too small. We need to control $\Psi_\star(v)$ as it is the case in \ref{Control C_i^c}.
    We will then control $\Psi_\star(v)$ with $\mathcal E_i'^{(5)}\cap \mathcal E_i'^{(6)}$.
    But if $\mathcal E_i'^{(4)}\cap \mathcal E_i'^{(6)}$ holds, $\mathcal E_i'^{(5)}$ implies by construction in Section \ref{sec:construction} that every site $v \in Q_{outer}(i)$ doesn't send more than  $C(\frac{1}{\varrho})^\frac{1}{\alpha}$ particles. Then, for all $v \in Q_{extended}(i)$, since the neigbours of $v$ belong all to $Q_{outer}(i)$ (by construction of the boxes), $v$ does not receive more than particles $2dC(\frac{1}{\varrho})^\frac{1}{\alpha}$.  The same reasoning as the one made in Section \ref{sec:intermediate} implies that if $\mathcal E_i'^{(6)}$ holds, if $\mathcal E_i'^{(5)}$ holds, for all $v\in Q_{extended}(i)$, $F_v$ holds ant then, $\Psi_\star(v) \leq K(\frac{1}{\varrho})^\frac{1}{\alpha}$.  Doing the same reasoning as in Lemma \ref{Control C_i^c}, we can always apply $\mathcal E_i'^{(3)}\cap \mathcal E_i^{(0)}$ and the proof is then the same.
\end{proof}

\begin{proof}{Proof of Theorem \ref{thm:survivalZd} in the case $\alpha > 1$}

\textbf{\hypertarget{argumentpercolation}{Arguments from percolation}}

 For all $i$, we denote $$\mathcal A'_i = \sigma\left(\left(\mathcal E_{i'}'^{(\ell)}\right)_{1\leq \ell \leq 6}|i', Q_{outer}(i)\cap Q_{outer}(i') = \emptyset\right).$$
 Then, for all $i$, for all $k$, $\mathcal E_{i}'^{(k)}$ is independent from $\mathcal A'_i$, since $\mathcal E_{i}'^{(k)}$  depends only from the Poisson Point Processes $N^v$ of sites in $Q_{outer}(i)$, $\gamma_i$ and the piles $\mathcal W_i$ and $\mathcal K_i$ for the box $i$.

Combining, Lemma \ref{Control C_i} and Lemma \ref{lemma:Control C_i^c > 1}, we have that if for $i\in \mathbb Z^d$, if $\displaystyle \bigcap_{k=1}^6\mathcal E_i^{(k)}$ holds, if $Q_{center}(i)$ is visited, then for all $i'$ neighbour of $i$, $Q_{center}(i')$ will be visited by a particle.

We say then that a box $Q(i)$ is \textit{good} if $\displaystyle \bigcap_{k=1}^6\mathcal E_i^{(k)}$ holds. It is then enough to show that $O$ is in an infinite cluster of good sites to have  $\mathbb P(PS) > 0$.
Using the Liggett-Schonmann-Stacey result \cite{LSS97}, with the neighbour of a box $Q(i)$ being all the boxes $Q(i')$ such that $Q_{extended}(i')\cap Q_{extended}(i) \ne \emptyset$, by independence of the events $\left(\mathcal E_i^{(k)}\right)_k$ from $\mathcal A_i'$, it is enough to show that for some $C,c > 0$, for all $i$, $\mathbb P\left(\bigcap_{k=1}^6\mathcal E_i^{(k)}\right)$ can be arbitrarily close from $1$ when $\varrho$ goes to $0$.

We will now estimate the probability of the events $\left(\mathcal E_i^{(k)}\right)$.

\textbf{Probability that a box is acceptable: Control of $\mathbb P(\mathcal E_i'^{(5)}\cap \mathcal E_i'^{(6)})$ : } 
These events are independent from $M$. We use the results of Section \ref{sec:intermediate}. The same calculations that for the events $\mathcal E_i^{(1)}$ and $\mathcal E_i^{(3)}$ in Section \ref{sec:intermediate} in  give, for $K$ large enough,

\begin{align}\label{eq:acceptableboxesproba}
    \mathbb P\left(\mathcal E_i'^{(5)}\cap \mathcal E_i'^{(6)}\right) & \geq 1 - (L^2+2)^dh_{\lambda, \alpha}(C,\varrho)
\end{align}
With $h$ a function (depending on $\lambda$ and $\alpha$) of $C,\varrho$ satisfying,
$$\displaystyle \lim_{C\rightarrow \infty}\lim_{\varrho \rightarrow 0} h_{\lambda, \alpha}(C,\varrho)= 0.$$
So, 
\begin{align}\label{eq:Controlacceptbable}
    \displaystyle \lim_{L\rightarrow \infty}\lim_{C\rightarrow \infty}\lim_{M\rightarrow \infty}\lim_{\varrho \rightarrow 0}\mathbb P(\mathcal E_i'^{(5)}\cap E_i'^{(6)}) = 1
\end{align}
\textbf{Control of $\mathbb P(\mathcal E_i'^{(0)}$, $\mathbb P(\mathcal E_i'^{(1)})$ and $\mathbb P(\mathcal E_i'^{(2)})$:}
This is the same proof as in section \ref{sec:Zdalpha<=1} ($\alpha \leq 1$ being not used there) and we have then, since these events do not depends on $C$
\begin{align}\label{eq:ControlE'1E'2 :}
    \displaystyle \lim_{L\rightarrow \infty}\lim_{C\rightarrow \infty}\lim_{M\rightarrow \infty}\lim_{\varrho \rightarrow 0}\mathbb P(\mathcal E_i'^{(1)}\cap E_i'^{(2)}) = 1
\end{align}

\textbf{Control of $\mathbb P(\mathcal E_i'^{(3)})$ :}
Using the independence of the processes $(N^v)_v$, the same proof used in the control of $\mathbb P(\mathcal E_i^{(3)})$ to get \eqref{ConclusionE_i^{(3)}1} in Section \ref{sec:Zdalpha<=1}
 can be done here. We do not do it as the arguments are the same, and nothing changes except some constants
.
We have then, for $c$ small enough, 
\begin{align}\label{ConclusionE_i'^{(3)}}
    \displaystyle\lim_{L\rightarrow \infty}\lim_{C\rightarrow \infty}\lim_{M\rightarrow \infty}\lim_{\varrho \rightarrow 0}\mathbb P(\mathcal E_i'^{(3)}) = 1.
\end{align}

\textbf{Control of $\mathbb P(\mathcal E_i'^{(4)})$:}
This is the same proof used to have \eqref{ConclusionE_i^{(4)}1}. We have then,
\begin{align}\label{Control E_i'^{(4)}}
\displaystyle \lim_{L\rightarrow \infty}\lim_{C\rightarrow \infty}\lim_{M\rightarrow \infty}\lim_{\varrho \rightarrow 0} \mathbb P(\mathcal E_i'^{(4)}) = 1.
\end{align}
\textbf{End of the proof:}
Combining \eqref{eq:acceptableboxesproba}, \eqref{eq:ControlE'1E'2 :}, \eqref{ConclusionE_i'^{(3)}} and \eqref{Control E_i'^{(4)}}, we have : 
\begin{align*}
    \displaystyle \lim_{L\rightarrow \infty}\lim_{C\rightarrow \infty}\lim_{M\rightarrow \infty}\lim_{\varrho \rightarrow 0}\mathbb P\left(\displaystyle\bigcap_{k=0}^6\mathcal E_i^{(k)}\right) = 1.
\end{align*}
 For every $p \in (0,1)$, there exists, $L, C,M, \varrho_0 > 0$ such that for all $\varrho < \varrho_0$, $\mathbb P\left(\displaystyle\bigcap_{k=0}^6\mathcal E_i^{(k)}\right)>p$.
We can then conclude using with the Liggett-Schonmann-Stacey argument as explained in the first part of this proof.
\end{proof}
\bibliographystyle{plain}
\bibliography{references}

\end{document}